\documentclass[11pt]{article}
\usepackage[letterpaper,margin=1in]{geometry}
\usepackage{amsmath,amssymb,amsthm,mathtools}
\usepackage{microtype}
\usepackage{cite}
\usepackage[hidelinks]{hyperref}
\hypersetup{pdftitle={A three-entry approach to real Hadamard matrices},
  pdfauthor={Tibor Burdette and Remus Nicoar\u{a}}}
\newtheorem{theorem}{Theorem}[section]
\newtheorem{corollary}[theorem]{Corollary}
\newtheorem{lemma}[theorem]{Lemma}
\newtheorem{proposition}[theorem]{Proposition}
\DeclareMathOperator{\supp}{supp}
\newcommand{\T}{\mathbb T}
\newcommand{\R}{\mathbb R}
\newcommand{\C}{\mathbb C}
\newcommand{\Z}{\mathbb Z}
\newcommand{\F}{\mathbb F}
\newcommand{\one}{\mathbf 1}
\newcommand{\rank}{\operatorname{rank}}

\title{A three-entry approach to real Hadamard matrices}
\author{Tibor Burdette and Remus Nicoar\u{a}\thanks{Corresponding author.}\\[4pt]
  \small Department of Mathematics, University of Tennessee,
  Knoxville, TN 37996, USA\\[2pt]
  \small \texttt{tburdet2@tennessee.edu}, \texttt{rnicoara@utk.edu}}
\date{}
\begin{document}
\clubpenalty=5000
\widowpenalty=5000
\maketitle
\begin{abstract}
We show that, for \(n\ge3\), a real Hadamard matrix of order \(n\)
exists if and only if there are infinitely many pairwise inequivalent
complex Hadamard matrices of that order with exactly three distinct
entries. Moreover, the complex matrices can be chosen symmetric
precisely when a real symmetric Hadamard matrix of order \(n\) exists.
The proof rests on a rigidity theorem: five complex Hadamard matrices
with the same pattern of three entries, no two of them proportional,
must be scalar multiples of members of a single one-parameter family
with entries \(1,-1,t\). In this family, \(t\) occupies rectangles of area \(n\), and
no two rectangles share a row or a column.
This suggests a new approach to the Hadamard conjecture.
We prescribe the rectangles to simplify the orthogonality equations
for the remaining \(\pm1\) entries and then set \(t=1\).

As applications, we construct real Hadamard matrices in thirty orders
below \(40\,000\) for which we know of no earlier construction, the
smallest being \(5028\) and \(5748\), and real symmetric Hadamard
matrices in three orders that were listed as open.
We also construct a real Hadamard matrix of order \(36\) that disproves
Craigen's \(2\times2\) block conjecture.
\end{abstract}

\noindent\textbf{Keywords:} Hadamard matrix; complex Hadamard matrix;
Hadamard conjecture; rectangular trade; switching; Golay pair;
conference matrix.

\noindent\textbf{MSC 2020:} 05B20, 15B34.

\section{Introduction}

A real Hadamard matrix of order \(n\) is an \(n\times n\) matrix \(H\)
with entries in \(\{1,-1\}\) such that \(HH^\top=nI_n\). For \(n>2\)
we necessarily have \(4\mid n\). In 1867 Sylvester \cite{Sylvester}
constructed real Hadamard matrices of every order \(2^k\). In 1893
Hadamard \cite{Hadamard} obtained examples of orders \(12\) and \(20\)
in his work on determinants. The Hadamard conjecture asserts that such
a matrix exists whenever \(n\) is divisible by four. In 1933 Paley
\cite{Paley} used quadratic characters of finite fields to construct
matrices of order \(q+1\) for prime powers \(q\equiv3\pmod4\) and of
order \(2(q+1)\) for prime powers \(q\equiv1\pmod4\). Together with
Kronecker products, these constructions settle all orders below \(92\).

In 1944 Williamson \cite{Williamson} constructed Hadamard matrices of
order \(4m\) from four symmetric circulant sign matrices of order \(m\)
whose squares add up to \(4mI_m\). This led to the matrix of order
\(92\) of Baumert, Golomb and Hall \cite{BGH}. Baumert and Hall
\cite{BaumertHall} introduced larger arrays of the same kind, and
Goethals and Seidel \cite{GoethalsSeidel} removed the symmetry
assumption by changing the array. Cooper and Wallis \cite{CW1972}
filled such arrays with blocks built from \(T\)-matrices, and Turyn
\cite{Turyn74} obtained these from sequences with complementary
autocorrelations, in particular from Golay pairs \cite{Golay}; see
\cite{SY}. Seberry \cite{Wallis} proved that for each odd \(m\ge1\)
there exist Hadamard matrices of order \(2^k m\) for all sufficiently
large \(k\), and Craigen \cite{Craigen95} improved the bound on \(k\).

The smallest open order was later \(268\), settled by Sawade
\cite{Sawade} in 1985, and then \(428\), settled by Kharaghani and
Tayfeh-Rezaie \cite{KT428} in 2005. After that it was \(668\) for
about twenty years. In August 2026 Alp\"oge, Voinov and
Reynolds-Haertle announced constructions for the twelve remaining
open orders below \(2000\). All twelve are Goethals--Seidel arrays
over abelian groups, some of them bordered \cite[Section~3]{Survey}.
Many further orders have been settled since; the survey \cite{Survey}
lists the orders up to \(10\,000\) that are still open. Despite this
progress, the conjecture remains open.

In this paper we show that a real Hadamard matrix of order \(n\ge3\)
exists if and only if there are infinitely many complex Hadamard
matrices of order \(n\) with exactly three distinct entries, no two of
them equivalent. We show that, up to scalar
multiples, all but finitely many of these matrices belong to
one-parameter families in which the parameter occupies rectangles of
area \(n\). We then turn this description into a method for
constructing real Hadamard matrices. As a consequence, we obtain real
Hadamard matrices in thirty orders below \(40\,000\), and real symmetric
Hadamard matrices in three orders, for which we know of no previous
construction. We also
disprove Craigen's \(2\times2\) block conjecture
\cite{CraigenRG}; see also \cite[Remark~2.2.18]{Sz}.

Let \(\T=\{z\in\C:|z|=1\}\). A complex Hadamard matrix of order
\(n\) is an \(n\times n\) matrix \(H=(h_{ij})\) with entries in
\(\T\) such that \(HH^*=nI_n\). We call \(H\) \emph{three-entry}
if it has exactly three distinct entries. Two complex Hadamard
matrices are equivalent if one can be obtained from the other by
permuting rows and columns and multiplying individual rows and
columns by elements of \(\T\).

Complex Hadamard matrices arise in several areas of mathematics and
physics. In Jones' theory of subfactors \cite{Jones,JS}, a unitary
matrix \(U\) is of the form \(H/\sqrt n\) with \(H\) a complex Hadamard
matrix if and only if the algebra \(D_n\) of diagonal matrices is
orthogonal to \(UD_nU^*\) in the sense of Popa \cite{Popa}. Thus \(H\)
gives a commuting square, called a spin model, and hence a hyperfinite
subfactor of index \(n\), whose invariants are invariants of the
equivalence class of \(H\) \cite{Ni10,BiN}. For instance, the five
inequivalent real Hadamard matrices of order \(16\) are distinguished
by the dimensions of the second relative commutants of their subfactors
(see \cite{Ni10}). In quantum information theory, a complex Hadamard
matrix describes a pair of mutually unbiased bases, and such matrices
are used in the construction of teleportation and dense coding schemes
\cite{Werner,TZ}.

Both points of view lead to the problem of classifying complex
Hadamard matrices up to equivalence. The classification is classical
for \(n\le5\) \cite{Haagerup}, and for \(n=6\) a complete classification
was announced recently \cite{CWT}. An important approach to the
general problem is to construct continuous families of complex Hadamard
matrices and to prove deformation and isolation results; see for
instance
\cite{Ni06,BN,NW,NW2,NWo,HN,HN2,HaN,Dita,SzParam,Sz6,Sz,Karlsson6,TZ,TZdefect,BB,Banica}. From this
point of view, Theorem~\ref{rectangles} below describes every
continuous family of three-entry complex Hadamard matrices.

\begin{theorem}\label{criteria}
Let \(n\ge3\).
\begin{enumerate}
\setlength{\itemsep}{1pt}
\item A real Hadamard matrix of order \(n\) exists if and only if
there are infinitely many pairwise inequivalent three-entry complex
Hadamard matrices of order \(n\).
\item A real symmetric Hadamard matrix of order \(n\) exists if and
only if there are infinitely many pairwise inequivalent symmetric
three-entry complex Hadamard matrices of order \(n\).
\end{enumerate}
\end{theorem}

The forward implication in (1) follows from Sz\"oll\H{o}si's
two-column deformation \cite[Lemma~3.4]{SzParam} and Haagerup's
invariant \cite{Haagerup}. For the forward implication in (2), we
preserve symmetry by varying the same parameter on a rectangle and
on its transpose. We prove both in Section~\ref{sec:families}.

The converse implications are the main point. Only finitely many
patterns of equal entries are possible for fixed \(n\). Hence
infinitely many of the matrices in (1) have the same pattern, and no
two of them are proportional. We now use a rigidity result,
Theorem~\ref{rectangles} below. Suppose that five three-entry
complex Hadamard matrices, no two of them proportional, have the same
pattern. Then each of them is a scalar multiple of a
member of a single one-parameter family with entries \(1,-1,t\). In this family the
parameter \(t\) occupies rectangles of area \(n\). No two of these
rectangles share a row or a column. Setting \(t=1\) in this
family gives a real Hadamard matrix. This substitution
preserves symmetry, which gives the converse in (2).

A single matrix suffices if its three entries are prescribed suitably.
For instance, a real Hadamard matrix of order \(n\ge3\) exists if and
only if there is a complex Hadamard matrix of order \(n\) whose set of
entries is \(\{1,-1,e^{i\pi/4}\}\) (Corollary~\ref{onesolution}).

The symmetric Hadamard conjecture \cite[Problem~1]{Census} asserts
that a real symmetric Hadamard matrix exists in every order divisible
by four.
Thus Theorem~\ref{criteria} reformulates both conjectures in terms
of three-entry complex Hadamard matrices.

\paragraph{Three-entry patterns.}
Write \([n]=\{1,\ldots,n\}\). By a \emph{three-entry pattern} of
order \(n\) we mean an array \(P=(p_{ij})_{i,j\in[n]}\) in three
symbols \(a,b,c\), each of which occurs at least once. We associate
to each symbol \(u\in\{a,b,c\}\) the matrix \(E_u\in M_n(\R)\)
defined by
\[
 (E_u)_{ij}=\begin{cases}1&\text{if }p_{ij}=u,\\
                           0&\text{if }p_{ij}\ne u.\end{cases}
\]
A \emph{realization} of \(P\) is a complex Hadamard matrix of the form
\[
                H=z_aE_a+z_bE_b+z_cE_c
\]
with \(z_a,z_b,z_c\) distinct elements of \(\T\). Thus every
three-entry complex Hadamard matrix is a realization of the pattern
obtained by replacing its three entries by three abstract symbols.

We call a realization \emph{normalized} if \(h_{11}=1\).
Dividing \(H\) by \(h_{11}\) gives the unique normalized realization
among the scalar multiples of \(H\). Thus two realizations have the
same normalization if and only if they are proportional. This is
weaker than the usual dephased form, in which the first row and column
consist of ones.

For nonempty subsets \(R,C\) of \([n]\), we call \(R\times C\)
a \emph{rectangle} of area \(|R||C|\). A collection of rectangles
is \emph{disjoint on both sides} if their row sets are pairwise
disjoint and their column sets are pairwise disjoint. For \(R\subseteq[n]\), let
\(\one_R\in\R^n\) denote the column vector whose \(i\)-th coordinate is
\(1\) for \(i\in R\) and \(0\) otherwise. Thus
\(\one_R\one_C^\top\) is the \(n\times n\) matrix with entries
\(1\) on \(R\times C\) and \(0\) elsewhere. We use the same
notation when the indices belong to an arbitrary finite set.

\begin{theorem}\label{rectangles}
Let \(P\) be a three-entry pattern of order \(n\ge3\).
The following conditions are equivalent.
\begin{enumerate}
\renewcommand{\labelenumi}{(\roman{enumi})}
\setlength{\itemsep}{2pt}
\item \(P\) has at least five distinct normalized realizations.
\item \(P\) has infinitely many distinct normalized realizations.
\item After a suitable permutation of the symbols \(a,b,c\), the matrices
\[
                  A=E_a-E_b,\qquad B=E_c
\]
have the following properties: \(A+B\) is a real
Hadamard matrix, and there exist \(s\ge1\) rectangles
\(R_j\times C_j\) in \([n]\times[n]\),
disjoint on both sides, such that
\[
     B=\sum_{j=1}^{s}\one_{R_j}\one_{C_j}^\top,\qquad
     |R_j||C_j|=n\quad(1\le j\le s).
\]
\end{enumerate}
Moreover, if (iii) holds, the symbol which plays the role of \(c\) is
uniquely determined. With \(A,B\) as in (iii), \(H(t)=A+tB\)
is a complex Hadamard matrix for every \(t\in\T\), and every realization
of \(P\) is proportional to some \(H(t)\).
\end{theorem}

The realizations of a pattern normalized by \(h_{11}=1\) occur in
complex conjugate pairs. Theorem~\ref{rectangles} therefore shows that
a three-entry pattern has either zero, two, four or infinitely many
normalized realizations. All four cases occur, even for symmetric
patterns (see Section~\ref{sec:patterns}), so the number
\emph{five} in (i) cannot be replaced by four.

There are only finitely many patterns of a given order. Thus, after
normalization, the families in Theorem~\ref{rectangles} account for all
but finitely many three-entry complex Hadamard matrices of that order.
This gives a partial solution to Sz\"oll\H{o}si's classification
problem \cite[Problem~3.4.21]{Sz}.

For example, consider the pattern \(P\) and the corresponding
family \(T(t)\), \(t\in\T\), given by
\begin{equation}\label{probe}
 P=\begin{pmatrix}
 c&a&c&b\\ a&a&b&a\\ c&b&c&a\\ b&a&a&a
 \end{pmatrix},\qquad
 T(t)=\begin{pmatrix}
 t&1&t&-1\\ 1&1&-1&1\\ t&-1&t&1\\ -1&1&1&1
 \end{pmatrix}.
\end{equation}
Up to signed row and column permutations, \(T(t)\) is Sz\"oll\H{o}si's
family \cite[Example~3.4.14]{Sz}. The parameter occupies the rectangle
\(\{1,3\}\times\{1,3\}\) of area \(4\).
In Section~\ref{sec:input} we use this family to test block substitutions.

\paragraph{Rectangles and switching.}
A rectangle \(R\times C\) in a complex Hadamard matrix \(H\) of
order \(n\) is called a \emph{rectangular trade} if multiplying
the entries of \(H\) on \(R\times C\) by some \(t\in\T\), \(t\ne1\),
gives a Hadamard matrix. \'O Cath\'ain and Wanless
\cite[Lemma~3 and Theorems~7 and~8]{OW} proved that \(|R||C|\ge n\)
for every rectangular trade and that, when \(|R||C|=n\), the
rectangle is a trade if and only if the submatrix
\((h_{ij})_{i\in R,j\in C}\) has rank one. In that case every
\(t\in\T\) may be used. Multiplying a trade in a
real Hadamard matrix by \(t=-1\) is a \emph{switching}. The best known
instance is Orrick's switching of a closed quadruple \cite{Orrick},
which negates a \(4\times(n/4)\) submatrix of ones.

This gives the implication (iii) \(\Rightarrow\) (ii) in Theorem~\ref{rectangles}.
Indeed, \(A+B\) is identically one on each of the rectangles in (iii),
and we may multiply the entries on these rectangles by independent
phases (Lemma~\ref{trade}). To realize the given pattern we must
use the same \(t\) on all of them, since they correspond to a single
symbol. Our contribution is the converse. Five distinct normalized
realizations already force the positions of one symbol to form such
rectangles.

\paragraph{A family joining inequivalent real Hadamard matrices.}
The two real members \(H(1)\) and \(H(-1)\) of a family with a single
rectangle differ by a switching. If the rectangle consists of two rows,
then interchanging these rows and multiplying both by \(-1\) takes
\(H(1)\) to \(H(-1)\). When both side lengths exceed two, the two
matrices can be inequivalent.

We call a Hadamard matrix \emph{paired} if its rows
and columns can each be partitioned into pairs so that every resulting
\(2\times2\) block is Hadamard. Craigen conjectured that every real Hadamard
matrix of order greater than one is paired \cite{CraigenRG}. Motivated by our rectangle
construction, we sought to determine whether switching the signs on a
maximal constant rectangle preserves pairedness, and in this way
obtained a counterexample to Craigen's conjecture by switching a single
\(6\times6\) rectangle in a paired Hadamard matrix of order \(36\).
More precisely, in Section~\ref{sec:craigen} (Theorem~\ref{unpaired}) we construct a family
\(H(t)\) of order \(36\) with a \(6\times6\) rectangle for which
\(H(t)\) is paired if and only if \(t=1\). The matrices \(H(t)\) are pairwise inequivalent as \(t\) ranges
over the entire unit circle.

\paragraph{The rectangle method.}
Theorem~\ref{rectangles} suggests that we prescribe the rectangles first
and then seek \(\pm1\) entries on the complement which make the rows
orthogonal. Once rectangles of area \(n\) are prescribed, a solution
for one value of \(t\) gives a solution for all \(t\). Indeed, a
constant rectangle of area \(n\) has rank one and is therefore a trade
\cite[Theorem~8]{OW}. We may thus work at \(t=1\). In our constructions
we proceed as follows.
\begin{enumerate}
\setlength{\itemsep}{1pt}
\item[(M1)] Choose an array of \(\pm1\) blocks, such as the
Goethals--Seidel array.
\item[(M2)] Prescribe a rectangle of area \(n\) in the array, that is,
a set of rows together with the columns in which they are to agree.
We choose it compatible with a symmetry of the array.
\item[(M3)] Determine the identities among the blocks which are forced
by this prescription.
\item[(M4)] Solve the remaining orthogonality equations at \(t=1\).
\end{enumerate}
The point of the method is step (M3). The forced identities reduce the
number of unknown blocks, and in the cases treated here they reduce the
orthogonality equations to equations with known solutions.

For the existence of a real Hadamard matrix only the value \(t=1\)
matters, and in a real matrix a rectangle is a rank-one submatrix of
area \(n\). The parameter nevertheless plays a role. By
Theorem~\ref{rectangles}, rectangles of area \(n\) are the only
positions of a third entry which are compatible with infinitely many
nonproportional Hadamard matrices. Moreover, each of our constructions gives,
together with the real Hadamard matrix, a family of pairwise
inequivalent complex Hadamard matrices passing through it
(Lemma~\ref{phaseclasses}).

Changing \(t\) on one rectangle of area \(n\) changes only \(n\)
entries, and no complex Hadamard matrix of order \(n\) can be turned into
another one by changing fewer entries \cite[Theorem~6.3]{CES}. A whole row or column gives equivalent
matrices, so the simplest rectangles have size \(2\times(n/2)\).
Every two rows of a real Hadamard matrix give such a rectangle
\cite[Section~1]{OW}. Indeed, after multiplying the columns by signs
so that the first of the two rows is positive, the rectangle consists
of these two rows and the \(n/2\) columns in which they agree.
Although any two sets of \(n/2\) columns are related by a
permutation, prescribing this set in a given block array
can force identities among its blocks. We use this observation
in two ways. In Section~\ref{ordsection} the two rows are related
by a reflection of cyclic indices in a Goethals--Seidel array.
In Section~\ref{sec:border} the two rows are interchanged by a
translation of order two.

Rectangles of size \(4\times(n/4)\), the closed quadruples of Orrick
\cite{Orrick}, are the next case, and we use them as well. In
Section~\ref{ordsection} a matrix of order \(n=8q\) is built from a paired
matrix \(K\) of order \(2(q-1)\) and a conference matrix, and each row
pair of \(K\) gives four rows of the large matrix which agree, up to
sign, in \(2q=n/4\) columns. This \(4\times(n/4)\) rectangle is present
as soon as the two rows of \(K\) agree in exactly one column of each
column pair. We first obtain it by lifting a \(2\times(q-1)\) rectangle
of \(K\) whose columns are prescribed block by block. At the end of
Section~\ref{ordsection} we prescribe the \(4\times(n/4)\) rectangle
directly, without the condition on blocks and in a more general array.
The identities forced in
step (M3) are then weaker, and the orthogonality equations have a
solution in a case in which the block condition admits none
(Proposition~\ref{design15}).

By a sign vector or sign matrix we mean a \((1,-1)\)-vector or
\((1,-1)\)-matrix. We write \(\one_m\) for the column of \(m\) ones
and put \(J_m=\one_m\one_m^\top\). We denote by \(e_j\) the standard
basis vectors of \(\R^n\) or \(\C^n\).

Recall that a binary Golay pair of length \(d\ge1\) \cite{Golay}
consists of two sequences \(a,b\in\{\pm1\}^d\) satisfying
\begin{equation}\label{gc}
 \sum_{j=1}^{d-h}(a_j a_{j+h}+b_j b_{j+h})=0
 \qquad(1\le h<d).
\end{equation}
For a \emph{periodic Golay pair} we index both sequences by
\(\Z_d=\Z/d\Z\) and take the sum over \(j\in\Z_d\), with \(j+h\)
computed modulo \(d\). Equivalently, the circulant
matrices \(U,W\) with first rows \(a,b\) satisfy
\(UU^\top+WW^\top=2dI_d\).

A \emph{conference array of order \(b\)} is a \(b\times b\) array
\(\mathcal C\) of real \(2\times2\) matrices with zero diagonal blocks
and signed permutation matrices off the diagonal, such that
\(\mathcal C\mathcal C^\top=(b-1)I_{2b}\).
A \emph{weighing matrix} \(W(m,u)\) of order \(m\) and
weight \(u\) is a matrix \(D\in M_m(\R)\) with entries in
\(\{0,1,-1\}\) satisfying \(DD^\top=uI_m\). A \emph{real conference matrix}
of order \(m\) is a \(W(m,m-1)\) with zero diagonal.

By a \emph{family with an \(r\times c\) rectangle} we mean a
family of complex Hadamard matrices of the form
\[
 H(t)=S+(t-1)\one_R\one_C^\top,\quad t\in\T,\qquad
 |R|=r,\quad |C|=c,
\]
where \(S\) is a real Hadamard matrix equal to \(1\) on \(R\times C\).

\begin{theorem}\label{large}
There exist complex Hadamard families of the following orders,
with the indicated rectangles and with both \(1\) and \(-1\) occurring
outside each rectangle.
\begin{enumerate}
\setlength{\itemsep}{3pt}
\item[(a)] Let \(d\) be the length of a binary Golay pair and let
\(p\equiv1\pmod4\) be a prime power. Put \(q=(2d+1)(p+1)+1\).
There is a family of order \(2(q-1)\) with a \(2\times(q-1)\)
rectangle. If a real conference matrix of order \(q+1\) exists,
this family lifts to one of order \(8q\) with a \(4\times(2q)\)
rectangle. In particular, the lift exists whenever \(q\) is a
prime power. A variant of this construction, with a word of length
\(43\) and blocks of order \(23\), gives a family of order \(15832\)
with a \(4\times3958\) rectangle (Proposition~\ref{nonalternate}).
A second variant, in which only the \(4\times2q\) rectangle is
prescribed, gives families of orders \(18968\) and \(21368\) with
\(4\times4742\) and \(4\times5342\) rectangles
(Proposition~\ref{design15}).
\item[(b)] Let \(k\in\{2,4,8\}\) and let \(s\ge1\) be an integer.
Suppose that \(2ks+1\) is a prime power and that there exists a
conference array of order \(2s+2\), or equivalently a \(W(4s+4,4s+2)\)
(Lemma~\ref{twozeros}).
Then there is a family of order \(N=4(2ks+k+1)\) with a
\(2\times(N/2)\) rectangle. The required conference array exists
if at least one of \(2s+1\) and \(s\) is an odd prime power.
\end{enumerate}
\end{theorem}

\paragraph{New orders.}
Setting \(t=1\) in the families of Theorem~\ref{large} gives real
Hadamard matrices. Table~\ref{tab:orders} lists the thirty orders below
\(40\,000\) which we obtain in this way, or from the variants in
Propositions~\ref{nonalternate} and~\ref{design15}, and for which we
know of no earlier construction. The orders \(5028\), \(5748\),
\(11364\) and \(11892\) are worked out in Section~\ref{sec:border} (see
the paragraph ``The four orders''), and the orders \(15832\),
\(18968\), \(21368\) and \(31384\) in
Section~\ref{ordsection}. For the other twenty-two orders the table
gives all the parameters. Ten of them, namely \(12372\), \(13748\),
\(17652\), \(22772\), \(26456\), \(27188\), \(28532\), \(32852\),
\(36664\) and \(38436\), we found after comparing with the constructions
recorded in \cite{Survey,CP} and with those of Kline, and in each of
these ten cases the matrix was built and \(HH^\top=nI_n\) was verified
by an exact computation. The remaining twelve orders were pointed out
to us by P.~\'O Cath\'ain, who compared our constructions with the
tables of open orders below \(40\,000\) kept by the maintainers of the
Hadamard Matrix Explorer database.

In the rows for Theorem~\ref{large}(b) the order is \(4(2ks+k+1)\) and
\(2ks+1\) is prime. The conference array of order \(2s+2\) comes from the
conference matrix in the last column. Wherever the Paley matrix is
used, \(2s+1\) is prime, except that \(2s+1=625=5^4\) for order
\(20004\). The entry ``quaternary'' refers to the quaternary conference
matrix of order \(2s+2\) constructed in Section~\ref{sec:border}; in
these five rows \(s\) is prime, except that \(s=2209=47^2\) for order
\(35356\). For order \(11364\) see Section~\ref{sec:border}. For orders
\(23412\) and \(28788\) we use in the same way a skew Hadamard matrix
of order \(2s+2\). Skew Hadamard matrices of orders \(1464=3(487+1)\)
and \(1800=3(599+1)\) exist by a theorem of Kumar
\cite[Theorem~16]{Census}, since \(487\) and \(599\) are primes
congruent to \(3\) modulo \(4\). For the three orders with \(k=2\),
namely \(18076\), \(20764\) and \(35356\), the existence of the real
Hadamard matrix also follows from Kline's result on weighing matrices
(see Section~\ref{sec:border}), applied to the weighing matrix
obtained from this quaternary conference matrix.
In the rows for Propositions~\ref{nonalternate} and~\ref{design15} the
order is \(8q\) with \(q=2\ell w+1\) prime, and the last column gives
the conference matrix of order \(q+1\) used in the lift. The word of length \(43\) and the
blocks of order \(23\) are given in Section~\ref{ordsection}. The words
of lengths \(19\), \(23\), \(25\), \(29\) and \(39\) are those of Proposition~\ref{words}, and
the blocks of orders \(87\) and \(79\) come from Lemma~\ref{seedborder}
for the primes \(2w-1=173\) and \(157\). The same blocks of order
\(79\) are used for order \(18968\). The design of length \(15\) and
the blocks of order \(89\) are given at the end of
Section~\ref{ordsection}. The blocks of order
\(61\) come from Lemma~\ref{seedborder} for the prime power
\(2w-1=121\). The blocks of order \(73\) are obtained in the same way
as those of order \(89\), from the prime \(73\) and a symmetric
Hadamard matrix of order \(36\) (see the end of
Section~\ref{ordsection}). The blocks of order \(89\) are also used for
order \(35608\). In the row for
Theorem~\ref{large}(a), \(q=3923\) is prime.

\begin{table}[!ht]
\centering\small
\renewcommand{\arraystretch}{1.1}
\begin{tabular}{@{}rlll@{}}
\hline
order&construction&parameters&conference matrix\\ \hline
\(5028\)&Theorem~\ref{large}(b)&\(k=8,\ s=78\)&Lemma~\ref{seedborder}, order \(158\)\\
\(5748\)&Theorem~\ref{large}(b)&\(k=4,\ s=179\)&Paley, order \(360\)\\
\(11364\)&Theorem~\ref{large}(b)&\(k=8,\ s=177\)&skew Hadamard matrix of order \(356\)\\
\(11892\)&Theorem~\ref{large}(b)&\(k=4,\ s=371\)&Paley, order \(744\)\\
\(12372\)&Theorem~\ref{large}(b)&\(k=4,\ s=386\)&Paley, order \(774\)\\
\(13748\)&Theorem~\ref{large}(b)&\(k=4,\ s=429\)&Paley, order \(860\)\\
\(15832\)&Proposition~\ref{nonalternate}&\(\ell=43,\ w=23\)&Paley, order \(1980\)\\
\(17652\)&Theorem~\ref{large}(b)&\(k=4,\ s=551\)&Paley, order \(1104\)\\
\(17844\)&Theorem~\ref{large}(b)&\(k=4,\ s=557\)&quaternary, Section~\ref{sec:border}\\
\(18076\)&Theorem~\ref{large}(b)&\(k=2,\ s=1129\)&quaternary, Section~\ref{sec:border}\\
\(18968\)&Proposition~\ref{design15}&\(\ell=15,\ w=79\)&Paley, order \(2372\)\\
\(20004\)&Theorem~\ref{large}(b)&\(k=8,\ s=312\)&Paley, order \(626\)\\
\(20764\)&Theorem~\ref{large}(b)&\(k=2,\ s=1297\)&quaternary, Section~\ref{sec:border}\\
\(21368\)&Proposition~\ref{design15}&\(\ell=15,\ w=89\)&Paley, order \(2672\)\\
\(21604\)&Theorem~\ref{large}(b)&\(k=8,\ s=337\)&quaternary, Section~\ref{sec:border}\\
\(22772\)&Theorem~\ref{large}(b)&\(k=4,\ s=711\)&Paley, order \(1424\)\\
\(23412\)&Theorem~\ref{large}(b)&\(k=4,\ s=731\)&skew Hadamard matrix of order \(1464\)\\
\(26456\)&Proposition~\ref{nonalternate}&\(\ell=19,\ w=87\)&Paley, order \(3308\)\\
\(26872\)&Proposition~\ref{nonalternate}&\(\ell=23,\ w=73\)&Paley, order \(3360\)\\
\(27188\)&Theorem~\ref{large}(b)&\(k=4,\ s=849\)&Paley, order \(1700\)\\
\(28312\)&Proposition~\ref{nonalternate}&\(\ell=29,\ w=61\)&Paley, order \(3540\)\\
\(28532\)&Theorem~\ref{large}(b)&\(k=4,\ s=891\)&Paley, order \(1784\)\\
\(28788\)&Theorem~\ref{large}(b)&\(k=4,\ s=899\)&skew Hadamard matrix of order \(1800\)\\
\(31384\)&Theorem~\ref{large}(a)&\(d=26,\ p=73\)&Paley, order \(3924\)\\
\(32852\)&Theorem~\ref{large}(b)&\(k=4,\ s=1026\)&Paley, order \(2054\)\\
\(35356\)&Theorem~\ref{large}(b)&\(k=2,\ s=2209\)&quaternary, Section~\ref{sec:border}\\
\(35608\)&Proposition~\ref{nonalternate}&\(\ell=25,\ w=89\)&Paley, order \(4452\)\\
\(36664\)&Proposition~\ref{nonalternate}&\(\ell=29,\ w=79\)&Paley, order \(4584\)\\
\(38072\)&Proposition~\ref{nonalternate}&\(\ell=39,\ w=61\)&Paley, order \(4760\)\\
\(38436\)&Theorem~\ref{large}(b)&\(k=8,\ s=600\)&Paley, order \(1202\)\\ \hline
\end{tabular}
\caption{The thirty orders below \(40\,000\) for which we know of no
earlier construction.}\label{tab:orders}
\end{table}

The orders \(5028=12\cdot419\) and \(5748=12\cdot479\) are listed
as open in \cite[Table~5]{Survey}. Cati and Pasechnik's table
\cite[Table~4]{CP} likewise shows that no construction was then
known in orders \(11364\), \(11892\), \(15832\), \(18968\) and
\(21368\). Kumar's table of unresolved orders \cite{Kumar} lists
\(5028\), \(5748\), \(11364\) and \(11892\) as open, and lists \(1979\),
\(2371\) and \(2671\) among the odd \(n\le2999\) for which no Hadamard
matrix of order \(8n\) is known. The order
\(31384\) lies beyond the range of these tables, and we know of no
earlier construction. Theorem~\ref{large}(a) also gives the orders
\(20344\) and \(21496\), for \((d,p)=(20,61)\) and \((8,157)\). These
were first obtained by Kline \cite{Kline2}, from paired Cooper--Wallis
designs of lengths \(41\) and \(17\).

The following table summarizes how the two constructions follow the
steps (M1)--(M4).
\begin{center}
\small
\renewcommand{\arraystretch}{1.12}
\begin{tabular}{@{}p{.15\textwidth}p{.39\textwidth}p{.39\textwidth}@{}}
\hline
 & Reflection (Section~\ref{ordsection}) & Translation (Section~\ref{sec:border})\\ \hline
Array (M1) & Goethals--Seidel array \eqref{gs1} with Cooper--Wallis blocks
 & sums and differences \eqref{sumdifference} of two complementary
   \((0,\pm1)\)-matrices, bordered\\ \hline
Rectangle (M2) & \(2\times(q-1)\) in order \(2(q-1)\), lifted to
   \(4\times2q\) in order \(8q\) & \(2\times(N/2)\) in order \(N=4(2ks+k+1)\)\\ \hline
Symmetry (M2) & reflection of the cyclic indices & translation of order two\\ \hline
Forced (M3) & two of the four blocks coincide, and half of the
   sequence of blocks is determined by the other half
 & the zeros of the two complementary matrices, which form \(2s\)
   squares of side \(k\)\\ \hline
Solved (M4) & Golay equations \eqref{gc}, or the correlations in
   Propositions~\ref{nonalternate} and~\ref{design15} & a conference array of order \(2s+2\)\\ \hline
\end{tabular}
\end{center}

Each family in Theorem~\ref{large}(a) is paired for every
\(t\in\T\). The use of Golay pairs to construct real Hadamard
matrices is classical \cite{CW1972,Survey,SY}. Here we prove a
converse. For the Cooper--Wallis specialization of the Goethals--Seidel
array, the prescribed agreements force the Golay equations
(Theorem~\ref{rigidword}). When no binary Golay pair of the required
length exists, as for order \(15832\), a different prescription still
applies (Proposition~\ref{nonalternate}). In part (b) the prescription
determines the zeros of two complementary \((0,\pm1)\)-matrices, and
any conference array of order \(2s+2\) fills the remaining entries.
No cyclic symmetry of this array is required. The two constructions
can start from the same pair of matrices and the same binary Golay pair
(see the end of Section~\ref{sec:border}).

The order \(15832=8\cdot1979\) illustrates the method. Here
\((q-1)/2=23\cdot43\), and no binary Golay pair of length \(11\) or
\(21\) exists, so the constructions based on Golay pairs do not apply.
The analysis in step (M3) shows, however, that the set of agreements
is determined by the positions of the blocks \(B\) and \(C\) alone
(see the discussion following Proposition~\ref{nonalternate}). This
leads to a word of length \(43\) which is not of Golay type. Words of
this kind exist for every odd length up to \(53\) except \(15\)
(Proposition~\ref{words}). At length \(15\) we prescribe only the
\(4\times(n/4)\) rectangle, as explained above. This gives the orders
\(18968=8\cdot2371\) and \(21368=8\cdot2671\)
(Proposition~\ref{design15}).

\paragraph{Relation to earlier constructions.}
Part (a) of Theorem~\ref{large} is closest to the work of Kline
\cite{Kline1,Kline3,Kline2}. He obtained real Hadamard matrices of
order \(8q\) from paired Cooper--Wallis designs of lengths \(3\), \(7\),
\(13\) and \(4h+1\), where \(h\) is a binary Golay length. The case
\(h=1\), of length \(5\), is due to Kolpakov \cite{Kolpakov}. The last
family is the case \(d=2h\) of part (a). Our contribution in part (a)
is the following.
\begin{enumerate}
\setlength{\itemsep}{1pt}
\item[(1)] The pairing is derived from the rectangle. By
Theorem~\ref{rigidword}, prescribing the agreements of two rows forces
both the coincidence of two blocks and the Golay equations, and
conversely. Every binary Golay length \(d\) is therefore allowed. The
lengths \(d=10\) and \(d=26\) are not twice a Golay length, and
\(d=26\) gives the order \(31384\).
\item[(2)] Each real Hadamard matrix comes with a rectangle of area
\(n\), which the lift carries to a \(4\times2q\) rectangle. It therefore
lies on a one-parameter family of pairwise inequivalent complex
Hadamard matrices.
\item[(3)] The same prescription applies when no Golay pair exists.
The analysis of step (M3) leads to the words of
Proposition~\ref{nonalternate}, which are not of Golay type. They exist
for every odd length up to \(53\) except \(15\), and the word of length
\(43\) gives the order \(15832\).
\item[(4)] The lift needs only the \(4\times2q\) rectangle. Prescribing
it directly gives a paired design of length \(15\), which is not a
word, and the orders \(18968\) and \(21368\)
(Proposition~\ref{design15}).
\end{enumerate}
In part (b), for \(k=2\) and \(2ks+1\) prime the existence of the real
Hadamard matrix also follows from a result of Kline on weighing
matrices (see Section~\ref{sec:border}). The cases \(k=4,8\), the
rectangle and the family are new, as is the use of an arbitrary
conference array. The idea of reading agreements of rows from the
supports of two complementary matrices also occurs in a construction
of Lavi \cite{Lavi}.

\paragraph{A three-entry test and symmetric Hadamard matrices.}
Three-entry families can also be used as test matrices.
For square matrices \(P,Q\) of the same order put
\(K(P,Q)=\left(\begin{smallmatrix}P&Q\\Q&P\end{smallmatrix}\right)\).
For instance \(T(t)\) in \eqref{probe} is of this form, with
\(P=\left(\begin{smallmatrix}t&1\\1&1\end{smallmatrix}\right)\)
and \(Q=\left(\begin{smallmatrix}t&-1\\-1&1\end{smallmatrix}\right)\).
Let \(q\equiv1\pmod4\) be a prime power. Kumar (see \cite[Theorem~18]{Census})
constructs a real symmetric Hadamard matrix of order \(4q\) from a
real Hadamard matrix \(K(P,Q)\) of order \(q-1\), without requiring
\(P\) or \(Q\) to be symmetric.

In Section~\ref{sec:input} we replace each pair of corresponding
entries of \(P,Q\) by a pair of \(k\times k\) blocks as in \eqref{rule}.
We prove that a fixed substitution of this form preserves the Hadamard
property for all real Hadamard matrices \(K(P,Q)\) of all orders if
and only if it takes \(T(i)\) to a complex Hadamard matrix.
Testing \(T(i)\) is equivalent to testing both \(T(1)\) and
\(T(-1)\). Moreover, if the substitution works in every order and
\(k\) is odd, then \(k\) is a square.

In Section~\ref{sec:input} we give a universal substitution with
\(9\times9\) blocks. In three cases listed as open in
\cite[Problem~3 and Table~6]{Census}, it gives the matrix of order
\(q-1\) required by Kumar's theorem.

\begin{corollary}\label{neworders}
Let \(d\) be even and suppose there exists a periodic Golay pair
of length \(d\).
If \(q=2d\cdot9^r+1\) is a prime power for some integer \(r\ge0\),
there is a real symmetric Hadamard matrix of order \(4q\).
In particular, such matrices exist in orders
\[
                         6484,\qquad 8788,\qquad 9364.
\]
\end{corollary}

These three orders were listed as open in \cite{Census}. As we explain
in Section~\ref{sec:input}, the existence assertion of
Corollary~\ref{neworders} also follows by combining the multiplication
theorem of Craigen with Kumar's theorem.

\paragraph{Organization of the paper.}
Section~\ref{sec:families} contains the forward implications in
Theorem~\ref{criteria} and two lemmas used in both parts of
Theorem~\ref{large}, and Section~\ref{sec:patterns} the proof of
Theorem~\ref{rectangles}. The counterexample to Craigen's conjecture is
given in Section~\ref{sec:craigen}, parts (a) and (b) of
Theorem~\ref{large} are proved in Sections~\ref{ordsection}
and~\ref{sec:border}, and Corollary~\ref{neworders} in
Section~\ref{sec:input}. Sections~\ref{sec:craigen}--\ref{sec:input} do
not depend on Section~\ref{sec:patterns}.

\section{From real matrices to three-entry families}\label{sec:families}

We first recall a consequence of Lindsey's lemma
(see \cite[Lemma~3]{OW}) and the result of
\'O Cath\'ain and Wanless \cite[Theorems~7 and~8, Corollary~9]{OW}
on rectangular trades. We include the proof since we will also use
the orthogonal projection associated to a rectangle.

\begin{lemma}\label{trade}
Let \(S\in M_n(\R)\) be a Hadamard matrix, and let \(R,C\) be
nonempty subsets of \([n]\) such that \(S_{ij}=1\) for
\((i,j)\in R\times C\). Then \(|R||C|\le n\). If \(|R||C|=n\), then
\[
 S^\top\one_R=|R|\one_C,\qquad S\one_C=|C|\one_R.
\]
Moreover, let \(R_j\times C_j\), \(1\le j\le s\), be rectangles of
area \(n\), disjoint on both sides, on which \(S\) has all entries
equal to \(1\). For any \(t_1,\ldots,t_s\in\T\), the matrix
\[
 S+\sum_{j=1}^s(t_j-1)\one_{R_j}\one_{C_j}^\top
\]
is a complex Hadamard matrix. The same holds for a complex Hadamard
matrix \(S\) which is constant on each \(R_j\times C_j\).
\end{lemma}
\begin{proof}
Each coordinate of \(S^\top\one_R\) indexed by \(C\) equals \(|R|\).
Hence
\[
 n|R|=\|S^\top\one_R\|^2\ge |C||R|^2,
\]
with equality if and only if \(S^\top\one_R=|R|\one_C\).
Multiplying this equality by \(S\) gives \(S\one_C=|C|\one_R\).

For \(1\le j\le s\), let \(p_j=|R_j|^{-1}\one_{R_j}\one_{R_j}^\top\)
be the orthogonal projection of \(\C^n\) onto \(\C\one_{R_j}\).
Then \(p_jS=\one_{R_j}\one_{C_j}^\top\). Since the sets \(R_j\) are
pairwise disjoint, the projections \(p_j\) are mutually orthogonal.
Thus \(I_n+\sum_j(t_j-1)p_j\) is unitary. Its product with \(S\)
is the matrix in the statement. Its entries are \(t_j\) on \(R_j\times C_j\)
and agree with those of \(S\) elsewhere. If \(S\) is complex and equal
to a constant \(c_j\in\T\) on \(R_j\times C_j\), apply the same argument
to \(p_jS=c_j\one_{R_j}\one_{C_j}^\top\).
\end{proof}

In the equality case, each row outside \(R\) has sum zero on \(C\)
and each column outside \(C\) has sum zero on \(R\). If both sets
are proper, both side lengths are therefore even. If the first row
and column of \(S\) consist of ones, then \(1\in R\cap C\) for every
all-one rectangle \(R\times C\) of area \(n\) in \(S\).
In particular, two such rectangles cannot be disjoint on both sides.
More generally, if \(R_1\times C_1\) and \(R_2\times C_2\) are all-one
rectangles of area \(n\), taking the scalar product of the two vectors
\(S^\top\one_{R_i}=|R_i|\one_{C_i}\) gives
\(n|R_1\cap R_2|=|R_1||R_2||C_1\cap C_2|\). Thus the row sets are
disjoint if and only if the column sets are.

A sign submatrix on \(R\times C\) of rank one has the form
\(S_{ij}=u_i v_j\) with \(u_i,v_j\in\{1,-1\}\). Indeed,
for any fixed \((k,\ell)\in R\times C\) we may take
\(u_i=S_{i\ell}\), \(v_j=S_{k\ell}S_{kj}\), since all \(2\times2\)
minors vanish. Multiplying the corresponding rows and columns by
these signs makes the submatrix all ones. For rectangles disjoint
on both sides the sign changes can be made simultaneously. Thus
Lemma~\ref{trade} also allows independent phase changes on rank-one
submatrices of area \(n\) disjoint on both sides.

\paragraph{The entries outside the rectangles.}
For fixed rectangles \(R_j\times C_j\) as in
Theorem~\ref{rectangles}(iii), put \(B=\sum_j\one_{R_j}\one_{C_j}^\top\).
Let \(A\) be zero on these rectangles and have entries in \(\{1,-1\}\)
elsewhere. Then \(A+B\) is Hadamard if and only if
\[
 A\one_{C_j}=0\quad(1\le j\le s),\qquad
 AA^\top=nI_n-\sum_{j=1}^s |C_j|\one_{R_j}\one_{R_j}^\top .
\]
Indeed, the first equations follow from
\(S\one_{C_j}=|C_j|\one_{R_j}\) in Lemma~\ref{trade}, applied to
\(S=A+B\). They imply \(AB^\top=0\), and the sum on the
right is \(BB^\top\). Expanding \((A+B)(A+B)^\top\) gives the
second equation and the converse.

\begin{lemma}\label{phaseclasses}
Let \(H(t)\) be obtained from a real Hadamard matrix \(S\) of order
\(n\) by multiplying by \(t\in\T\) the entries of \(s\ge1\) rank-one
submatrices of area \(n\), disjoint on both sides.
If one submatrix is an entire row or column, all \(H(t)\) are
equivalent. Otherwise the matrices \(H(e^{i\theta})\) are pairwise
inequivalent for \(0\le\theta\le\pi/2\) if \(s=1\), and for
\(0\le\theta\le\pi/4\) if \(s\ge2\).
\end{lemma}
\begin{proof}
Recall that Haagerup's set \cite{Haagerup}
\[
 \Lambda(H)=\left\{\frac{H_{ij}H_{k\ell}}{H_{i\ell}H_{kj}}
                  \ \middle|\ i,j,k,\ell\in[n]\right\}
\]
is invariant under Hadamard equivalence. Indeed, multiplying rows
and columns by phases leaves each quotient unchanged, and permuting
rows or columns only permutes the indices. Write \(H(t)_{ij}=S_{ij}t^{b_{ij}}\),
where \(b_{ij}=1\) on the
chosen rectangles and \(b_{ij}=0\) elsewhere. Each quotient equals
\(\pm t^m\), with \(m=b_{ij}+b_{k\ell}-b_{i\ell}-b_{kj}\).
Let \(D\) be the maximum of \(|m|\). For one rectangle \(R\times C\)
we have
\[
 m=\big((\one_R)_i-(\one_R)_k\big)
   \big((\one_C)_j-(\one_C)_\ell\big).
\]
Thus \(D=1\) if \(R,C\) are proper subsets of \([n]\). Otherwise
\(H(t)\) is obtained by multiplying a single row or column by \(t\).
For \(s\ge2\), choosing \((i,j),(k,\ell)\) in two distinct
rectangles gives \(m=2\), so \(D=2\). If \(D>0\) and
\(0\le\theta\le\pi/(2D)\), then
\[
 \min_{\lambda\in\Lambda(H(e^{i\theta}))}
          |\operatorname{Re}\lambda|=\cos(D\theta).
\]
Since the right hand side is strictly decreasing on this interval,
the assertion follows.
\end{proof}

For example, for \(T(t)\) in \eqref{probe} the quotient on rows and
columns \(1,2\) is \(t\).

\begin{proof}[Proof of the forward implications in Theorem~\ref{criteria}]
Let \(S\) be a real Hadamard matrix of order \(n\ge3\).
Multiplying each column by its first entry, we may assume that
\(S_{1j}=1\) for all \(j\). By orthogonality, the set
\(C=\{j\in[n]\mid S_{2j}=1\}\) has \(n/2\) elements. In particular,
\(n\) is even, hence \(n\ge4\). Replace the entries of \(S\) on
\(\{1,2\}\times C\) by \(t\in\T\). The third row still contains both
\(1\) and \(-1\). Lemmas~\ref{trade} and~\ref{phaseclasses} prove (1) for
\(t=e^{i\theta}\), \(0<\theta<\pi/2\). This is the row version of
Sz\"oll\H{o}si's two-column deformation
\cite[Lemma~3.4]{SzParam}. See also \cite{Goy}.

For (2) let \(S\) be a real symmetric Hadamard matrix of order \(n\ge3\).
We seek a rectangle \(R\times C\) with \(R\cap C=\varnothing\),
so that we may vary it and its transpose simultaneously.
Two of the diagonal entries agree. Permuting rows and columns
simultaneously, we may assume that \(S_{11}=S_{22}=d\).
Conjugating \(S\) by
\(\operatorname{diag}(1,-dS_{12},S_{13},\ldots,S_{1n})\), we may
further assume that \(S_{12}=-d\) and \(S_{1j}=1\) for \(j>2\).
The first two rows differ in columns \(1,2\), so all \(n/2\) columns
on which they agree belong to \([n]\setminus\{1,2\}\). Put
\[
 R=\{1,2\},\qquad C=\{j\in[n]\setminus R\mid S_{2j}=1\}.
\]
By symmetry, the entries on \(R\times C\) and \(C\times R\) are
all equal to \(1\). Replacing them by the same \(t\) preserves
symmetry, and the submatrix on \(R\times R\) contains both \(1\) and \(-1\).
The two rectangles are disjoint on both sides, so the lemmas
give (2) for \(t=e^{i\theta}\), \(0<\theta<\pi/4\).
\end{proof}

For comparison, Goyeneche and Turek \cite[Section~IV]{GT} use
conjugate phases on corresponding columns and rows to preserve
self-adjointness for matrices with constant diagonal. Here we use
equal phases to preserve symmetry.

Theorem~\ref{criteria} requires infinitely many matrices. If the three
entries are prescribed to be \(1,-1,t_0\) with \(\operatorname{Re}t_0\)
irrational, a single matrix suffices.

\begin{corollary}\label{onesolution}
Let \(n\ge3\) and fix \(t_0\in\T\) with irrational real part,
for instance \(t_0=e^{i\pi/4}\). A real Hadamard matrix of order
\(n\) exists if and only if there is a complex Hadamard matrix of
order \(n\) with set of entries \(\{1,-1,t_0\}\). A real symmetric
Hadamard matrix of order \(n\) exists if and only if such a complex
Hadamard matrix can be chosen symmetric.
\end{corollary}
\begin{proof}
Both constructions above allow \(t=t_0\). Conversely, replace
\(t_0\) by a variable \(t\in\T\). Each inner product of distinct
rows has the form \(\alpha+\beta t+\gamma\bar t\) with
\(\alpha,\beta,\gamma\in\Z\).
Its vanishing at \(t_0\) gives \(\beta=\gamma\) and
\(\alpha+2\beta\operatorname{Re}t_0=0\). Hence
\(\alpha=\beta=\gamma=0\) and we may
take \(t=1\). Replacing all occurrences of one entry preserves
symmetry.
\end{proof}

In Corollary~\ref{onesolution} it would not suffice to assume
\(t_0\ne\pm1\). For example, let \(N\) be the symmetric
Paley conference matrix of order six \cite{Paley}.
Then \((N+iI_6)(N-iI_6)=6I_6\), so \(N+iI_6\) is a symmetric
complex Hadamard matrix with entries \(1,-1,i\), whereas no real
Hadamard matrix of order six exists.

The restriction \(n\ge3\) in Theorem~\ref{criteria} is necessary
since every complex Hadamard matrix of order two is equivalent to
\(\left(\begin{smallmatrix}1&1\\1&-1\end{smallmatrix}\right)\),
as is seen by making its first row and column constant equal to \(1\).

\paragraph{Prescribing a rectangle in a product.}
In both parts of Theorem~\ref{large} the Hadamard matrix is a product
\(H=\mathcal LG\mathcal R\) as in Lemma~\ref{rectlift} below, and we
work backwards from the desired rectangle. Let \(r,r'\) be two orthogonal sign
rows of length \(n\), and let \(C=\{j:r_j=r'_j\}\). Then \(|C|=n/2\) and
\[
 u=\tfrac12(r+r'),\qquad w=\tfrac12(r-r'),\qquad
 \supp u=C,\quad \supp w=[n]\setminus C.
\]
A row is orthogonal to \(r,r'\) if and only if it is orthogonal to
\(u,w\). Thus, to make two rows of a real Hadamard matrix
agree precisely on a given half of the columns, it suffices to
make their sum vanish on the other half. For \(c\) rows of a matrix
of order \(N\) we seek a signed sum of these rows with support of size
\(N/c\). This attains the lower bound of \'O Cath\'ain and Wanless
\cite[Lemma~6]{OW}.

\begin{lemma}\label{rectlift}
Let \(G,\mathcal L,\mathcal R\) be real matrices of order \(N\) with
\[
 GG^\top=(N/4)I,\qquad
 \mathcal L\mathcal L^\top=\mathcal R\mathcal R^\top=2I.
\]
Suppose \(H=\mathcal L G\mathcal R\) has entries in \(\{1,-1\}\).
Let \(u\in\R^N\) be such that \(x=\mathcal L u\) has entries
\(0,\pm1\) and nonempty support \(I_0\). If
\[
 \supp(u^\top G\mathcal R)\subseteq J_0,\qquad |I_0||J_0|\le N,
\]
then \(\supp(u^\top G\mathcal R)=J_0\) and \(|I_0||J_0|=N\). After row and column sign
changes, \(H\) is a real Hadamard matrix with ones on
\(I_0\times J_0\). Multiplying this rectangle by \(t\in\T\) amounts
to replacing \(G\) by \((I+(t-1)p_u)G\), where \(p_u\) is the
orthogonal projection onto \(\C u\).
\end{lemma}
\begin{proof}
We have \(HH^\top=NI\) and \(x^\top H=2u^\top G\mathcal R\).
Put \(c=|I_0|\). Each coordinate of \(x^\top H\) is a sum of \(c\)
signs, and it vanishes outside \(J_0\). Hence
\[
 Nc=\|x^\top H\|^2\le |J_0|c^2\le Nc.
\]
Thus equality holds throughout, and in each column of \(J_0\) all
\(c\) summands have the same sign. Hence \(H_{ij}=x_i y_j\) on the
rectangle, where \(y=H^\top x/c\). Now
\(\mathcal L p_uG\mathcal R=xy^\top\), since \(c=2\|u\|^2\). Signing the rows in \(I_0\) by \(x_i\) and
the columns in \(J_0\) by \(y_j\) gives the assertion.
\end{proof}

Given \(x\), put \(u=\mathcal L^\top x/2\). For fixed
\(\mathcal L,\mathcal R\) the equations \(u^\top G\mathcal R e_j=0\)
for \(j\notin J_0\) are linear in \(G\). They involve just two rows
of \(G\) in the lift in Section~\ref{ordsection} and one row of \(G\)
in Section~\ref{sec:border}.
We use the following lemma to complete the matrix.

\begin{lemma}\label{completion}
Let \(T\) be a real square matrix, \(E\) a real matrix with the
same number of rows, and \(Z\) a real square matrix. Suppose that for
some \(\mu,\lambda>0\),
\[
 TT^\top+EE^\top=\mu I,\qquad E^\top E=\lambda I,\qquad TE=EZ .
\]
Then the unique choice of \(X\) for which
\(\left(\begin{smallmatrix}X&E^\top\\ E&T\end{smallmatrix}\right)\)
has row Gram matrix \(\mu I\) is \(X=-Z^\top\).
\end{lemma}
\begin{proof}
Orthogonality between the two sets of rows forces \(X=-Z^\top\),
since \(E\) has independent columns. In an orthonormal basis beginning
with the columns of \(E/\sqrt\lambda\), write
\(T=\left(\begin{smallmatrix}Z&B\\0&D\end{smallmatrix}\right)\).
The first identity gives \(DD^\top=\mu I\) and \(BD^\top=0\),
so \(B=0\). Thus \(ZZ^\top=(\mu-\lambda)I\), hence
\(Z^\top Z=(\mu-\lambda)I\) since \(Z\) is square, and the upper rows
have Gram matrix \(Z^\top Z+E^\top E=\mu I\).
\end{proof}

In both constructions the sums and differences come from
\(F_2=\left(\begin{smallmatrix}1&1\\1&-1\end{smallmatrix}\right)\).
If exactly one entry of a \(2\times2\) matrix \(M\) is \(\pm1\) and
the other three are zero, then \(F_2 M F_2\) has entries in \(\{1,-1\}\).
Its rows agree in both columns if the nonzero entry is in the first row
of \(M\), and disagree in both otherwise.

\section{The classification of three-entry patterns}\label{sec:patterns}

In a continuous family of three-entry complex Hadamard matrices
on an interval, the partition of the positions according to equality
of entries is constant. Indeed, fix a point of the interval and take
disjoint neighborhoods of the three values. For nearby parameters
each entry remains in its original neighborhood. Since exactly
three values occur, there is just one in each neighborhood.
The partition is therefore locally constant, hence constant.
If the family remains nonconstant after normalization, the same
pattern has infinitely many normalized realizations and
Theorem~\ref{rectangles} applies.

Let \(P=(p_{ij})_{i,j\in[n]}\) be a three-entry pattern of order
\(n\ge3\), and let \(E_a,E_b,E_c\) be the three matrices defined in
the introduction. For \(z_a,z_b,z_c\in\T\) put
\[
 H=z_aE_a+z_bE_b+z_cE_c,\qquad
 G=\big(\operatorname{Re}(z_u\overline{z_v})\big)_{u,v\in\{a,b,c\}}.
\]
We regard \(\C\) as a real inner product space with scalar product
\(\operatorname{Re}(z\bar w)\). Thus \(G\) is the real Gram matrix
of \(z_a,z_b,z_c\).

\paragraph{The real parts of the orthogonality equations.}
For \(i<j\) and \(u\ne v\) let
\[
 m_{uv}(i,j)=\#\{k\in[n]\mid\{p_{ik},p_{jk}\}=\{u,v\}\}.
\]
For each pair of distinct rows of \(P\) we record the three counts
\((m_{ab}(i,j),m_{ac}(i,j),m_{bc}(i,j))\). Their sum is the number
of positions where the two rows differ. We do the same for the
columns, using \(P^\top\) in place of \(P\). The resulting
\(2\binom n2=n(n-1)\) triples, in any order, are the rows of a
matrix \(M\) with three columns, indexed by \(ab,ac,bc\). Note that
\(m_{uv}=m_{vu}\).

An agreement contributes \(1\) to the real part of the inner
product, and a comparison of \(u\) with \(v\) contributes \(G_{uv}\)
in either order. Thus the real parts of all inner products of
distinct rows and of distinct columns vanish if and only if
\begin{equation}\label{eq:counts}
 M\begin{pmatrix}1-G_{ab}\\1-G_{ac}\\1-G_{bc}\end{pmatrix}
    =n\one_{n(n-1)},\qquad G_{aa}=G_{bb}=G_{cc}=1 .
\end{equation}

For example, in the pattern of \eqref{probe}, rows \(1,2\) give the
triple \((1,1,1)\), and rows \(1,3\) give \((2,0,0)\). The two
corresponding equations in \eqref{eq:counts} are
\[
 (1-G_{ab})+(1-G_{ac})+(1-G_{bc})=4,\qquad 2(1-G_{ab})=4.
\]
They give \(G_{ab}=-1\) and \(G_{ac}+G_{bc}=0\), leaving just
one free real variable. The next lemma shows that whenever there
is a realization, the real equations leave at most one free variable.

\begin{lemma}\label{rankone}
If \(P\) admits a realization, then \(\rank M\ge2\).
\end{lemma}
\begin{proof}
Fix a realization \(H\). If \(\rank M\le1\), all rows of \(M\) are
multiples of one vector. By \eqref{eq:counts} each row has scalar
product \(n\ne0\) with the same vector. The rows are therefore
equal, say to
\((m_{ab},m_{ac},m_{bc})\). At least two of these numbers are positive.
Otherwise some symbol \(u\) occurs in no comparison of unequal
symbols. Then \(E_u\) is constant along every row and every column,
contrary to the assumption that all three symbols occur.

The matrix \(U=HH^\top/n\) is symmetric and unitary, since
\(H/\sqrt n\) and its transpose are unitary. For distinct standard
basis vectors \(e_i,e_j\) of \(\C^n\) we have
\[
 (e_i-e_j)^\top U(e_i-e_j)
 =\frac1n\sum_{k=1}^n(H_{ik}-H_{jk})^2
 =\frac1n\sum_{u<v}m_{uv}(z_u-z_v)^2=2\lambda ,
\]
where \(\lambda\) is independent of \(i,j\), and we use the order
\(a<b<c\). Since
\((z_u-z_v)^2=-z_uz_v|z_u-z_v|^2\) and
\(\sum_{u<v}m_{uv}|z_u-z_v|^2=2n\) by \eqref{eq:counts},
\(\lambda\) is a convex combination of \(-z_az_b,-z_az_c,-z_bz_c\).
These points of \(\T\) are distinct, and at least two coefficients
are positive. Hence \(|\lambda|<1\).

On the other hand, \(U_{ii}+U_{jj}-2U_{ij}=2\lambda\) for \(i\ne j\).
Let \(x\in\C^n\) have coordinates \(x_i=(U_{ii}-\lambda)/2\) and
put \(e=\one_n\). Then
\[
 U-\lambda I_n=xe^\top+ex^\top .
\]
The right hand side has rank at most two. Since \(n\ge3\),
\(\lambda\) is an eigenvalue of the unitary \(U\), a contradiction.
\end{proof}

\begin{proof}[Proof of Theorem~\ref{rectangles}]
Suppose (iii) holds. By Lemma~\ref{trade}, \(H(t)=A+tB\) is Hadamard
for every \(t\in\T\). Distinct values of \(t\) give nonproportional
matrices, since the entries at \(a\) are all \(1\) and the symbol
\(c\) occurs. Excluding \(t=\pm1\) gives (ii), which implies (i).

Assume (i). We first show that two symbols must be assigned
opposite values in every realization. For any realization the
points \(z_a,z_b,z_c\) span \(\R^2\),
since a real line through the origin meets \(\T\) in only two points.
Thus \(G\) has rank two. Two triples with the same Gram matrix differ
by an orthogonal transformation of \(\R^2\). For normalized
realizations this transformation fixes \(1\), the value assigned to
\(p_{11}\), so it is either the identity or complex conjugation.
Consequently five distinct normalized realizations give at least
three distinct Gram matrices.

If \(M\) had rank three, \eqref{eq:counts} would determine all
three off-diagonal entries of \(G\) uniquely. Thus \(\rank M=2\)
by Lemma~\ref{rankone}. The real symmetric solutions of
\eqref{eq:counts} form an affine line. Of three distinct Gram
matrices on this line, denote the middle one by \(G\) and the
other two by \(G_-,G_+\).

Let \(0\ne v\in\ker G\subset\R^3\). Since \(G\) is a strict convex
combination of \(G_-\) and \(G_+\), positivity gives
\(v^\top G_-v=v^\top G_+v=0\), hence \(G_-v=G_+v=0\).
Thus every matrix on the line annihilates \(v\). The nonzero
symmetric matrix \(D=G_+-G_-\) has zero diagonal, so
\[
                 0=\det D=2D_{ab}D_{ac}D_{bc}.
\]
Permuting the symbols if necessary, we may assume that \(D_{ab}=0\).
At least one of
\(D_{ac},D_{bc}\) is nonzero, whence \(Dv=0\) implies \(v_c=0\).
Since \(v\in\ker G\), we have \(v_a z_a+v_b z_b=0\). The distinct
unit vectors \(z_a,z_b\) are therefore opposite, and \(v_a=v_b\ne0\).
Every matrix on the line annihilates \((1,1,0)^\top\) and has
diagonal entries one. Hence the line consists precisely of the
matrices
\[
 G(x)=\begin{pmatrix}1&-1&x\\-1&1&-x\\x&-x&1\end{pmatrix},
 \qquad x\in\R .
\]

The positive semidefinite part of this line is the segment
\(-1\le x\le1\). Indeed, the principal minor \(1-x^2\) must be
nonnegative, and \(G(\operatorname{Re}t)\) is the Gram matrix of
\(1,-1,t\) for every \(t\in\T\). At either endpoint two of these
three numbers coincide.

It follows that every realization has the form \(z_aH(t)\), where
\(H(t)=A+tB\) and \(t=z_c/z_a\ne\pm1\). To see that the whole
family is Hadamard, observe that \(G(\operatorname{Re}t)\) is a
solution of \eqref{eq:counts}, so
\(\operatorname{Re}(H(t)H(t)^*)=nI_n\) for all \(t\in\T\).
The entrywise imaginary part is
\[
          (\operatorname{Im}t)(BA^\top-AB^\top).
\]
For at least one nonreal \(t\) this vanishes. Hence \(BA^\top=AB^\top\),
so \(H(t)\) is Hadamard for every \(t\in\T\), including \(t=1\).

It remains to determine the positions of \(t\). The functions
\(1,t,\bar t\) on \(\T\) are linearly independent. Hence
\(H(t)H(t)^*=nI_n\) gives \(AA^\top+BB^\top=nI_n\), and
\(H(t)^*H(t)=nI_n\) gives \(A^\top B=0\).
Multiplying the first equality on the right by \(B\) yields
\(BB^\top B=nB\).

Let \(\sigma_i=\{k\in[n]\mid B_{ik}=1\}\) be the support of row \(i\)
of \(B\). If \(k\in\sigma_i\cap\sigma_j\) and \(\ell\in\sigma_j\), then
\[
 nB_{i\ell}=(BB^\top B)_{i\ell}\ge B_{ik}B_{jk}B_{j\ell}=1.
\]
Thus two intersecting row supports coincide. For each distinct
nonempty support \(C\), let \(R(C)=\{i\in[n]\mid\sigma_i=C\}\).
Consequently
\[
 B=\sum_C\one_{R(C)}\one_C^\top ,
\]
where the sum is over the distinct nonempty supports. The sets
\(R(C)\) are pairwise disjoint, as are the sets \(C\). For
\((i,\ell)\in R(C)\times C\) the sum defining
\((BB^\top B)_{i\ell}\) counts exactly the pairs
\((j,k)\in R(C)\times C\). Hence \(|R(C)||C|=n\). This proves (iii).

Finally, suppose (iii) holds, hence (i). We have shown that
\(z_a=-z_b\) in every realization. If either
\(a\) or \(b\) could take the place of \(c\) in (iii), setting \(t=i\)
for that choice would give a realization with \(z_a\ne-z_b\).
Thus \(c\) is uniquely determined. Interchanging \(a\) and \(b\)
replaces \(A+B\) by \(-H(-1)\) and leaves \(B\) unchanged.
\end{proof}

\begin{proof}[Proof of the converse implications in Theorem~\ref{criteria}]
Normalizing a complex Hadamard matrix by dividing it by its
\((1,1)\) entry preserves symmetry and its equivalence class.
Thus infinitely many inequivalent matrices give infinitely many
distinct normalized matrices. There are only finitely many patterns
of order \(n\), so one of them admits at least five distinct
normalized realizations. By Theorem~\ref{rectangles}, \(H(1)=A+B\)
is a real Hadamard matrix. In case~(2) the pattern is symmetric,
so \(A\) and \(B\) are symmetric as well.
\end{proof}

By Lemma~\ref{phaseclasses}, a family in Theorem~\ref{rectangles}
contains infinitely many inequivalent matrices unless the positions
of \(t\) constitute a single row or column. In the latter case all
its members are equivalent.

\paragraph{The number of normalized realizations.}
For a fixed three-entry pattern \(P\), the realizations \(H\)
satisfying \(h_{11}=1\) occur in conjugate pairs \(H,\overline H\),
and \(\overline H\ne H\) since three distinct unimodular numbers
cannot all be real. By Theorem~\ref{rectangles}, a pattern thus has
either zero, two, four or infinitely many normalized realizations.
All four cases occur, even for symmetric patterns. A pattern with two
equal rows has none, and the pattern in \eqref{probe} has infinitely
many.

For an example with exactly two, let \(\omega\) be a primitive cube
root of unity. The Fourier matrix \((\omega^{ij})_{i,j\in\F_3}\) is
symmetric and has three distinct entries. In a normalized realization
of its pattern the first two rows are \((1,1,1)\) and \((1,z_b,z_c)\).
Their orthogonality gives \(1+z_b+z_c=0\), hence
\(\{z_b,z_c\}=\{\omega,\bar\omega\}\).

For an example with exactly four, let \(\zeta\) be a primitive
fifth root of unity and index the rows and columns by
\(\F_5=\Z/5\Z\), starting with \(0\). The matrices
\[
       H_u=\big(\zeta^{u(i-j)^2}\big)_{i,j\in\F_5},
                    \qquad u\in\F_5\setminus\{0\},
\]
are four distinct normalized realizations of the same symmetric
pattern, since the squares in \(\F_5\) are \(0,1,4\). Dividing row \(i\)
by \(\zeta^{ui^2}\) and column \(j\) by \(\zeta^{uj^2}\) gives
\((\zeta^{-2uij})_{i,j\in\F_5}\), a row permutation of the Fourier
matrix. Thus the four normalized realizations are equivalent.
Since no real Hadamard matrix of order five exists, Theorem~\ref{rectangles}
shows that these are all the normalized realizations of this pattern.
In particular, the number \emph{five} in Theorem~\ref{rectangles}(i)
cannot be replaced by four.

It also follows from Theorem~\ref{rectangles} that if no real
Hadamard matrix of order \(n\) exists, there are only finitely many
normalized three-entry complex Hadamard matrices of that order. For two distinct entries \(1,w\), finiteness
holds in every order \(n\ge2\), since orthogonal rows differing in
\(h\) positions satisfy \(h(1-\operatorname{Re}w)=n\). For the
connection with symmetric designs see \cite{CG,Sz}.

\paragraph{Related results.}
Chan \cite{Chan} studied matrices with three entries specified by
the diagonal, edges and nonedges of a primitive strongly regular
graph. Sz\"oll\H{o}si \cite[Corollary~3.4.13 and Theorem~3.4.18]{Sz}
constructed one-parameter families in square orders and examples in
odd orders. In order six, Huang, Liang and Chen
\cite[Theorems~1 and~4]{HLC} proved the conjecture of Liang, Chen,
Long and Qiu \cite{LCLQ} that the three-entry complex Hadamard
matrices belong to exactly two equivalence classes, represented by
Tao's matrix and Di\c{t}\u{a}'s matrix \(D_0\).

\section{A counterexample to Craigen's \texorpdfstring{\(2\times2\)}{2 by 2} block conjecture}\label{sec:craigen}

In this section we disprove Craigen's conjecture that every real
Hadamard matrix of order greater than one is paired.
We construct a paired real Hadamard matrix of order \(36\) and show
that changing the signs of the entries in a single \(6\times6\)
submatrix of ones yields an unpaired Hadamard matrix.

In Craigen's formulation each \(2\times2\) block must have rank two. For a sign matrix
of order two this is equivalent to the product of its entries
being \(-1\), hence to the matrix being Hadamard.
For the conjecture see \cite{CraigenRG}, and for Lecnik's verification
through order \(28\) see also \cite[Remark~2.2.18]{Sz}.

Write \([H]\) for the equivalence class of a complex Hadamard matrix
\(H\). We give the set of classes of a fixed order the quotient
topology. It is Hausdorff since the group of row and column
permutations and phase multiplications is compact. A class is real
if it contains a real matrix.

\begin{lemma}\label{circle}
Let \(S\) be a real Hadamard matrix of order \(n\), and let
\(R,C\subset[n]\) satisfy \(|R|,|C|\ge3\), \(|R||C|=n\) and
\(S_{ij}=1\) for \((i,j)\in R\times C\). For \(t\in\T\) put
\(H(t)=S+(t-1)\one_R\one_C^\top\). Suppose that \(H(1)\) is paired and
\(H(-1)\) is unpaired. Then the following hold.
\begin{enumerate}
\setlength{\itemsep}{1pt}
\item \(H(t)\) is paired if and only if \(t=1\).
\item The only real classes among the \([H(t)]\) are \([H(1)]\) and
\([H(-1)]\), and these two are distinct.
\item The map \(t\mapsto[H(t)]\) embeds the unit circle in the space
of equivalence classes.
\end{enumerate}
\end{lemma}
\begin{proof}
Each \(H(t)\) is a complex Hadamard matrix by Lemma~\ref{trade}.
For a \(2\times2\) submatrix
\(\left(\begin{smallmatrix}a&b\\c&d\end{smallmatrix}\right)\)
of \(H(t)\), the two rows are orthogonal if and only if
\(ad/(bc)=-1\). By the proof of Lemma~\ref{phaseclasses},
this quotient has the form \(\pm t^m\), with \(m\in\{-1,0,1\}\).
If \(t\ne\pm1\), the equality forces \(m=0\), so the same positions
give a Hadamard submatrix of \(H(-1)\). Hence any pairing of
\(H(t)\) would also be a pairing of \(H(-1)\), a contradiction.
This proves (1).

Suppose that \(H(t)\) is equivalent to a real matrix or to another
member of the family. After permuting the rows and columns of the
second matrix, denote it by \(Y\) and write
\(Y_{ij}=\alpha_i\beta_j H(t)_{ij}\), where \(\alpha_i,\beta_j\in\T\).
In each matrix the nonreal entries lie in at most \(|R|\le n/3\) rows
and at most \(|C|\le n/3\) columns. Hence some row \(r\) and some
column \(c\) consist of \(\pm1\) entries in both matrices. It follows that
\[
 \alpha_i\beta_j
 =\frac{(\alpha_i\beta_c)(\alpha_r\beta_j)}{\alpha_r\beta_c}
 \in\{1,-1\}\qquad(i,j\in[n]).
\]
Thus the equivalence can be effected by permutations and sign
changes. In particular, \(Y\) is real if and only if \(t=\pm1\).
Since these operations preserve the pairing property, \(H(1)\)
and \(H(-1)\) are inequivalent. This proves (2).

If \(H(t)\) and \(H(u)\) are equivalent and \(t\ne\pm1\), the
permutations must carry the nonreal entries of one matrix onto
those of the other. Hence \(u=\pm t\). If \(u=-t\), the same
signed permutations carry \(H(1)\) to \(H(-1)\), a contradiction.
Thus \(t\mapsto[H(t)]\) is a continuous injection of the compact
space \(\T\) into a Hausdorff space and is therefore an embedding.
This proves (3).
\end{proof}

\begin{theorem}\label{unpaired}
There is a family \(H(t)\), \(t\in\T\), of complex Hadamard matrices of
order \(36\) with entries in \(\{1,-1,t\}\). For \(t\ne\pm1\) all three
values occur and the positions of \(t\) form a single \(6\times6\)
rectangle. The matrix \(H(t)\) is paired if and only if \(t=1\).
In particular, \(H(-1)\) is an unpaired real Hadamard matrix.
The only real classes among the \([H(t)]\) are \([H(1)]\) and
\([H(-1)]\). The map \(t\mapsto[H(t)]\) embeds the unit circle
in the space of equivalence classes.
\end{theorem}
\begin{proof}
By Lemma~\ref{circle} it suffices to exhibit a paired real Hadamard
matrix \(H(1)\) of order \(36\) with a \(6\times6\) submatrix of ones
such that the matrix \(H(-1)\), obtained by changing the signs of the
entries of this submatrix, is unpaired. We first describe the test
by which we show that a matrix is unpaired.
Let \(P_1,P_2,P_3\) be three distinct row pairs in a pairing of a real
Hadamard matrix \(M\) of order \(36\). Then
\begin{equation}\label{eq:triple36}
  \sum_{j=1}^{36}\ \prod_{r\in P_1\cup P_2\cup P_3}M_{rj}=0 .
\end{equation}
Indeed, for each column pair the product of the two corresponding
summands is \((-1)^3=-1\), since each \(2\times2\) block has product
of entries \(-1\). Thus the summands cancel in pairs.

\begin{samepage}
Let \(\mathcal L_0\) consist of the empty list. For \(0\le k<18\)
and each \(L\in\mathcal L_k\), let \(i\) be the least unused row
index. Append \(P_3=\{i,j\}\) for each unused \(j\ne i\) for which
\eqref{eq:triple36} holds for all distinct \(P_1,P_2\) in \(L\).
The resulting lists form \(\mathcal L_{k+1}\).
Thus \(|\mathcal L_1|=35\) and \(|\mathcal L_2|=35\cdot33=1155\),
since \eqref{eq:triple36} first applies to the third pair.
If \(M\) is paired, following that pairing gives a list in
every \(\mathcal L_k\).
\par\end{samepage}

Number rows and columns from \(1\) to \(36\). Writing \(+\) for \(1\)
and \(-\) for \(-1\), put
\begingroup
\setlength{\arraycolsep}{1.18pt}
\renewcommand{\arraystretch}{.87}
\[
H(t)=\left(\hspace{2pt}
\vcenter{\hbox{\footnotesize\(\begin{array}{@{}*{6}{c}@{\hspace{5pt}}*{6}{c}@{\hspace{5pt}}*{6}{c}@{\hspace{8pt}}*{6}{c}@{\hspace{5pt}}*{6}{c}@{\hspace{5pt}}*{6}{c}@{}}
t&t&t&t&t&t&+&+&+&+&+&+&+&+&+&+&+&+&+&+&+&+&+&+&+&+&+&+&+&+&+&+&+&+&+&+\\
t&t&t&t&t&t&-&+&-&+&+&-&-&-&+&+&+&+&-&-&-&-&-&-&+&-&+&-&-&+&+&+&-&-&-&-\\
t&t&t&t&t&t&-&-&+&-&+&+&-&-&-&-&-&+&-&-&+&+&-&-&-&+&-&+&+&+&-&-&-&-&+&+\\
t&t&t&t&t&t&+&-&-&+&-&+&-&-&+&-&-&-&+&+&-&-&-&+&-&+&-&-&-&-&-&+&+&+&-&+\\
t&t&t&t&t&t&-&+&-&-&-&-&+&+&-&-&+&-&+&-&+&+&+&+&+&-&-&-&-&-&-&-&-&+&+&-\\
t&t&t&t&t&t&+&-&+&-&-&-&+&+&-&+&-&-&-&+&-&-&+&-&-&-&+&+&+&-&+&-&+&-&-&-\\[2pt]
+&-&-&+&+&-&-&-&-&+&-&+&+&+&+&+&+&-&-&+&-&+&-&-&-&+&-&-&+&+&+&-&-&+&+&-\\
+&+&-&-&+&-&+&-&-&-&+&-&-&-&-&+&+&-&-&+&+&+&+&+&-&+&+&-&-&-&+&+&-&-&+&+\\
+&+&+&-&-&-&+&+&-&-&+&+&+&+&-&-&-&-&-&+&-&+&-&-&+&-&-&+&-&+&+&+&-&+&-&+\\
+&-&-&+&-&+&+&+&-&-&-&-&-&-&-&+&-&-&-&-&-&+&-&+&+&+&+&+&+&+&-&+&+&+&+&-\\
+&+&-&+&-&-&-&+&+&-&+&+&-&+&+&-&+&-&-&-&+&-&-&+&-&+&+&+&-&-&+&-&+&+&-&-\\
+&+&-&-&+&-&+&+&-&+&-&+&+&-&+&+&-&+&-&-&+&+&+&-&+&+&-&+&-&-&-&-&+&-&-&-\\[2pt]
+&-&-&-&+&+&-&+&-&-&+&+&-&+&+&+&-&-&+&+&+&-&+&+&-&-&-&+&+&+&-&+&-&-&-&-\\
+&-&+&-&+&-&-&+&-&-&+&+&+&-&-&-&-&+&+&-&-&-&+&-&-&+&+&-&+&-&+&+&+&+&+&-\\
+&-&+&-&+&-&-&-&+&-&+&-&+&+&+&+&-&-&+&-&-&+&-&+&+&+&+&-&-&+&-&-&+&-&-&+\\
+&+&-&+&-&-&-&-&+&-&-&+&+&-&-&+&-&+&+&+&+&-&-&+&+&-&-&-&-&+&+&+&+&-&+&-\\
+&-&+&+&-&-&+&+&-&-&-&+&-&+&-&+&+&+&+&+&+&-&-&-&+&+&+&-&+&-&-&-&-&-&-&+\\
+&-&-&+&+&-&+&-&-&+&+&-&-&+&-&-&-&+&-&-&+&-&+&+&+&-&-&-&+&+&+&-&+&+&-&+\\[5pt]
+&-&+&-&+&-&+&-&+&-&-&+&-&-&+&-&+&+&-&+&-&-&+&+&+&-&+&+&-&+&-&-&-&+&+&-\\
+&-&+&+&-&-&+&-&+&+&+&-&+&-&-&+&+&-&+&-&+&-&+&-&-&+&-&+&-&+&-&+&-&+&-&-\\
+&-&+&-&-&+&+&-&-&+&+&+&-&+&-&+&+&+&+&-&-&+&-&+&-&-&-&+&-&-&+&-&+&-&+&-\\
+&+&+&-&-&-&-&-&-&+&-&-&+&+&+&+&-&+&-&-&+&-&-&+&-&-&+&+&+&-&-&+&-&+&+&+\\
+&+&+&-&-&-&-&+&+&+&-&-&-&+&-&-&+&+&-&+&-&+&+&+&-&+&-&-&+&+&-&+&+&-&-&-\\
+&-&+&+&-&-&-&+&-&+&-&-&-&-&+&-&-&-&+&+&+&+&+&-&-&-&+&+&-&+&+&-&+&-&+&+\\[2pt]
+&+&-&-&-&+&+&-&-&-&+&-&+&-&+&-&+&+&+&+&+&+&-&-&-&-&+&-&+&+&-&-&+&+&-&-\\
+&+&-&+&-&-&+&-&+&+&+&+&-&+&+&-&-&-&+&-&-&+&+&-&+&-&+&-&+&-&-&+&-&-&+&-\\
+&+&-&-&-&+&+&+&+&-&-&-&-&+&+&+&-&+&+&-&-&-&+&-&-&+&-&-&-&+&+&-&-&+&+&+\\
+&-&-&-&+&+&-&-&+&+&-&-&-&+&-&-&-&+&+&+&+&+&-&-&+&+&+&+&-&-&+&+&-&+&-&-\\
+&+&-&-&+&-&-&+&+&+&+&-&-&-&-&+&+&-&+&+&-&-&-&-&+&-&-&+&+&-&-&-&+&+&+&+\\
+&-&-&+&+&-&+&+&+&-&-&-&+&-&+&-&+&+&+&-&-&+&-&+&-&-&-&+&+&-&+&+&-&-&-&+\\[2pt]
+&-&+&-&-&+&-&-&+&-&-&+&-&-&+&+&+&-&-&-&+&+&+&-&+&-&-&-&+&-&+&+&+&+&-&+\\
+&-&-&+&-&+&-&-&-&-&+&-&+&+&+&-&+&+&-&+&-&-&+&-&+&+&-&+&-&-&-&+&+&-&+&+\\
+&-&+&-&-&+&+&+&+&+&+&-&+&-&+&-&-&-&-&+&+&-&-&+&+&+&-&-&+&-&+&-&-&-&+&-\\
+&-&-&+&-&+&-&+&+&+&+&+&+&-&-&+&-&+&-&+&-&+&+&+&-&-&+&-&-&-&-&-&-&+&-&+\\
+&-&-&-&+&+&+&+&+&+&-&+&+&+&-&-&+&-&-&-&+&-&-&-&-&-&+&-&-&+&-&+&+&-&+&+\\
+&+&-&-&-&+&-&-&-&+&-&+&+&-&-&-&+&-&+&-&-&-&+&+&+&+&+&+&+&+&+&-&-&-&-&+
\end{array}\)}}\hspace{2pt}\right).
\]
\endgroup
In \(H(1)\) the first row is constant equal to \(1\). Reading off the
sets of negative positions in rows \(2,\ldots,36\) gives \(35\) sets
of size \(18\), any two of which intersect in \(9\) positions. Thus
any two rows differ in \(18\) positions, proving \(H(1)H(1)^\top=36I_{36}\).
Since the first six rows and columns determine an all-one submatrix
of area \(36\), Lemma~\ref{trade} gives the assertion about \(H(t)\).

For \(H(1)=(h_{ij})\), pair columns \(j,j+18\) for \(1\le j\le18\).
Take the row pairs \(\{1,2\},\{19,20\}\) and \(\{i,i+18\}\)
for \(3\le i\le18\). The vectors \((h_{ij}h_{i,j+18})_{j=1}^{18}\)
are opposite for the two rows of each pair, so every block is Hadamard.

For \(M=H(-1)\), condition \eqref{eq:triple36} requires exactly
\(18\) columns with an odd number of negative entries in the six
rows. Enumerating the lists by computer gives the following counts.
\begingroup
\setlength{\arraycolsep}{4.5pt}
\[
\begin{array}{c|*{13}{r}}
 k&0&1&2&3&4&5&6&7&8&9&10&11&12\\ \hline
 |\mathcal L_k|&1&35&1155&19134&90944&67558&11784&1144&126&18&2&1&0
\end{array}
\]
\endgroup
Thus \(\mathcal L_{12}=\varnothing\), proving that \(M\) is unpaired.
\end{proof}

\section{Prescribing a rectangle by reflection}\label{ordsection}

We prove part~(a) of Theorem~\ref{large}. For odd \(q\ge3\), Kline
constructed a real Hadamard matrix of order \(8q\) from a paired real
Hadamard matrix of order \(2(q-1)\) and a symmetric or skew-symmetric
conference matrix of order \(q+1\) (see \cite[Section~4]{Survey}).
Every real conference matrix of this order is equivalent to one
of these two types \cite[Corollary~2.2]{DGS}. We show how to
preserve the pairing and lift the prescribed rectangle.

For complex Hadamard matrices, the pairing property is also known
as \(H_2\)-reducibility \cite{Karlsson6}.

Fix a row pair in a paired real Hadamard matrix. The two rows agree
in exactly one column of each column pair. By multiplying columns
by signs, we may assume that the first of these rows consists of
ones. Replacing the common ones by \(t\in\T\) then multiplies one
column of each affected \(2\times2\) block by \(t\), preserving the
pairing.

We shall prescribe just the agreements in the first quarter of
the columns of a Goethals--Seidel array.
We first show how the choice \eqref{alt} forces two of the four
defining matrices to coincide and reduces the orthogonality
equations to \eqref{gc}. We then give a different choice, which
applies to lengths for which no binary Golay pair exists. Finally we
prescribe only the four-row rectangle of the lift, which gives a
design of length \(15\).

\paragraph{The block circulant matrices.}
Our convention is that the circulant
with first row \((x_j)_{j\in\Z_d}\) has \((i,j)\) entry \(x_{j-i}\).
We use the same convention for matrices of blocks.
Let \(d,w\) be positive integers, with \(w>1\) odd. Put
\(\ell=2d+1\), \(m=2\ell w\). In the application \(w=(p+1)/2\)
and \(m=q-1\). Until Proposition~\ref{nonalternate} let \(A,B,C,D\in M_w(\R)\) be pairwise commuting
symmetric sign matrices satisfying
\[
 A^2+B^2+C^2+D^2=4wI_w,
\]
that is, symmetric Williamson-type matrices.
Following Cooper and Wallis \cite{CW1972,Survey}, we use the four
block columns of the matrix
\[
 \mathcal A=\begin{pmatrix}
 A&B&C&D\\ -B&A&D&-C\\ -C&-D&A&B\\ -D&C&-B&A
 \end{pmatrix}.
\]
The assumptions give \(\mathcal A^\top\mathcal A=4wI_{4w}\).
Let \(e_0,e_1,e_2,e_3\) be the standard basis of \(\R^4\).
Choose a sequence \(v=(v_k)_{k\in\Z_\ell}\) of \emph{signed coordinate
vectors} in \(\R^4\), that is, vectors of the form \(\pm e_j\), with
\(v_0=e_0\). Each \(v_k\) selects a block
column of \(\mathcal A\) and its sign. We denote the four blocks by
\[
 \begin{pmatrix}\alpha(k)\\\beta(k)\\\gamma(k)\\\delta(k)\end{pmatrix}
       =\mathcal A(v_k\otimes I_w).
\]
For instance, \(v_k=e_1\) gives
\((\alpha(k),\beta(k),\gamma(k),\delta(k))=(B,A,-D,C)\).
For \(\xi=\alpha,\beta,\gamma,\delta\) form the block circulant
\(M_\xi=(\xi(j-i))_{i,j\in\Z_\ell}\) of order \(\ell w\).
Let \(R\) be the permutation matrix of \((i,r)\mapsto(-1-i,r)\)
on \(\Z_\ell\times[w]\). Our sign matrix \(K(v)\) of order \(2m\)
is the Goethals--Seidel array \cite{GoethalsSeidel}
\begin{equation}\label{gs1}
 K(v)=\begin{pmatrix}
 M_\alpha&M_\beta R&M_\gamma R&M_\delta R\\
 -M_\beta R&M_\alpha&-M_\delta^{\top} R&M_\gamma^{\top} R\\
 -M_\gamma R&M_\delta^{\top} R&M_\alpha&-M_\beta^{\top} R\\
 -M_\delta R&-M_\gamma^{\top} R&M_\beta^{\top} R&M_\alpha
 \end{pmatrix}.
\end{equation}

\paragraph{The row and column pairs.}
Index the rows and columns by triples in
\(\{0,1,2,3\}\times\Z_\ell\times[w]\). In a row index \((g,i,r)\),
\(g\) specifies the quarter of the array, \(i\) the block row
within that quarter, and \(r\) the row within a block. Use the
analogous convention for columns. In the following partitions
we suppress the common third coordinate \(r\) of the two rows
and \(s\) of the two columns, with \(i,j\in\Z_\ell\), \(r,s\in[w]\).
\begin{equation}\label{pairs}
\begin{array}{c|cc}
 &\text{type I}&\text{type II}\\ \hline
\text{rows}&(0,i),(3,-1-i)&(1,i),(2,-2-i)\\
\text{columns}&(0,j),(3,-j)&(1,j),(2,-1-j).
\end{array}
\end{equation}
To see the reason for these reflections, put \(k=j-i\).
For \(\xi=\alpha,\beta,\gamma,\delta\) write \(\xi_{rs}(j)\) for
the \((r,s)\) entry of \(\xi(j)\). Two pairs of type~I give
\begin{equation}\label{pairedblock}
 \begin{pmatrix}\alpha_{rs}(k)&\delta_{rs}(k-1)\\
                 -\delta_{rs}(-k)&\alpha_{rs}(1-k)\end{pmatrix},
\end{equation}
and two pairs of type~II give the transpose of this matrix.
Pairs of different types always give a real Hadamard matrix
\(\left(\begin{smallmatrix}a&b\\-b&a\end{smallmatrix}\right)\).
Indeed, putting \(h=-1-i-j\), we have \((a,b)=(\beta_{rs}(h),\gamma_{rs}(k))\)
for rows of type~I, and \((a,b)=(-\beta_{rs}(h),\gamma_{rs}(1-k))\)
for rows of type~II.

\paragraph{Prescribing the agreements.}
For each \(r\in[w]\) take the row pair
\(P_r=\{(0,0,r),(3,-1,r)\}\). Divide the first quarter of the
columns into \(\ell\) sets of \(w\) consecutive columns,
\[
 F_k=\{(0,k,s):s\in[w]\},\qquad k\in\Z_\ell.
\]
On \(F_k\) the two rows restrict to row \(r\) of \(\alpha(k)\)
and row \(r\) of \(-\delta(-k)\), respectively. Let
\(f\colon\Z_\ell\to\{1,-1\}\) be a function, independent of \(r\), to be
chosen below. We prescribe
agreement throughout \(F_k\) when \(f(k)=-1\) and disagreement
throughout \(F_k\) when \(f(k)=1\). Thus our
prescription for all \(r\) amounts to
\begin{equation}\label{forced}
               \delta(-k)=f(k)\alpha(k),\qquad k\in\Z_\ell.
\end{equation}
Under \eqref{forced} the product of the four entries in
\eqref{pairedblock} is \(-f(k)f(1-k)\). A \(2\times2\) sign matrix
is Hadamard precisely when this product is \(-1\). Thus every
\(2\times2\) block determined by \eqref{pairs} is Hadamard if
and only if \(f(1-k)=f(k)\) for all \(k\).

To simplify the orthogonality equations we also require
\(f(-k)=-f(k)\) for \(k\ne0\). By \eqref{forced},
\[
 \binom{\alpha(-k)}{\delta(-k)}
   =\begin{pmatrix}0&f(-k)\\ f(k)&0\end{pmatrix}
     \binom{\alpha(k)}{\delta(k)},
\]
and the requirement makes the matrix on the right
skew-symmetric for \(k\ne0\). This will cancel the terms with
indices of opposite signs in the correlation sums below.
We choose \(f(0)=-1\). Since \(v_0=e_0\), \eqref{forced} at \(k=0\)
gives \(-D=-A\), hence \(D=A\).

Thus the prescribed agreement at \(k=0\) forces the repeated block
of the propus construction of Seberry and Balonin
\cite[Section~1.1]{SB}; see also \cite{Dj}.

For \(K(v)\) the pairing condition now gives \(f(1)=-1\) and
\(f(k+1)=f(-k)=-f(k)\) for \(1\le k\le2d\).
Thus the indices of agreement are precisely
\begin{equation}\label{alt}
          S=\{0\}\cup\{2j-1:1\le j\le d\}\subset\Z_\ell .
\end{equation}
For example, if \(\ell=9\) then \(S=\{0,1,3,5,7\}\). Fix \(r\)
and multiply each column by its entry in row \((0,0,r)\).
After we replace the common ones in the selected columns by \(t\),
the restrictions of the two rows to the first quarter are
\[
 \begin{pmatrix}t&t&1&t&1&t&1&t&1\\
                 t&t&-1&t&-1&t&-1&t&-1\end{pmatrix}
       \otimes\one_w^\top .
\]
Each entry of the displayed \(2\times9\) matrix thus stands for
\(w\) consecutive equal entries.

\paragraph{Completing the rectangle.}
For each \(r\) separately, let \(K^{(r)}\) be obtained from \(K(v)\)
by the preceding column sign changes. If \(K(v)\) is Hadamard, let
\(C_r\) be the set of the \(m\) columns in which the two rows of
\(P_r\) agree. By Lemma~\ref{trade}, replacing the ones of \(K^{(r)}\)
on \(P_r\times C_r\) by \(t\in\T\) gives a complex Hadamard matrix.
We prescribe the intersection of \(C_r\) with the first quarter to be
\(\bigcup_{k\in S}F_k\).

\begin{theorem}\label{rigidword}
Let \(d\ge1\), let \(w>1\) be odd and put \(\ell=2d+1\).
Form \(K(v)\) as in \eqref{gs1} from commuting symmetric sign
matrices \(A,B,C,D\) of order \(w\) with sum of squares \(4wI_w\)
and a sequence \(v=(v_k)_{k\in\Z_\ell}\) of signed coordinate
vectors in \(\R^4\) with \(v_0=e_0\). The following are equivalent.
\begin{enumerate}
\item \(K(v)\) is Hadamard and, for each \(r\in[w]\), its rows
\((0,0,r)\) and \((3,-1,r)\) agree in the first quarter precisely
in the columns \((0,k,s)\) with \(k\in S\) and \(s\in[w]\), where
\(S\) is given by \eqref{alt}.
\item \(D=A\) and there is a binary Golay pair \(a,b\) of length
\(d\) such that for \(1\le j\le d\),
\begin{equation}\label{fold}
 \begin{aligned}
 v_{2j}&=\tfrac12(a_j+b_j)e_1+\tfrac12(a_j-b_j)e_2,\\
 v_{-2j}&=\tfrac12(a_j-b_j)e_1-\tfrac12(a_j+b_j)e_2 .
 \end{aligned}
\end{equation}
\end{enumerate}
In this case the partitions \eqref{pairs} pair \(K(v)\) and each
of the complex Hadamard matrices obtained by putting \(t\in\T\)
on the rectangle \(P_r\times C_r\) in \(K^{(r)}\).
\end{theorem}

\begin{proof}
With \(f=-1\) on \(S\) and \(f=1\) elsewhere, the agreement
condition is \eqref{forced}.

\smallskip\noindent
\emph{The effect of reflection.}
At \(k=0\), \eqref{forced} gives \(D=A\). The first and last blocks
of the four block columns of \(\mathcal A\) are then
\[
                (A,-A),\qquad (B,C),\qquad(C,-B),\qquad(A,A).
\]
No two of these four pairs agree, even up to sign. Indeed, a
coincidence between \((B,C)\) and \(\pm(C,-B)\) is impossible, and
either of these pairs equaling \(\pm(A,\pm A)\) would require
\(B,C\in\{A,-A\}\), forcing \(A^2=wI_w\).
As \(A\) is symmetric, this would give two orthogonal sign rows
of odd length \(w>1\).

Define the orthogonal map \(\mathcal J\) on \(\R^4\) by
\[
 \mathcal Je_0=e_3,\quad \mathcal Je_3=-e_0,\quad
 \mathcal Je_1=-e_2,\quad \mathcal Je_2=e_1.
\]
On the displayed pairs this induces \((X,Y)\mapsto(-Y,X)\).
Since \(f(2j)=1\) and \(f(-2j)=-1\), \eqref{forced} says that
\((\alpha(-2j),\delta(-2j))=(-\delta(2j),\alpha(2j))\).
The distinctness just proved shows that \eqref{forced} is
equivalent to \(D=A\) and \(v_{-2j}=\mathcal Jv_{2j}\) for
\(1\le j\le d\).

\smallskip\noindent
\emph{The orthogonality equations.}
We compute \(K(v)K(v)^\top\). The four \(M_\xi\) and their
transposes commute, since each is a sum of tensor products of
cyclic shifts with commuting symmetric matrices. Also
\(RM_\xi R=M_\xi^\top\).
The off-diagonal blocks vanish by these identities. For example,
the block in position \((0,1)\) is
\[
 (M_\beta M_\alpha-M_\alpha M_\beta)R+
 M_\delta M_\gamma-M_\gamma M_\delta=0.
\]
Each diagonal block is \(\sum_\xi M_\xi M_\xi^\top\), where \(\xi\)
runs through \(\alpha,\beta,\gamma,\delta\). Its block in position
\((i,i+h)\) is
\[
 \sum_{k\in\Z_\ell}\sum_\xi \xi(k+h)\xi(k)^\top
     =4w\sum_{k\in\Z_\ell}\langle v_k,v_{k+h}\rangle I_w,
\]
by symmetry and \(\mathcal A^\top\mathcal A=4wI_{4w}\).

The diagonal blocks equal \(2mI_{\ell w}\) precisely when the
correlations at all nonzero shifts vanish. Since \(2\) is invertible
modulo \(\ell\), put \(u_j=v_{2j}\) for \(-d\le j\le d\). Then
\(u_0=e_0\) and \(u_{-j}=\mathcal Ju_j\) for \(1\le j\le d\).
Opposite shifts give the same correlation, so let \(1\le h\le d\).
The map \(j\mapsto-j-h\) is an involution of \(\Z_\ell\). It
exchanges the terms \(\langle u_j,u_{j+h}\rangle\) and
\(\langle u_{-j-h},u_{-j}\rangle\). Take representatives in
\([-d,d]\). If \(j\) and \(j+h\) are both nonzero, the two terms are
equal when the representatives have the same sign and opposite
otherwise, since \(u_{-i}=\pm\mathcal Ju_i\) and \(\mathcal J\) is
orthogonal. This includes the pairs that wrap around. The fixed term,
with \(j+h=-j\), is \(\langle u_j,\pm\mathcal Ju_j\rangle=0\), since
\(\mathcal J\) is skew-symmetric. Separating the two terms involving
\(u_0\) gives
\begin{equation}\label{cancel}
 0=\langle e_0,(I_4+\mathcal J)u_h\rangle+
      2\sum_{j=1}^{d-h}\langle u_j,u_{j+h}\rangle
                     \qquad(1\le h\le d).
\end{equation}
For \(u_h=\pm e_0,\pm e_3\) the first term is odd and the second
even. Thus every \(u_h\), \(1\le h\le d\), belongs to
\(\{\pm e_1,\pm e_2\}\). Each has a unique expression as in the
first line of \eqref{fold}, and applying \(\mathcal J\) gives the
second line. The first term in \eqref{cancel} now vanishes, while
\(2\langle u_j,u_{j+h}\rangle=a_ja_{j+h}+b_jb_{j+h}\) for
\(1\le j\le d-h\). Hence the equations reduce precisely to
\eqref{gc}, proving both implications.

Finally, under \eqref{forced} the partitions \eqref{pairs} pair
\(K(v)\), as shown above. Each \(C_r\) contains one member of each
column pair. Thus in each affected \(2\times2\) block the replacement
by \(t\) multiplies one column by \(t\), preserving the pairing.
\end{proof}

The sequences in \eqref{fold} also have a classical description.
Let \(a^R,b^R\) be the reversed sequences and set
\(X=(a,-b^R),\ Y=(b,a^R)\), using concatenation. These form a
Golay pair of length \(2d\). Indeed the terms crossing the two
halves at shift \(h\) are \(-a_i b_j+b_i a_j\) with
\(1\le i,j\le d,\ i+j=2d+1-h\), and cancel under \(i\leftrightarrow j\).
For \(h<d\) the terms within each half sum to zero by \eqref{gc}.
The four coordinate sequences of
\((v_{2j})_{j=0}^{2d}\) are
\[
 (1,0_{2d}),\quad (0,(X+Y)/2),\quad (0,(X-Y)/2),\quad 0_{2d+1},
\]
where \(0_a\) is the zero sequence of length \(a\). These are the four
\(T\)-sequences of \cite[Theorem~5.14]{SY}, i.e., sequences with
entries in \(\{0,1,-1\}\) having exactly one nonzero entry at each
index among the four sequences and whose aperiodic autocorrelations
sum to zero at each nonzero shift. Theorem~\ref{rigidword}
shows that our prescription of the rectangle forces this choice
of sequences and yields the pairing.

\paragraph{Lifting the rectangle.}
Let \(q\ge3\) be odd, \(m=q-1\), and \(K\) a paired real Hadamard
matrix of order \(2m\). Arrange the pairs consecutively, with the
chosen row pair first, and sign the columns to make the first row
positive. Its agreement set \(C_0\) with the second row contains
one column of each pair. We will add one column to this rectangle
and then double both side lengths.

Put \(E=I_m\otimes F_2\). The first two rows of \(E\) have sum
\(2e_1^\top\), so adjoining \(E\) to \(K\) adds the desired column.
Since \(E^2=2I\) and \(KE=E(EKE/2)\), Lemma~\ref{completion}
with \(T=K\) gives, after interchanging the two block columns,
\[
 \widehat K=\begin{pmatrix}E&K^\sharp\\ K&E\end{pmatrix},\qquad
 K^\sharp=-EK^\top E/2,\qquad \widehat K\widehat K^\top=2qI.
\]
Every \(2\times2\) block of \(K^\sharp\) is Hadamard. Indeed, if
\(V\) is a real Hadamard matrix of order two, then \(VF_2/2\) is a
signed permutation matrix, so \(F_2VF_2/2\) is Hadamard.

Let \(N\) be a real conference matrix of order \(q+1\) and form
\(N'\) by interchanging its first two columns. Following Kline, take \(h=4q\) and put
\begin{equation}\label{liftPhi}
 G=(N\otimes F_2)\oplus\widehat K\oplus(N'\otimes F_2),\qquad
 \mathcal F=F_2\otimes I_h,\qquad H=\mathcal F G\mathcal F.
\end{equation}
Each summand has row Gram matrix \(2qI\).

We check that \(H\) has entries in \(\{1,-1\}\). The quadrants of
\(\mathcal FG\mathcal F\) are the four signed sums of the quadrants of
\(G\). It therefore suffices that the four quadrants of \(G\), of order
\(h\), have disjoint supports and that their superposition has Hadamard
\(2\times2\) blocks. Superpose them. On each axis group the consecutive pairs into lists
of lengths \(m,2,m\). The diagonal quadrants are
\((N\otimes F_2)\oplus E\) and \(E\oplus(N'\otimes F_2)\).
On the first and last diagonal squares \(E\) fills the diagonal
holes. On the middle square the column interchange makes the
supports complementary. Only one conference matrix contributes
between the middle list and either outer list. The two remaining
squares come from \(K,K^\sharp\) in opposite quadrants. Thus each
\(2\times2\) block of \(H\) on consecutive pairs is, up to sign,
one of the Hadamard blocks just described.

Let \(\eta=e_1+e_2\in\R^h\), and let \(\zeta\in\R^h\) be zero on the
first \(2m+4\) positions and equal to \(\one_{C_0}\) on the rest.
Let \(x=\binom{\eta}{-\eta}\in\R^{2h}\), which is supported on the four
rows \(1,2,h+1,h+2\), and put
\(u=\mathcal F^\top x/2=\binom{0}{\eta}\) as after
Lemma~\ref{rectlift}. This selects the first two rows of \((K\ E)\), so
\[
 G^\top u/2=\binom{\zeta}{e_1},\qquad
 \mathcal F G^\top u/2=\binom{\zeta+e_1}{\zeta-e_1}.
\]
The last vector has support size \(2(m+1)=2q\).
Negating rows \(h+1,h+2\) and column \(h+1\) therefore gives the
desired \(4\times(2q)\) rectangle. In the terminology of
\cite{Orrick}, these four rows form a closed quadruple. In Lemma~\ref{rectlift}, \(p_uG\) averages the
two selected rows and vanishes elsewhere. The phase therefore
multiplies by \(t\) just the original rectangle
in \(K\) and the two ones in the first column of the adjoining \(E\).
In the lift it multiplies one column of each affected \(2\times2\)
block, preserving the pairing.
In both families there are at least two rows that do not meet the
rectangle. They are orthogonal, so both \(1\) and \(-1\) occur outside
the rectangle. Lemma~\ref{phaseclasses}
gives pairwise inequivalence for \(0<\arg t<\pi/2\).

\paragraph{A pair of matrices for both constructions.}
To obtain \(D=A\) in Theorem~\ref{rigidword}, we shall use a pair
of matrices which will also determine the agreements in
Section~\ref{sec:border}. Let \(r\) be a positive even integer
and put \(\nu=2r+1\). Let \(P,Q\) have order \(r\), with \(P\)
zero on the diagonal and equal to \(\pm1\) elsewhere, and \(Q\)
a sign matrix. Consider the equations
\begin{equation}\label{seed}
 \begin{gathered}
 P\one_r=\one_r,\qquad Q\one_r=0,\\
 PQ^\top=QP^\top,\qquad PP^\top+QQ^\top=\nu I_r-2J_r .
 \end{gathered}
\end{equation}

\begin{lemma}\label{seedborder}
Both matrices in \eqref{seed} are necessarily symmetric. With
\(w=r+1\), the following three existence statements are equivalent.
\begin{enumerate}
\item[(i)] There are matrices \(P,Q\) of order \(r\) as above
satisfying \eqref{seed}.
\item[(ii)] There are commuting symmetric matrices \(X,Y\) of order
\(w\) with \(X\) zero on the diagonal and \(\pm1\) elsewhere, \(Y\)
a sign matrix and \(X^2+Y^2=\nu I_w\).
\item[(iii)] There is a symmetric real conference matrix \(N\)
of order \(2w\) and a signed permutation matrix \(\Omega\) such that
\(\Omega^2=-I_{2w}\) and \(\Omega N\Omega^\top=-N\).
\end{enumerate}
\end{lemma}
\begin{proof}
Border the pair in (i) by putting
\[
 X=\begin{pmatrix}0&\one_r^\top\\ \one_r&P\end{pmatrix},\qquad
 Y=\begin{pmatrix}-1&\one_r^\top\\ \one_r&Q\end{pmatrix},\qquad
 N=\begin{pmatrix}X&Y\\Y&-X\end{pmatrix}.
\]
Block multiplication gives \(XX^\top+YY^\top=\nu I_w\) and
\(XY^\top=YX^\top\). Thus \(N\) is a conference matrix, and its
first row and column agree. Conjugate by a diagonal sign matrix
so that their nonzero entries are all positive. On deleting this
row and column, every remaining row has \(r\) entries equal to \(-1\).
Two such rows, indexed by \(i,j\), have inner product \(-1\) on
their \(2r-1\) common nonzero positions, hence \(r\) disagreements.
Since \(r\) is even, the numbers of entries equal to \(-1\) in these positions
have the same parity. Thus the omitted entries in positions \((i,j)\)
and \((j,i)\) agree. This proves symmetry of \(N\), hence also of
\(P,Q\). The block equations now give (ii).

Conversely, in (ii) put \(Z=X+iY\), so \(ZZ^*=\nu I_w\).
Choose a diagonal matrix \(\Delta\) of fourth roots of unity making
the first row of \(\Delta Z\Delta\) equal to \((-i,1+i,\ldots,1+i)\).
First choose \(\Delta_{11}\) to normalize the diagonal entry, then
choose all other entries separately. This preserves symmetry
and the allowed diagonal and off-diagonal entries. Write the
principal submatrix obtained by deleting the first index of
\(\Delta Z\Delta\) as \(P+iQ\). The first column of
\((\Delta Z\Delta)(\Delta Z\Delta)^*=\nu I_w\)
gives the two row sums in \eqref{seed}, and the remaining principal
block gives the other two equations.

Finally, for \(N\) as displayed take
\(\Omega=\left(\begin{smallmatrix}0&I_w\\-I_w&0\end{smallmatrix}\right)\).
Conversely, \(\Omega^2=-I\) pairs the coordinate axes, so in a signed
permutation basis \(\Omega\) has this form. The equation
\(\Omega N=-N\Omega\)
then forces the displayed block form of \(N\), and \(N^2=\nu I\)
gives (ii).
\end{proof}

\paragraph{The sequence form.}
For \(a\colon L\to\C\) on a finite abelian group \(L\), write
\(N_a(z)=\sum_{x\in L}\overline{a(x)}a(x+z)\) and let \(\delta_0\)
denote the indicator of \(\{0\}\). Suppose \(|L|=r\) and \(\varphi,\psi\)
take values in \(\{1,-1\}\) except for \(\varphi(0)=0\), with
\begin{equation}\label{onehole}
 N_\varphi(z)+N_\psi(z)=\nu\delta_0(z)-2\qquad(z\in L).
\end{equation}
Summing over \(z\) gives \((\sum \varphi)^2+(\sum \psi)^2=1\).
Since \(r\) is even, \(\sum \psi=0\) and, after changing the sign
of \(\varphi\) if necessary, \(\sum \varphi=1\). Set
\begin{equation}\label{seedfunctions}
 P_{xy}=\varphi(y-x),\qquad Q_{xy}=\psi(y+x)\qquad(x,y\in L).
\end{equation}
Then \eqref{onehole} gives the last equation of \eqref{seed}, and
\((PQ^\top)_{xy}=\sum_{u\in L} \varphi(u)\psi(u+x+y)\) is symmetric in
\(x,y\). Thus \(P,Q\) satisfy \eqref{seed}.

For \(\nu\) a prime power, use the pair of Goethals and Seidel
\cite[Section~2]{GSzero} in the form given by Jedwab and Pender
\cite[Section~3.1]{JP}, before they replace the zero by the imaginary unit \(i\).
Take \(L=\Z_r\), let \(\gamma\) generate \(\F_\nu^\times\), and
write \(\chi\) for the quadratic character, extended by zero.
Before the possible change of sign take
\[
 \varphi(j)=\chi(\gamma^{2j}-1),\qquad \psi(j)=\chi(\gamma^{2j+1}-1).
\]
For \(z\ne0\) put \(\lambda=\gamma^{2z}\). The correlation sum is
\(\sum_{x\ne0}\chi((x-1)(\lambda x-1))\). For \(x\ne1\) the
summand equals \(\chi((\lambda x-1)/(x-1))\). The fraction maps
\(\F_\nu\setminus\{1\}\) bijectively onto \(\F_\nu\setminus\{\lambda\}\).
The sum over the whole field is therefore \(-\chi(\lambda)=-1\).
Omitting \(x=0\) subtracts one. At zero shift the sum is
\((r-1)+r=\nu-2\), proving \eqref{onehole}.

\begin{proof}[Proof of Theorem~\ref{large}(a)]
Use the preceding sequence construction with \(\nu=p\),
\(r=(p-1)/2\). Put \(w=r+1,\ \ell=2d+1,\ m=2\ell w=q-1\).
By Lemma~\ref{seedborder} there are \(X,Y\) as in (ii). As in the
Williamson matrices of Turyn and Whiteman
\cite{Turyn1972,Whiteman}, put
\[
 A=D=Y,\quad B=X+I_w,\quad C=X-I_w.
\]
These are commuting symmetric sign matrices with sum of squares
\(2(p+1)I_w=4wI_w\).

Choose a binary Golay pair of length \(d\) and define \(v\)
by \(v_0=e_0\) and \eqref{fold}. Theorem~\ref{rigidword}
gives the first family, of order \(2m\). If a real conference
matrix of order \(q+1\) exists, the preceding lift, with any of
the pairs \(P_j\), \(j\in[w]\), as the first row pair, gives the
family of order \(8q\).
When \(q\) is a prime power, Paley's construction \cite{Paley}
supplies the required conference matrix.
\end{proof}

\paragraph{Examples.}
Kline paired Cooper--Wallis arrays of lengths \(13\) and \(3\)
\cite{Kline1,Kline3}, and later of length \(7\) and of all lengths
\(4h+1\) with \(h\) a binary Golay length \cite{Kline2}; the length
\(5\) had been paired by Kolpakov \cite{Kolpakov}. From the
lengths \(41\) and \(17\) he obtained the orders \(20344\) and
\(21496\) in the first two rows of the table below.
Theorem~\ref{rigidword} gives a pairing for each length
\(\ell=2d+1\) with \(d\) a binary Golay length, and shows that no
other sequence \(v\) has the agreements \eqref{alt}. The last row of the
table, with \(\ell=53\), gives the order \(31384\).
In the table, the two rows of signs represent \(a,b\) in that
order. Each pair satisfies \eqref{gc} by direct substitution.
The lengths are classical \cite[Table~3]{Survey}, and all six
integers \(p,q\) are prime.
\[
 \renewcommand{\arraystretch}{1.15}
 \begin{array}{rrrrrr@{\qquad}l}
 d&\ell&p&q&2(q-1)&8q&\text{Golay pair }(a,b)\\ \hline
 20&41&61&2543&5084&20344&
 \begin{array}{@{}l@{}}\texttt{++-+++++--++--+-+-++}\\[-3pt]
                        \texttt{++-+++++----++-+-+--}\end{array}\\[3pt]
  8&17&157&2687&5372&21496&
 \begin{array}{@{}l@{}}\texttt{++-+-+++}\\[-3pt]
                        \texttt{++-++---}\end{array}\\[3pt]
 26&53&73&3923&7844&31384&
 \begin{array}{@{}l@{}}\texttt{++++-++--+-+-+--+-+++--+++}\\[-3pt]
                        \texttt{++++-++--+-+++++-+---++---}\end{array}
 \end{array}
\]

For \(d=20\) and \(d=8\) the pairs in the table can also be
described using shorter Golay pairs. Put \(g=d/2\), so \(g=10\)
and \(g=4\), respectively. In these two cases \(u_j=v_{2j}\)
is a multiple of \(e_1\) for \(1\le j\le g\) and of \(e_2\) for
\(g<j\le 2g\). Since vectors in the two intervals are orthogonal
to each other, \eqref{cancel} says that the two sequences of
coefficients, one from each interval, form a Golay pair of length
\(g\). This is the case covered by Kline's construction \cite{Kline2}.

For \(d=26\) the same description would require a binary Golay
pair \(a,b\) of length \(13\). No binary Golay pair of odd length
\(g>1\) exists. To see this, put \(c_j=a_jb_j\).
At shift \(h\) the summand in \eqref{gc} is
\(a_ja_{j+h}(1+c_jc_{j+h})\). An even number of the summands
are nonzero, since they are then \(\pm2\) and sum to zero.
Consequently \(\prod_{j=1}^{g-h}c_jc_{j+h}=(-1)^{g-h}\).
For \(h=(g-1)/2\) and \(h=(g+1)/2\) the left sides both equal the
product of the \(c_j\) with \(j\ne(g+1)/2\), whereas the right sides
have opposite signs. In the last row of the table it is exactly
at \(j=13,14\) that the roles of \(e_1\) and \(e_2\) are
interchanged. This gives the example of order \(31384\).

\paragraph{When the alternating choice is impossible.}
Consider \(8q=15832\). Here \(q=1979\) is prime and
\((q-1)/2=23\cdot43\). The two factorizations \(\ell w=23\cdot43\)
in Theorem~\ref{rigidword} would require binary Golay pairs
of length \(11\) or \(21\). Both lengths are odd, so no such pairs
exist. We therefore allow the rows to agree on both \(F_k\)
and \(F_{-k}\), or on neither. The pairing requires only
\(f(1-k)=f(k)\).

The general statement is as follows. Treat \(A,B,C\)
as formal letters and set \(D=A\). A transpose in \eqref{gs1}
is taken on the scalar array of letters, before substitution.
Thus, when the blocks are symmetric, the formula is unchanged.

\begin{samepage}
\begin{proposition}\label{nonalternate}
Let \(v_0=e_0\) and let \(v_k\) be signed coordinate vectors on
\(\Z_\ell\), where \(\ell>1\) is odd. Suppose that, for some
\(f\colon\Z_\ell\to\{1,-1\}\) with \(f(1-k)=f(k)\), \eqref{forced}
holds with \(D=A\) as an identity of signed letters, and that
\[
 \sum_{k\in\Z_\ell}\langle v_k,v_{k+h}\rangle=0
       \qquad(0\ne h\in\Z_\ell).
\]
Let \(A,B,C\) be pairwise amicable sign matrices of order \(w\), that is,
\[
 XY^\top=YX^\top\quad(X,Y\in\{A,B,C\}),\qquad\text{with}\qquad
 2AA^\top+BB^\top+CC^\top=4wI_w.
\]
Form \eqref{gs1} with \(D=A\), the transposes being taken on the
array of letters before substitution. This gives a paired real
Hadamard matrix of order \(4\ell w\). The first-quarter agreements are precisely the
sets \(F_k\) with \(f(k)=-1\). If a real conference matrix of order
\(q+1\) exists for \(q=2\ell w+1\), the lift gives a real Hadamard
matrix of order \(8q\).
\end{proposition}
\end{samepage}
\begin{proof}
Over the commuting indeterminates \(A,B,C\), the calculation in
the proof of Theorem~\ref{rigidword} gives the row Gram
\(\ell(2A^2+B^2+C^2)I_{4\ell}\). Indeed, the off-diagonal blocks
vanish as before, since the scalar circulants commute and are
transposed by the reversal, and the displayed correlations dispose of all
nonzero shifts in the diagonal blocks. In each entry of this
polynomial identity replace \(X^2\) by \(XX^\top\) and \(XY\)
by \(XY^\top\) for distinct letters. Since \(XY^\top=YX^\top\),
the result is exactly the row Gram after substitution.
The calculation for the four entries in \eqref{pairedblock} works entry
by entry, as the same internal indices occur in all four positions.
Their product is \(-f(k)f(1-k)=-1\). The mixed types were already
paired. The lift \eqref{liftPhi} proves the last assertion.
\end{proof}

The first-quarter agreements are determined by the set of indices
\(k\) with \(v_k=\pm e_1,\pm e_2\), that is, by the positions of the
blocks \(B\) and \(C\). To see this, write \(f(k)=(-1)^{b_k}\)
with \(b_k\in\F_2\) and label
the four unsigned letters by
\[
 e_0,e_3,e_1,e_2\quad\longleftrightarrow\quad
 (0,0),(0,1),(1,0),(1,1),
\]
writing \((a_k,x_k)\) for the label at \(k\).
The first and last rows of \(\mathcal A\) give
\[
 a_{-k}=a_k,\qquad x_k+x_{-k}=b_k+b_{-k}=b_k+b_{k+1}=:u_k .
\]
Indeed, for \(a_k=1\) the letters \(B,C\) must interchange at
\(-k\). Moreover, by \eqref{forced} at \(k\) and at \(-k\), the product
\(f(k)f(-k)\) is the product of the two ratios of the last entry to
the first. These ratios are \(-1,1\) for \(e_0,e_3\), and their
product is \(-1\) for the pair \(e_1,e_2\). Hence
\(f(k)f(-k)=(-1)^{x_k+x_{-k}}\). The inner product
\(\langle v_k,v_{k+h}\rangle\) is odd exactly when the labels at \(k\)
and \(k+h\) coincide. Since \(\ell\) is odd, the correlation at shift
\(h\) is therefore congruent modulo two to
\[
 \sum_k(1+a_k+a_{k+h})(1+x_k+x_{k+h})
     =1+\sum_k a_k u_{k+h}.
\]
Here the two cross terms combine by \(a_{-k}=a_k\). The left side is
\(0\) for \(h\ne0\) and \(\ell\equiv1\) for \(h=0\). As \(a\) is
symmetric, this says \(a*u=\one-\delta_0\) for cyclic convolution over
\(\F_2\), where \(\one\) is the constant function one and \(\delta_0\)
is one at zero and zero elsewhere. Both \(a\) and \(u\) are symmetric
and vanish at \(0\), so both have even weight.
Since convolution with \(\one-\delta_0\) fixes every vector of even
weight, \(a*u=a*u'=\one-\delta_0\) with \(u'\) of even weight
implies \(u=u*(a*u')=(u*a)*u'=u'\).
Now \(b_0=1\) and \(b_{k+1}=b_k+u_k\) determine the prescription.
The integer correlations still have to be checked.

These conditions have the following description. Let \(\mathcal R\) be
the ring of functions of even weight on \(\Z_\ell\) with values in
\(\F_2\), under cyclic convolution. Its identity is \(\one-\delta_0\).

\begin{lemma}\label{units}
For every sequence \(v\) as in Proposition~\ref{nonalternate}, the
function \(a\) is symmetric and invertible in \(\mathcal R\), its
inverse is \(u\), and \(u_k=1\) whenever \(a_k=1\). Conversely, let
\(a\in\mathcal R\) be symmetric and invertible, with inverse \(u\). Then
\(b_0=1\), \(b_{k+1}=b_k+u_k\) defines a function \(b\) on \(\Z_\ell\),
and \(f=(-1)^b\) satisfies \(f(0)=f(1)=-1\) and \(f(1-k)=f(k)\) for
all \(k\).
\end{lemma}
\begin{proof}
We have seen that \(a\) is symmetric and \(a*u=\one-\delta_0\). Let
\(a_k=1\), say \(v_k=\pm e_1\). By \eqref{forced} at \(k\), the last
entry at \(-k\) is \(\pm f(k)B\), so \(v_{-k}=\mp f(k)e_2\). By
\eqref{forced} at \(-k\), the last entry \(\pm C\) at \(k\) equals
\(f(-k)\) times the first entry \(\mp f(k)C\) at \(-k\). Hence
\(f(-k)=-f(k)\) and \(u_k=b_k+b_{-k}=1\). The case \(v_k=\pm e_2\) is
similar.

Conversely, a symmetric function of even weight vanishes at \(0\), and
the inverse of a symmetric element is symmetric. Thus \(u_0=0\) and
\(u_{-k}=u_k\). Since \(u\) has even weight, \(b\) is well defined on
\(\Z_\ell\), and \(b_1=b_0+u_0=1\). For \(1\le k\le\ell\) we obtain
\[
 b_{1-k}=1+\sum_{j=1}^{k-1}u_{-j}=1+\sum_{j=0}^{k-1}u_j=b_k .\qedhere
\]
\end{proof}

Thus every set of agreements comes from a symmetric unit \(a\) of
\(\mathcal R\) whose support is contained in that of \(a^{-1}\). Not
every such unit gives a word. For example, for \(\ell=15\) the ring
\(\mathcal R\) has \(45\) symmetric units, exactly five of them have
this property, and none of the five gives a word
(Proposition~\ref{words}).

For \(\ell=43\) a solution is as follows, where \(\pm j\) denotes
\(\pm e_{j-1}\), and the entries start at \(k=0\).
\[
\begin{aligned}
 v={}&(1,-4,1,2,3,4,-3,-2,1,-2,2,4,1,-2,1,2,-2,-1,4,1,4,1,\\
     &\quad 1,-1,-4,-4,-1,3,3,1,3,-1,4,3,3,-1,-3,-2,4,-2,-3,-4,4).
\end{aligned}
\]
The indices of agreement are
\[
 0,1,2,4,7,10,14,15,17,18,19,21,22,23,25,26,27,29,30,34,37,40,42 .
\]
In particular \(1,-1\) are both selected. Direct substitution
verifies \eqref{forced}, the identity \(f(1-k)=f(k)\), and the vanishing
of all \(21\) correlations up to reversal. This single word works
for every input of Proposition~\ref{nonalternate}.

For \(w=23\) we use the symmetric matrices \(Y,X\) from Kline's
construction of order \(4792\) \cite{Kline1}; see also \cite[Table~6]{Survey}.
Kline obtained them from Maksimovi\'c's two-graph \(\Phi_{114}\)
\cite[Table~12]{Maks}. The matrix \(Y\) has entries in \(\{1,-1\}\)
and \(X\) has zero diagonal and entries \(\pm1\) elsewhere.
To specify the upper triangles, put
\(m_i(M)=\sum_{j\ge i,\,M_{ij}=-1}2^{23-j}\) for \(1\le i\le23\).
Writing \(m(M)=(m_1(M),\ldots,m_{23}(M))\), we have
\[
\begin{aligned}
m(Y)={}&(34815,2811455,1466879,368632,106439,137902,123786,53341,18547,13597,\\
       &\quad 5345,3924,1326,691,307,157,110,33,20,10,4,2,1),\\
m(X)={}&(0,1048120,1014215,261639,227832,99684,33051,8612,6034,2761,1197,630,\\
       &\quad 210,329,36,18,9,3,5,6,0,0,0).
\end{aligned}
\]
Direct multiplication gives \(XY=YX\) and \(X^2+Y^2=45I_{23}\), so \(X,Y\) satisfy Lemma~\ref{seedborder}(ii) with \(\nu=45\).
For \(A=Y,\ B=X+I_{23}\) and \(C=X-I_{23}\) we have
\(2A^2+B^2+C^2=2(X^2+Y^2+I_{23})=92I_{23}\).
Proposition~\ref{nonalternate} gives a paired real Hadamard matrix
of order \(4\cdot43\cdot23=3956\). Applying the lift with the
Paley conference matrix of order \(1980\) gives a family of order
\(15832\) with a \(4\times3958\) rectangle.

\paragraph{Words of other lengths.}
The preceding analysis applies to every odd length. By a \emph{word
of length \(\ell\)} we mean a sequence \(v=(v_k)_{k\in\Z_\ell}\)
satisfying the hypotheses of Proposition~\ref{nonalternate}, that is,
\(v_0=e_0\), \eqref{forced} holds as an identity of signed letters with
\(f(1-k)=f(k)\), and all correlations at nonzero shifts vanish.
The last condition says that the four coordinate circulants of \(v\)
are \(T\)-matrices of order \(\ell\) in the sense of Cooper and Wallis.

\begin{proposition}\label{words}
Let \(\ell\) be an odd integer with \(3\le\ell\le53\). A word of length
\(\ell\) exists if and only if \(\ell\ne15\).
\end{proposition}
\begin{proof}
For \(\ell=2d+1\) with \(d\in\{1,2,4,8,10,16,20,26\}\) a binary Golay
length, Theorem~\ref{rigidword} gives the word \eqref{fold}. A word of
length \(43\) was given above. For the remaining lengths other than
\(15\) we list one word each, in the notation used for \(\ell=43\).
The conditions are verified by direct substitution.
{\small\raggedright
\begin{itemize}
\setlength{\itemsep}{1pt}
\item[\(7\)] \((1,\allowbreak 1,\allowbreak 4,\allowbreak 3,\allowbreak 2,\allowbreak 4,\allowbreak -4)\)
\item[\(11\)] \((1,\allowbreak -1,\allowbreak -3,\allowbreak -1,\allowbreak -1,\allowbreak -4,\allowbreak -4,\allowbreak 4,\allowbreak -1,\allowbreak -2,\allowbreak 4)\)
\item[\(13\)] \((1,\allowbreak -2,\allowbreak 1,\allowbreak -3,\allowbreak 4,\allowbreak -1,\allowbreak 4,\allowbreak 1,\allowbreak -1,\allowbreak -1,\allowbreak 2,\allowbreak 4,\allowbreak -3)\)
\item[\(19\)] \((1,\allowbreak 2,\allowbreak 4,\allowbreak 2,\allowbreak -4,\allowbreak -2,\allowbreak 1,\allowbreak -4,\allowbreak 1,\allowbreak -4,\allowbreak 1,\allowbreak -4,\allowbreak 4,\allowbreak 4,\allowbreak -3,\allowbreak 1,\allowbreak 3,\allowbreak -1,\allowbreak 3)\)
\item[\(23\)] \((1,\allowbreak 2,\allowbreak 3,\allowbreak -1,\allowbreak 1,\allowbreak -1,\allowbreak 3,\allowbreak -4,\allowbreak -1,\allowbreak -4,\allowbreak 4,\allowbreak 1,\allowbreak -4,\allowbreak -1,\allowbreak -1,\allowbreak -4,\allowbreak -4,\allowbreak -2,\allowbreak -1,\allowbreak 4,\allowbreak 4,\allowbreak 2,\allowbreak 3)\)
\item[\(25\)] \((1,\allowbreak 2,\allowbreak 4,\allowbreak 3,\allowbreak 4,\allowbreak -3,\allowbreak 1,\allowbreak -2,\allowbreak 4,\allowbreak -1,\allowbreak 4,\allowbreak -1,\allowbreak -4,\allowbreak -1,\allowbreak -4,\allowbreak 1,\allowbreak -1,\allowbreak -1,\allowbreak -3,\allowbreak 4,\allowbreak 2,\allowbreak -1,\allowbreak -2,\allowbreak -1,\allowbreak 3)\)
\item[\(27\)] \((1,\allowbreak 2,\allowbreak 4,\allowbreak -1,\allowbreak 2,\allowbreak -3,\allowbreak 4,\allowbreak 1,\allowbreak 4,\allowbreak -4,\allowbreak -4,\allowbreak 4,\allowbreak 1,\allowbreak -4,\allowbreak -4,\allowbreak -1,\allowbreak 1,\allowbreak 4,\allowbreak 1,\allowbreak 1,\allowbreak 1,\allowbreak -4,\allowbreak -2,\allowbreak 3,\allowbreak -4,\allowbreak 4,\allowbreak 3)\)
\item[\(29\)] \((1,\allowbreak -1,\allowbreak -4,\allowbreak 2,\allowbreak 4,\allowbreak -1,\allowbreak 3,\allowbreak -1,\allowbreak 4,\allowbreak -1,\allowbreak -4,\allowbreak 4,\allowbreak 4,\allowbreak 1,\allowbreak 1,\allowbreak 1,\allowbreak 4,\allowbreak 1,\allowbreak -1,\allowbreak -1,\allowbreak -4,\allowbreak 4,\allowbreak 1,\allowbreak -2,\allowbreak -1,\allowbreak -1,\allowbreak 3,\allowbreak 4,\allowbreak -1)\)
\item[\(31\)] \((1,\allowbreak 2,\allowbreak 4,\allowbreak 2,\allowbreak 2,\allowbreak -4,\allowbreak 3,\allowbreak 3,\allowbreak 2,\allowbreak -3,\allowbreak -1,\allowbreak -1,\allowbreak -1,\allowbreak -4,\allowbreak -1,\allowbreak -4,\allowbreak 1,\allowbreak 4,\allowbreak 4,\allowbreak -4,\allowbreak 4,\allowbreak -4,\allowbreak 2,\allowbreak -3,\allowbreak -2,\allowbreak 2,\allowbreak -4,\allowbreak 3,\allowbreak -3,\allowbreak 4,\allowbreak 3)\)
\item[\(35\)] \((1,\allowbreak 1,\allowbreak 2,\allowbreak 2,\allowbreak -3,\allowbreak 2,\allowbreak 2,\allowbreak -3,\allowbreak 1,\allowbreak -4,\allowbreak -2,\allowbreak -4,\allowbreak 2,\allowbreak 3,\allowbreak -1,\allowbreak 4,\allowbreak -4,\allowbreak 1,\allowbreak -1,\allowbreak -4,\allowbreak 4,\allowbreak 4,\allowbreak 2,\allowbreak 3,\allowbreak 1,\allowbreak -3,\allowbreak 4,\allowbreak 4,\allowbreak 2,\allowbreak -3,\allowbreak 3,\allowbreak -2,\allowbreak 3,\allowbreak -3,\allowbreak -4)\)
\item[\(37\)] \((1,\allowbreak -1,\allowbreak 2,\allowbreak 2,\allowbreak -4,\allowbreak -2,\allowbreak -1,\allowbreak 2,\allowbreak -2,\allowbreak 2,\allowbreak -2,\allowbreak -2,\allowbreak -3,\allowbreak -1,\allowbreak -4,\allowbreak -3,\allowbreak -1,\allowbreak -1,\allowbreak 1,\allowbreak 4,\allowbreak 4,\allowbreak -1,\allowbreak -2,\allowbreak -4,\allowbreak 1,\allowbreak 2,\allowbreak 3,\allowbreak -3,\allowbreak -3,\allowbreak -3,\allowbreak -3,\allowbreak 1,\allowbreak -3,\allowbreak 1,\allowbreak 3,\allowbreak -3,\allowbreak 4)\)
\item[\(39\)] \((1,\allowbreak 2,\allowbreak 3,\allowbreak -2,\allowbreak 4,\allowbreak 3,\allowbreak 2,\allowbreak -3,\allowbreak 1,\allowbreak 1,\allowbreak 3,\allowbreak 2,\allowbreak 4,\allowbreak 2,\allowbreak 1,\allowbreak -4,\allowbreak 1,\allowbreak -1,\allowbreak -1,\allowbreak -4,\allowbreak -4,\allowbreak 4,\allowbreak -1,\allowbreak 4,\allowbreak -1,\allowbreak 4,\allowbreak 3,\allowbreak -1,\allowbreak 3,\allowbreak 2,\allowbreak -4,\allowbreak 4,\allowbreak 2,\allowbreak -3,\allowbreak -2,\allowbreak -1,\allowbreak -3,\allowbreak 2,\allowbreak 3)\)
\item[\(45\)] \((1,\allowbreak 2,\allowbreak 3,\allowbreak 4,\allowbreak 3,\allowbreak -3,\allowbreak 4,\allowbreak 3,\allowbreak 3,\allowbreak -3,\allowbreak 4,\allowbreak -3,\allowbreak 1,\allowbreak 2,\allowbreak 1,\allowbreak 4,\allowbreak 2,\allowbreak -3,\allowbreak 1,\allowbreak -3,\allowbreak 4,\allowbreak 1,\allowbreak -4,\allowbreak -4,\allowbreak -1,\allowbreak 4,\allowbreak 2,\allowbreak 1,\allowbreak -2,\allowbreak 3,\allowbreak -4,\allowbreak 4,\allowbreak 3,\allowbreak 4,\allowbreak 2,\allowbreak -1,\allowbreak 2,\allowbreak 2,\allowbreak -2,\allowbreak -4,\allowbreak -2,\allowbreak -2,\allowbreak -4,\allowbreak 2,\allowbreak 3)\)
\item[\(47\)] \((1,\allowbreak 2,\allowbreak 2,\allowbreak 3,\allowbreak 1,\allowbreak -4,\allowbreak 4,\allowbreak -4,\allowbreak 2,\allowbreak -2,\allowbreak -3,\allowbreak -3,\allowbreak -4,\allowbreak -4,\allowbreak -1,\allowbreak 1,\allowbreak -3,\allowbreak 3,\allowbreak 2,\allowbreak -3,\allowbreak -4,\allowbreak -4,\allowbreak 1,\allowbreak 1,\allowbreak 1,\allowbreak 4,\allowbreak -1,\allowbreak 1,\allowbreak 2,\allowbreak -3,\allowbreak -2,\allowbreak -2,\allowbreak -4,\allowbreak -1,\allowbreak 1,\allowbreak -1,\allowbreak -2,\allowbreak 2,\allowbreak 3,\allowbreak 3,\allowbreak 1,\allowbreak 1,\allowbreak 4,\allowbreak 4,\allowbreak -2,\allowbreak -3,\allowbreak 3)\)
\item[\(49\)] \((1,\allowbreak -1,\allowbreak 2,\allowbreak 2,\allowbreak 2,\allowbreak 2,\allowbreak -3,\allowbreak -3,\allowbreak -4,\allowbreak 4,\allowbreak -4,\allowbreak 3,\allowbreak -1,\allowbreak -3,\allowbreak -4,\allowbreak 4,\allowbreak 4,\allowbreak -2,\allowbreak -3,\allowbreak -2,\allowbreak 4,\allowbreak 1,\allowbreak -2,\allowbreak -1,\allowbreak -1,\allowbreak -1,\allowbreak -4,\allowbreak -3,\allowbreak 4,\allowbreak 4,\allowbreak -3,\allowbreak -2,\allowbreak -3,\allowbreak -1,\allowbreak 1,\allowbreak 1,\allowbreak 2,\allowbreak -4,\allowbreak -2,\allowbreak 4,\allowbreak -1,\allowbreak -4,\allowbreak 2,\allowbreak -2,\allowbreak 3,\allowbreak -3,\allowbreak 3,\allowbreak -3,\allowbreak 4)\)
\item[\(51\)] \((1,\allowbreak 2,\allowbreak 3,\allowbreak 3,\allowbreak 2,\allowbreak 2,\allowbreak 4,\allowbreak 1,\allowbreak -4,\allowbreak -4,\allowbreak 1,\allowbreak -3,\allowbreak 2,\allowbreak 2,\allowbreak -3,\allowbreak 1,\allowbreak 3,\allowbreak 1,\allowbreak 4,\allowbreak -3,\allowbreak -3,\allowbreak 1,\allowbreak 3,\allowbreak 4,\allowbreak 4,\allowbreak -4,\allowbreak -1,\allowbreak -4,\allowbreak -4,\allowbreak 2,\allowbreak -1,\allowbreak 2,\allowbreak -2,\allowbreak 4,\allowbreak -1,\allowbreak -2,\allowbreak 1,\allowbreak -2,\allowbreak 3,\allowbreak -3,\allowbreak 2,\allowbreak 1,\allowbreak 1,\allowbreak -1,\allowbreak 1,\allowbreak -1,\allowbreak 3,\allowbreak -3,\allowbreak -2,\allowbreak 2,\allowbreak 3)\)
\end{itemize}}
\noindent
Let \(\ell=15\). By \eqref{forced}, for each \(k\) the entry \(v_{-k}\)
is determined by \(v_k\) and \(f(k)\) when \(v_k=\pm e_1,\pm e_2\), and
there are two possibilities for it when \(v_k=\pm e_0,\pm e_3\). An
exhaustive computer search over the \(2^7\) functions \(f\) with
\(f(0)=-1\) and \(f(1-k)=f(k)\), and over all sequences \(v\) compatible
with them, shows that the seven correlations never vanish simultaneously.
\end{proof}

Thus, for every odd \(\ell\) with \(3\le\ell\le53\) other than \(15\) and every triple
\(A,B,C\) of order \(w\) as in Proposition~\ref{nonalternate}, there is
a paired real Hadamard matrix of order \(4\ell w\), and a real Hadamard
matrix of order \(8(2\ell w+1)\) whenever a real conference matrix of
order \(2\ell w+2\) exists. Pairings of Cooper--Wallis arrays of lengths
\(7\) and \(13\) were obtained earlier by Kline \cite{Kline1,Kline2}.

The set of words of a given length has the following symmetries.
Let \(\rho\) be the substitution \(e_1\mapsto e_2\mapsto-e_1\) in every
entry, and let \(\sigma\) take \((v_k)\) to \((Tv_{-k})\), where
\(T=\operatorname{diag}(1,1,-1,-1)\) in the basis \(e_0,e_1,e_2,e_3\).
Both take words to words with the same function \(f\), as one checks
case by case from \eqref{forced}, and \(\sigma\rho\sigma=\rho^{-1}\).
Thus a dihedral group of order \(8\) acts on the words of length
\(\ell\). Words are not rare. For instance, an exhaustive search gives
\(32\), \(16\) and \(208\) words of lengths \(7\), \(11\) and \(13\),
respectively. For \(\ell=7\) and \(\ell=11\) they form four orbits and
two orbits of this group. For \(\ell=15\) none of the five functions
\(a\) of Lemma~\ref{units} leads to a word, and we do not know a
conceptual reason for this.

\paragraph{Prescribing only the four-row rectangle.}
A word prescribes more than the lift requires. In \eqref{liftPhi} the
four rows \(1,2,h+1,h+2\) of \(H\) come from one row pair of \(K\), and
the columns of the \(4\times2q\) rectangle are the two copies of the
agreement set of this pair, together with two further columns. The lift
requires only that \(K\) be paired, that is, that the two rows of each
row pair agree in exactly one column of each column pair. In
Proposition~\ref{nonalternate} the four entries at each index form a
signed column of \(\mathcal A\), and we required in addition that the
first-quarter agreements of \(P_r\) form a union of sets \(F_k\). We
now drop both restrictions.

Let \(\ell>1\) be odd and let \(A,B,C\) be commuting indeterminates. By
a \emph{design of length \(\ell\)} we mean four sequences
\(\alpha,\beta,\gamma,\delta\) on \(\Z_\ell\) with values in
\(\{\pm A,\pm B,\pm C\}\) such that, for each \(k\), the entries
\(\alpha(k),\beta(k),\gamma(k),\delta(k)\) are \(A,A,B,C\) up to order
and signs, and
\begin{equation}\label{designcorr}
 \sum_{\xi}\sum_{j\in\Z_\ell}\xi(j)\xi(j+h)=0
       \qquad(0\ne h\in\Z_\ell),
\end{equation}
where \(\xi\) runs through \(\alpha,\beta,\gamma,\delta\). Put
\(d_k=\alpha(k)\delta(-k)\) and reduce this monomial by
\(A^2=B^2=C^2=1\), so that \(d_k\in\{\pm1,\pm AB,\pm AC,\pm BC\}\). We
call the design \emph{paired} if
\begin{equation}\label{designpair}
 d_{1-k}=d_k\qquad(k\in\Z_\ell).
\end{equation}
Every word gives a paired design. Indeed, over commuting indeterminates
with \(D=A\) the columns of \(\mathcal A\) are orthogonal, so the left
side of \eqref{designcorr} is
\((2A^2+B^2+C^2)\sum_k\langle v_k,v_{k+h}\rangle\), and \eqref{forced}
gives \(d_k=f(k)\). Thus, up to the normalization \(v_0=e_0\), the
words are the paired designs in which every \(d_k\) is \(\pm1\) and the
entries at each index form a signed column of \(\mathcal A\).

\begin{proposition}\label{design15}
Let \(\alpha,\beta,\gamma,\delta\) be a paired design of odd length
\(\ell>1\), and let \(A,B,C\) be pairwise amicable sign matrices of
order \(w\) with \(2AA^\top+BB^\top+CC^\top=4wI_w\). Form \eqref{gs1}
from the block circulants \(M_\xi=(\xi(j-i))_{i,j\in\Z_\ell}\), the
transposes being taken on the array of letters before substitution.
This gives a real Hadamard matrix of order \(4\ell w\) which is paired by
\eqref{pairs}. If a real conference matrix of order \(q+1\) exists for
\(q=2\ell w+1\), the lift gives a real Hadamard matrix of order \(8q\)
and a family of this order with a \(4\times2q\) rectangle.

A paired design of length \(15\) exists.
\end{proposition}
\begin{proof}
Over the commuting indeterminates, the off-diagonal blocks of the row
Gram vanish as in the proof of Theorem~\ref{rigidword}. Each diagonal
block is \(\ell(2A^2+B^2+C^2)I_\ell\), since every index contributes
\(2A^2+B^2+C^2\) at shift zero and \eqref{designcorr} disposes of the
nonzero shifts. Substituting as in the proof of
Proposition~\ref{nonalternate} gives the row Gram \(4\ell wI\).

The four entries of \eqref{pairedblock} are taken at a common position
\((r,s)\) of the blocks. Their product is \(-1\) times the \((r,s)\)
entry of \(d_kd_{1-k}\), where a monomial is evaluated as the entrywise
product of the corresponding sign matrices. Entrywise squares of sign
matrices are identically one, so by \eqref{designpair} the product is
\(-1\). Pairs of type~II give the transpose, and the computation for
pairs of different types following \eqref{pairs} holds for arbitrary
sequences. Thus \eqref{pairs} pairs the matrix. The lift \eqref{liftPhi}
and the discussion following it apply to every paired real Hadamard
matrix of order \(2(q-1)\).

For \(\ell=15\) take the following four sequences, the entries starting
at \(k=0\).
\[
\setlength{\arraycolsep}{2.6pt}
\begin{array}{c|rrrrrrrrrrrrrrr}
\alpha&C&A&C&B&B&-A&A&A&-A&-C&-B&C&A&A&A\\
\beta&A&-A&A&A&C&C&-B&-A&-B&-A&A&A&-B&-C&B\\
\gamma&B&-B&A&-C&A&A&-C&B&A&-B&-A&A&-C&B&-A\\
\delta&A&-C&-B&-A&A&-B&A&C&-C&A&-C&-B&-A&-A&C
\end{array}
\]
Each column contains \(A\) twice and \(B,C\) once each, up to sign.
Direct substitution verifies \eqref{designcorr}: for each of the shifts
\(h=1,\ldots,7\) the coefficients of the six monomials
\(A^2,B^2,C^2,AB,AC,BC\) vanish, and opposite shifts give the same sum.
Moreover
\[
 (d_k)_{k=0}^{14}=(AC,AC,-AC,-AB,-1,AC,1,-AC,-AC,-AC,1,AC,-1,-AB,-AC),
\]
which satisfies \eqref{designpair}.
\end{proof}

This design is not a word, since \(d_k\ne\pm1\) for eleven indices, and
its entries at \(k=0\), namely \((C,A,B,A)\), do not form a signed
column of \(\mathcal A\). Thus there is no contradiction with
Proposition~\ref{words}. On \(F_k\) the two rows of \(P_r\) agree in
column \(s\) exactly when the \((r,s)\) entry of \(d_k\) is \(-1\). For
the four indices with \(d_k=\pm1\) they agree on all of \(F_k\) or
nowhere on \(F_k\), as for a word. For the other eleven indices the
agreement depends on \(r\) and \(s\). We found the design by a computer
search. Over commuting indeterminates, the array \eqref{gs1} formed from
it is an orthogonal design of order \(60\) and type \((30,15,15)\) in the
sense of \cite{SY}.

Together with Proposition~\ref{words}, Proposition~\ref{design15} shows
that for every odd \(\ell\) with \(3\le\ell\le53\) and every triple
\(A,B,C\) of order \(w\) as above there is a paired real Hadamard matrix
of order \(4\ell w\), and a real Hadamard matrix of order
\(8(2\ell w+1)\) whenever a real conference matrix of order
\(2\ell w+2\) exists.

\paragraph{The orders \(18968\) and \(21368\).}
For \(w=79\) let \(X,Y\) be the matrices of Lemma~\ref{seedborder}(ii)
for the prime \(\nu=157\), obtained from the sequences \(\varphi,\psi\)
above, and take \(A=Y\), \(B=X+I_{79}\), \(C=X-I_{79}\) as in the proof
of Theorem~\ref{large}(a). Proposition~\ref{design15} gives a paired
real Hadamard matrix of order \(60\cdot79=4740\). Here \(q=2371\) is a
prime, and the lift with the Paley conference matrix of order \(2372\)
gives a family of order \(18968\) with a \(4\times4742\) rectangle.

For \(w=89\) Lemma~\ref{seedborder} is not available in this form, since
\(2w-1=177\) is not a prime power. We use instead the variation of
Miyamoto's construction \cite{Miyamoto} due to Seberry and Balonin
\cite[Section~2.3]{SB2}. Williamson-type matrices of this kind with a
repeated member were used in a paired design by Kline \cite{Kline2},
for the prime \(113\) and the order \(23512\), following an observation
of Kumar \cite[Sections~7 and~26 of the notes]{Kumar}. Let \(P,Q\) be the matrices of order \(44\)
given by \eqref{seedfunctions} for \(\nu=89\) and \(L=\Z_{44}\). They are
symmetric and commute, and \(P^2+Q^2=89I_{44}-2J_{44}\) by \eqref{seed}.
Let \(\chi\) be the quadratic character of \(\F_{43}\) and let \(M\) be
the matrix indexed by \(\F_{43}\) with entries \(M_{xy}=\chi(x+y)\) for
\(x+y\ne0\) and \(M_{xy}=-1\) for \(x+y=0\). Since \(\chi(-1)=-1\), we
have \(M\one_{43}=-\one_{43}\) and \(M^2=44I_{43}-J_{43}\). Hence
\[
 H_0=\begin{pmatrix}1&\one_{43}^\top\\ \one_{43}&M\end{pmatrix}
\]
is a symmetric real Hadamard matrix of order \(44\). Put
\(J_2^-=2I_2-J_2\) and
\[
 S_A=H_0\otimes J_2^-,\qquad
 S_B=P\otimes J_2+I_{44}\otimes J_2^-,\qquad
 S_C=Q\otimes J_2 .
\]
These are symmetric sign matrices of order \(88\). They commute, since
\(J_2J_2^-=0\). Their row sums are \(0,2,0\), and
\[
 2S_A^2+S_B^2+S_C^2=2(P^2+Q^2)\otimes J_2+2(2H_0^2+I_{44})\otimes J_2^-
     =356I_{88}-4J_{88}.
\]
Now border these matrices by putting
\[
 A=\begin{pmatrix}1&\one_{88}^\top\\ \one_{88}&S_A\end{pmatrix},\qquad
 B=\begin{pmatrix}1&-\one_{88}^\top\\ -\one_{88}&S_B\end{pmatrix},\qquad
 C=\begin{pmatrix}1&\one_{88}^\top\\ \one_{88}&S_C\end{pmatrix}.
\]
Block multiplication shows that \(A,B,C\) are commuting symmetric sign
matrices of order \(89\) with \(2A^2+B^2+C^2=356I_{89}\).
Proposition~\ref{design15} gives a paired real Hadamard matrix of order
\(60\cdot89=5340\). Here \(q=2671\) is a prime, and the lift with the
Paley conference matrix of order \(2672\) gives a family of order
\(21368\) with a \(4\times5342\) rectangle.

The same construction applies to every prime power
\(\nu\equiv1\pmod4\) for which a symmetric real Hadamard matrix \(H_0\)
of order \((\nu-1)/2\) exists. It gives commuting symmetric sign
matrices \(A,B,C\) of order \(w=\nu\) with \(2A^2+B^2+C^2=4wI_w\). For
\(\nu=73\) one may take for \(H_0\) Paley's symmetric Hadamard matrix
of order \(36=2(17+1)\) \cite{Paley}.

In both orders the matrix was built and \(HH^\top=nI_n\) was verified
by an exact computation.

\section{Prescribing a rectangle by translation}\label{sec:border}

We prove Theorem~\ref{large}(b). As in the lift \eqref{liftPhi},
we first complete a matrix by Lemma~\ref{completion} and then
take sums and differences. Here a single row of the completed
matrix will give the two rows of our rectangle. Put
\[
 r=ks,\quad d=k/2,\quad \ell=k+1,\quad m=2r+\ell,
\]
where \(k\in\{2,4,8\}\) and \(s\ge1\). The Hadamard matrix of order
\(4m\) is assembled in four steps.
\begin{enumerate}
\setlength{\itemsep}{1pt}
\item[(i)] From a pair \(P,Q\) as in \eqref{seed} and a free action of
a group of order \(k/2\), we build a \((0,\pm1)\)-matrix \(A\) of order
\(4r\) with \(AA^\top=mI-2I_4\otimes J_r\), one of whose rows has the
prescribed support (Theorem~\ref{orbitversion}).
\item[(ii)] From a \(W(4s+4,4s+2)\) we build a matrix \(B\) which is
nonzero exactly where \(A\) is zero, with \(mI-BB^\top\) of rank \(4k\)
(Lemma~\ref{twozeros}).
\item[(iii)] We adjoin \(4+4k=4\ell\) rows and columns, four for \(A\)
and \(4k\) for \(B\), to obtain a matrix \(G\) of order \(4m\) with
\(GG^\top=mI\) (Lemma~\ref{completion}).
\item[(iv)] We border by two matrices of order \(4\ell\) which depend
only on \(k\), and take sums and differences (Lemma~\ref{borderlemma}).
\end{enumerate}

\paragraph{Choosing the columns of the rectangle.}
The Hadamard matrix \(H\) will have order \(4m=4\ell+8r\).
Write \(L=\Z_r\) and \(\Omega=\{0,1,2,3\}\times L\).
We index the last \(8r\) rows and columns by triples
\((z,j,x)\in\Z_2\times\Omega\),
and call the first \(4\ell\) rows and columns the border.
For \(j=0,1,2,3\) we call \(\{j\}\times L\) quarter \(j\).
We choose the rows \((0,0,0)\) and \((1,0,0)\), interchanged
by translation in the \(\Z_2\) coordinate. In each copy of \(\Omega\)
they are to agree at \((j,x)\) precisely for \(x\in S_j\), where
\begin{equation}\label{selection}
 S_0=L\setminus\{0\},\qquad S_1=L,\qquad
 S_2=2sL,\qquad S_3=s+2sL .
\end{equation}
Here \(2sL=\{2si:0\le i<d\}\) and \(S_2,S_3\) partition the subgroup
\(sL\) of order \(k\). This gives \(2(2r-1+k)=2m-4\) columns,
so we prescribe four more agreements in the first four columns of the border.
For instance, in order \(5028\) the four sets have sizes \(623,624,4,4\).

Put \(\mathcal F=F_2\otimes I_{4r}\). We seek matrices \(A,B\)
on \(\Omega\) with entries \(0,\pm1\), exactly one of
\(A_{ij},B_{ij}\) being nonzero at each position. Then
\begin{equation}\label{sumdifference}
 M=\mathcal F(A\oplus B)\mathcal F
   =\begin{pmatrix}A+B&A-B\\ A-B&A+B\end{pmatrix}
\end{equation}
has entries in \(\{1,-1\}\). The two chosen rows of \(M\) agree precisely
on the two copies of the support of row \((0,0)\) of \(A\).
This determines the support we need in that row. We will border
\(A\oplus B\) before taking sums and differences to obtain
orthogonality and the four remaining agreements.

The relation between agreements and supports in \eqref{sumdifference}
also occurs in Lavi's construction of a real Hadamard matrix of
order \(6876\) \cite{Lavi}, which uses four pairs of sequences on
\(\Z_{95}\) with complementary supports and conditions on these
supports. For the related constructions of Miller in order \(2676\),
Egan, Kotsireas, London and \'O Cath\'ain in order \(4460\), and Verma
in order \(8860\), see \cite[Section~4 and Table~6]{Survey}.
Here the choice of
\(S_2,S_3\) in \eqref{selection} lets us prescribe the support
of \(A\) using the orbits of a group of order \(k/2\). We can then use
any conference array of order \(2s+2\) to construct \(B\).

\subsection*{Constructing the two complementary matrices}
In \eqref{selection}, \(S_2\) and \(S_3\) are orbits of the
subgroup \(2sL\) acting by translation. We first give a construction
in which the action on the indices need not be by translations.

\begin{theorem}\label{orbitversion}
Let \(k\in\{2,4,8\}\), \(s\ge1\) and \(r=ks\). Suppose there exist
a conference array of order \(2s+2\) and matrices \(P,Q\) of order
\(r\) as in \eqref{seed}. Let a group \(\Gamma\) of order \(d=k/2\) act
freely on the common index set \(L\) of \(P,Q\) by permutation
matrices \(T_u\) satisfying
\begin{equation}\label{orbitaction}
 T_uP=PT_u,\qquad T_uQ=QT_u^\top\qquad(u\in\Gamma).
\end{equation}
Fix an index \(0\in L\) and let \(O\) be its orbit. There is a
real Hadamard matrix of order \(4(2r+k+1)\), with rows and columns
indexed as above, in which the rows \((0,0,0)\) and \((1,0,0)\) agree
precisely in the first four border columns
and, in each copy of \(\Omega\), in the columns given by
\[
 S_0=L\setminus\{0\},\qquad S_1=L,\qquad S_2=S_3=O.
\]
For \(k=2\) no permutation hypothesis is needed.
\end{theorem}

For \(k=2\) it therefore suffices to have a conference matrix of
order \(4s+2\) as in Lemma~\ref{seedborder}(iii) and a
\(W(4s+4,4s+2)\), by Lemma~\ref{twozeros} below. The two matrices
can be chosen independently.

\smallskip\noindent\emph{Proof of Theorem~\ref{orbitversion}.}
The proof occupies the rest of this subsection. It ends after
Lemma~\ref{borderlemma} and the choice of the matrices \(U,V\). Put
\[
 C_0=\begin{pmatrix}P&Q\\-Q&P\end{pmatrix},\qquad
 R=\begin{pmatrix}0&I_r\\-I_r&0\end{pmatrix},\qquad
 \widehat T_u=\operatorname{diag}(T_u,T_u^\top).
\]
Since \(P,Q\) are symmetric by Lemma~\ref{seedborder}, \eqref{seed}
gives \(C_0C_0^\top=C_0^\top C_0=\nu I_{2r}-2I_2\otimes J_r\)
with \(\nu=2r+1\). The row sums in \eqref{seed} give
\(C_0(I_2\otimes\one_r)=I_2\otimes\one_r\).
Both \(R\) and each \(\widehat T_u\) commute with \(C_0\) by
\eqref{orbitaction}, applied to \(u\) and to \(-u\). Moreover \(R^\top=-R,\ R \widehat T_u=\widehat T_u^\top R\).

We need \(d\) nonzero entries in each of quarters \(2,3\) in
the first row of \(A\). Since \(d=1,2\) or \(4\), the group \(\Gamma\)
is abelian. Write it additively and choose sign functions \(\sigma,\tau\)
on \(\Gamma\) as follows, listing the identity first.
\[
\begin{array}{c|cc|cc}
 k& \sigma&\tau&\sum \sigma&\sum \tau\\ \hline
 2 &(1)&(1)&1&1\\
 4 &(1,1)&(1,-1)&2&0\\
 8 &(1,1,1,-1)&(1,1,-1,1)&2&2
\end{array}
\]
In each case \(N_\sigma+N_\tau=k\delta_0\). Indeed, for either group of
order four, a word with just one minus sign has zero autocorrelation
at every nonzero shift, since exactly two of the four products at
such a shift contain the minus sign. Put
\[
 \Theta_\sigma=\sum_{u\in\Gamma} \sigma(u)\widehat T_u,\qquad \Theta_\tau=\sum_{u\in\Gamma}\tau(u)\widehat T_u,
 \qquad V_0=\Theta_\sigma+\Theta_\tau R .
\]
We have \(\widehat T_u\widehat T_w=\widehat T_{u+w}\), so \(\Theta_\sigma,\Theta_\tau\) commute.
Using \(R \Theta_\sigma^\top=\Theta_\sigma R\) and \(R \Theta_\tau^\top=\Theta_\tau R\), we obtain
\[
 V_0 V_0^\top=\Theta_\sigma\Theta_\sigma^\top+\Theta_\tau\Theta_\tau^\top
 =\sum_{u\in\Gamma}\big(N_\sigma(u)+N_\tau(u)\big)\widehat T_u=kI_{2r}.
\]
In every one of the four \(r\times r\) blocks of \(V_0\), two
indices give a nonzero entry exactly when they belong to the same orbit.
Indeed, the action is free, so there is then exactly one group
element carrying the first index to the second. In particular
the support of \(V_0\) is symmetric.

Now take
\[
 A=\begin{pmatrix} C_0&V_0\\-V_0^\top&C_0^\top\end{pmatrix}.
\]
In row \((0,0)\) the diagonal block \(C_0\) has support
\(L\setminus\{0\}\) in quarter \(0\) and \(L\) in quarter \(1\).
The block \(V_0\) adds precisely \(O\) in each of quarters \(2,3\).
The off-diagonal block of \(AA^\top\) vanishes since \(V_0\)
commutes with \(C_0\). Hence
\[
 AA^\top=mI_{4r}-2I_4\otimes J_r .
\]
Let \(\mathcal I=I_4\otimes\one_r\) be the matrix of the indicators of
the four quarters. Then \(AA^\top=mI-2\,\mathcal I\mathcal I^\top\) and
\begin{equation}\label{constact}
 A\mathcal I=\mathcal I\begin{pmatrix} I_2&\Sigma\\-\Sigma^\top&I_2\end{pmatrix},
 \qquad
 \Sigma=\begin{pmatrix}\sum \sigma&\sum \tau\\-\sum \tau&\sum \sigma\end{pmatrix}.
\end{equation}
Thus only the two sums in the table enter the border. These four
columns will be adjoined in the completion step.

\paragraph{The support of \(B\).}
Divide \(\Omega\) into two halves consisting of quarters \(0,1\)
and \(2,3\), respectively. In both diagonal blocks of \(A\) the
only zeros are on the diagonal. We therefore seek \(B\) of the form
\[
 B=\begin{pmatrix}I_{2r}&W\\-W^\top&I_{2r}\end{pmatrix}
\]
with \(W\) zero exactly on the support of \(V_0\) and \(\pm1\) elsewhere.
The matrix \(W\) is constructed in the next paragraph.
Label each index by its orbit. There are \(r/d=2s\) labels, each
occurring \(d\) times in each quarter. Thus the zeros of \(W\) form
\(2s\) disjoint squares of side \(2d=k\), one for each orbit.

\paragraph{Constructing the matrix \(W\).}
To fill the other entries of \(W\) we use the following parameters.
\[
 \begin{array}{c|ccc|ccc}
 k&a&b&h&\text{parts}&\text{border columns per part}&4\ell\\\hline
 2&2&1&2&2&6&12\\
 4&1&2&2&4&5&20\\
 8&1&2&4&4&9&36
 \end{array}
 \qquad ab=2,\quad h=ad,\quad 2sh=ar,\quad bh=k .
\]
Divide each half into \(b\) consecutive parts of \(a\) quarters each:
for \(k=2\) a part is a half, and for \(k=4,8\) it is a quarter. Fix
an order of the \(2s\) orbits with \(O\) first, and an order of the
points of each orbit, with \(0\) first in \(O\). Use the same orders
in all parts. Within a part, list the points \((j,x)\) by the orbit of
\(x\), then by \(j\), then by \(x\). Each orbit contributes \(h=ad\)
consecutive points to each part.
Use this order on \(\Omega\) from now on, permuting the rows
and columns of \(A\) accordingly. The weighing matrix will give a
matrix \(W_0\) with zero squares of side \(h\), and \(W=F_b\otimes W_0\)
then has zero squares of side \(bh=k\).

Put \(F_1=(1)\) and \(F_4=F_2\otimes F_2\).
The squares of zeros needed for \(W\)
can be obtained from the zeros of a weighing matrix. For the
structure of weighing matrices of weight two less than their
order see Craigen \cite{CraigenWeight}. We give the short argument
that yields the form needed here.

\begin{lemma}\label{twozeros}
A conference array of order \(2s+2\) exists if and only if a
\(W(4s+4,4s+2)\) exists. Up to row and column permutations, every
such weighing matrix has zero diagonal blocks of order two and
Hadamard matrices of order two in all other blocks.
\end{lemma}
\begin{proof}
Each row and each column has two zeros. If the zero sets of two rows
met in exactly one column, the rows would have \(4s+1\) common nonzero
positions and an odd inner product. So two zero sets are equal or
disjoint. A column \(c\) is zero in exactly two rows. Their zero sets
both contain \(c\), hence coincide. Thus the rows fall into \(2s+2\)
pairs with a common zero set, and these sets partition the columns.
Order the rows and columns by these pairs. The diagonal blocks vanish.

Let \(\rho_1,\rho_2\) be the rows of one pair, and \(\rho_3\) a row of
another pair, with zero set \(\pi\). The rows \(\rho_1,\rho_2\) are
orthogonal on their \(4s+2\) common nonzero positions, so the product
of \(\rho_1(c)\rho_2(c)\) over these positions is \((-1)^{2s+1}=-1\).
Outside \(\pi\) there are \(4s\) of them. There each of
\(\rho_1,\rho_2\) disagrees with \(\rho_3\) exactly \(2s\) times, so
the product of \(\rho_1(c)\rho_2(c)\) over these \(4s\) positions is
\(1\). Hence it is \(-1\) over \(\pi\), and the block on
\(\{\rho_1,\rho_2\}\times\pi\) is Hadamard.
Right multiplication by \(I_{2s+2}\otimes F_2/2\) takes each
Hadamard block to a signed permutation matrix and divides the
row Gram matrix by two. This gives the conference array.
Conversely, \(D=\mathcal C(I_{2s+2}\otimes F_2)\) has entries
\(0,\pm1\) and \(DD^\top=2(2s+1)I_{4s+4}\).
\end{proof}

Put a \(W(4s+4,4s+2)\) in the form of Lemma~\ref{twozeros} and
single out its first two block rows and columns. Interchanging the
first two block rows and signing and permuting rows within them gives
\[
 \mathcal W_2=\begin{pmatrix}-I_2\otimes F_2&Y_2^\top\\ X_2&B_2\end{pmatrix}
\]
with \(X_2,Y_2\) sign matrices of size \(4s\times4\). Here \(B_2\) has
order \(4s\), zero diagonal blocks of order two and Hadamard blocks
elsewhere.
We need the corresponding form for block size \(h\),
\[
 \mathcal W_h=\begin{pmatrix}-I_2\otimes D_h&Y^\top\\ X&W_0\end{pmatrix},
 \qquad \mathcal W_h\mathcal W_h^\top=h(2s+1)I,
\]
where \(X,Y\) are sign matrices of size \(ar\times2h\) and
\(W_0\) has zero diagonal blocks of order \(h\) and entries \(\pm1\) elsewhere.
For \(h=2\) this is just the preceding matrix with \(D_2=F_2\).
For \(h=4\) the matrix \(\mathcal W_2\otimes F_2\) has the right
zeros, with \(F_4\) in place of \(D_h\). We change basis to make
\(D_4\) diagonal. Put
\[
 Q_4=I_4-J_4/2,\quad P_4=F_4Q_4/2,\quad
 E_4=\operatorname{diag}(1,-1,-1,-1).
\]
In \(\mathcal W_2\otimes F_2\) multiply the first eight rows on
the left by \(I_2\otimes P_4^\top\) and the first eight columns
on the right by \(I_2\otimes Q_4E_4\). Both changes are orthogonal,
and \(D_4=P_4^\top F_4 Q_4E_4=2E_4\). Within each block of four
columns, the rows of \(X_2\otimes F_2,Y_2\otimes F_2\) are signed
rows of \(F_4\). Thus \(X,Y\) have entries in \(\{1,-1\}\), since
\(F_4Q_4\) negates just the constant row of \(F_4\) and
\(F_4P_4=2Q_4\). Thus \(W_0=B_2\) for \(h=2\) and
\(W_0=B_2\otimes F_2\) for \(h=4\). In both cases \(D_h\) is symmetric
and \(D_h^2=hI\). Take \(W=F_b\otimes W_0\).
It vanishes precisely where the labels agree.

\paragraph{Completing the matrix.}
We now apply the same completion as in the lift \eqref{liftPhi},
this time to \(\mathcal T=A\oplus B\). The columns to be adjoined are
already present in the two constructions. For \(A\) they come from
the four indicators of the quarters, and for \(B\) from the blocks \(X,Y\)
of \(\mathcal W_h\).

The matrix \(E\) has size \(8r\times4\ell\). Its columns fall into
\(2b\) parts of \(a\ell=2h+a\) columns, and the columns of a part are
supported on the rows of the corresponding part of \(\Omega\), in both
copies. The top and bottom rows of blocks below refer to the copies of
\(\Omega\) for \(A\) and \(B\), respectively.
In each part let \(K\) be the \(ar\times a\) matrix of indicators
of its \(a\) quarters, in the order specified above. Form \(E\)
by taking, for each part in turn, the columns
\[
 \begin{pmatrix}0&KF_a\\ X&0\end{pmatrix}
 \quad\text{in the first half},\qquad
 \begin{pmatrix}0&KF_a\\ Y&0\end{pmatrix}
 \quad\text{in the second half},
\]
extended by zero outside that part.

The row and column Gram equations of \(\mathcal W_h\) give
\(X^\top X=Y^\top Y=arI\) and
\[
 W_0W_0^\top=h(2s+1)I-XX^\top,\qquad
 W_0^\top W_0=h(2s+1)I-YY^\top .
\]
Since \(BB^\top=\operatorname{diag}(I+WW^\top,I+W^\top W)\)
and \(1+bh(2s+1)=m\), these identities and
\(b(KF_a)(KF_a)^\top=2KK^\top\) give
\[
 \mathcal T\mathcal T^\top+bEE^\top=mI,\qquad bE^\top E=2rI.
\]

It remains to compute \(\mathcal TE\). Partition \(\Sigma\) in \eqref{constact}
into \(b\times b\) blocks \(\Sigma_{ij}\) of order \(a\).
Then \(\mathcal TE=EZ\), where
\begin{equation}\label{smallblock}
\begin{split}
 Z&=\begin{pmatrix}I_{2\ell}&\Lambda\\-\Lambda^\top&I_{2\ell}\end{pmatrix},\\
 \Lambda_{ij}&=\operatorname{diag}\big((F_b)_{ij}D_h,\,
 (F_b)_{ij}D_h,\,F_a^\top \Sigma_{ij}F_a/a\big).
\end{split}
\end{equation}
Indeed, the first two blocks follow from \(W=F_b\otimes W_0\)
and the off-diagonal Gram equations
\(W_0Y=X(I_2\otimes D_h)\), \(W_0^\top X=Y(I_2\otimes D_h)\).
The last block is the change of basis in \eqref{constact} by
\(F_a/\sqrt a\) in each part. Lemma~\ref{completion} applied to
\(\mathcal T,\sqrt b\,E\) now gives
\[
 G=\begin{pmatrix}-Z^\top&\sqrt b\,E^\top\\
                 \sqrt b\,E&\mathcal T\end{pmatrix},
 \qquad GG^\top=mI_{4m}.
\]
In particular \(Z^\top Z=\ell I\), so \(\Lambda^\top\Lambda=kI\).

\paragraph{The four remaining agreements.}
The matrix \(Z\) depends only on \(k\). We now choose the border
so that the two rows agree in exactly four of its columns.
For related bordering arguments see \cite[Section~3]{Survey}.

\begin{lemma}\label{borderlemma}
With \(G,Z,E\) as above, let \(U,V\) be matrices of order \(4\ell\) with entries \(0,\pm1\).
Partition their columns as in \(E\). Suppose each row has exactly
one nonzero entry in each of the \(2b\) parts and
\begin{equation}\label{uvcorner}
 UU^\top=VV^\top=2bI,\qquad
 (UZV^\top)_{ij}\in\{-b,b\}\quad\text{for all }i,j.
\end{equation}
Then, up to a permutation of the border columns, the matrix
\[
 H=\big((V/\sqrt b)\oplus\mathcal F\big)\,
     G\,\big((U^\top/\sqrt b)\oplus\mathcal F\big)
\]
satisfies the conclusion of Theorem~\ref{orbitversion}. In block form,
\[
 H=\begin{pmatrix}
  -VZ^\top U^\top/b & VE^\top\mathcal F\\[2pt]
  \mathcal FEU^\top & \mathcal F(A\oplus B)\mathcal F
 \end{pmatrix},
\]
with diagonal blocks of orders \(4\ell\) and \(8r\).
\end{lemma}
\begin{proof}
Both outside factors have row Gram matrix \(2I\). The corner
\(-VZ^\top U^\top/b\) and the opposite block \(M\) in
\eqref{sumdifference} have entries in \(\{1,-1\}\). Each row of
\(\mathcal F E\) has \(\pm1\) entries throughout one part and zeros elsewhere.
Thus \(\mathcal F E U^\top\) and \(VE^\top\mathcal F\) also have
entries in \(\{1,-1\}\).

Let \(x\) be the sum of the two chosen coordinate vectors.
As in the lift, put \(u=\mathcal L^\top x/2\), where \(\mathcal L\)
is the left factor in Lemma~\ref{rectlift}. Here \(u\) is the single coordinate vector of \((0,0)\)
in the copy for \(A\). With \(e=e_{(0,0)}\in\R^\Omega\),
the row \(u^\top G\) times the right factor is
\[
 (w^\top U^\top,\ e^\top A,\ e^\top A),\qquad
 w=E^\top\binom{e}{0} .
\]
The two copies of \(e^\top A\) give the \(2m-4\) prescribed
positions outside the border. Only the last \(a\) coordinates
of the first part can occur in \(w\). Each column of \(U\) has
\(2b\) nonzero entries, since \(U^\top U=2bI\), so at most \(2ab=4\) more positions occur.
Lemma~\ref{rectlift} forces all four. Since both nonzero entries
of \(x\) are positive, the support is exactly the agreement set
of the chosen rows. Put these four border columns first.
\end{proof}

\paragraph{Choosing the two matrices of order \(4\ell\).}
We construct \(U,V\) satisfying Lemma~\ref{borderlemma}
by the same method for all three values of \(k\).
In each half of \(\R^{4\ell}\) we shall choose an orthogonal basis,
written \(x_{z,i}\) in the first half and \(y_{z,i}\) in the second,
with \(z\in\Z_\ell\) and \(i\in\{0,1\}\). Each vector has one nonzero entry in each of the \(b\) parts of
its half, equal to \(1\) or \(-1\).
We arrange that
\begin{equation}\label{directedborder}
 |x_{z,i}^\top\Lambda y_{w,j}|=
 \begin{cases}b&w-z\in\Delta,\\0&\text{otherwise},\end{cases}
\end{equation}
where \(\Delta\) contains exactly one of \(\delta,-\delta\) for each
nonzero \(\delta\in\Z_\ell\) and does not contain zero. Thus for
\(z\ne w\) exactly one of \(x_z^\top\Lambda y_w\),
\(x_w^\top\Lambda y_z\) is nonzero.

For each \(z,i\) and \(\epsilon=\pm1\), take as rows of \(U,V\)
the transposes of
\[
 (x_{z,i},\epsilon y_{z,i}),\qquad
 (x_{z,i},\epsilon y_{z,1-i}),
\]
respectively, with the four rows for \(z=0\) first.
Both sets of rows are orthogonal with squared norm \(2b\).
Compare the row \((z,i,\epsilon)\) of \(U\) with the row
\((w,j,\epsilon')\) of \(V\). If \(z\ne w\), the identity blocks in
\eqref{smallblock} contribute zero to \(UZV^\top\), and
\eqref{directedborder} makes exactly one of the other blocks
contribute \(\pm b\). If \(z=w\), only the identity blocks
can contribute. The first contributes \(b\) if \(i=j\), the second
contributes \(\epsilon\epsilon' b\) if \(i=1-j\), and exactly one
of these conditions holds. This proves \eqref{uvcorner} once we
construct the bases.

For \(k=2\), the three diagonal blocks of \(\Lambda\) are the
sign matrices \(F_2,F_2,F_2^\top \Sigma F_2/2\). Label them \(1,2,0\)
in this order. Writing \(e_{z,i}\) for the standard vector at
position \(i\) of block \(z\) in either half, take
\(x_{z,i}=e_{z,i}\) and \(y_{z,i}=e_{z-1,i}\).
An entry of \(\Lambda\) between the selected coordinates
is nonzero precisely when \(z=w-1\), so \(\Delta=\{1\}\).

For \(k=4,8\), each part is a quarter, and the border coordinates
form four parts of \(\ell\) coordinates, one for each quarter \(j\).
Write \(e_{j,c}\) for the standard vector of coordinate
\(c\in\{0,\dots,\ell-1\}\) of part \(j\). Coordinate \(\ell-1\)
comes from the indicator.

For \(k=4\) we have \(\Sigma=2I_2\) and \(\Lambda^\top\Lambda=4I_{10}\).
Order the standard vectors in the second half in five pairs as follows.
\[
\begin{array}{c|ccccc}
 z&0&1&2&3&4\\\hline
 c_z&e_{2,4}&e_{2,0}&e_{3,0}&e_{2,2}&e_{3,2}\\
 d_z&e_{3,4}&e_{2,1}&e_{3,1}&e_{2,3}&e_{3,3}
\end{array}
\]
With subscripts in \(\Z_5\), put
\[
 x_{z,i}=\tfrac12\Lambda(c_z+(-1)^i d_z),\qquad
 y_{w,j}=d_{w-2}+(-1)^j c_{w-1}.
\]
Each basis is orthogonal, since \(\Lambda/2\) is orthogonal and
we take sums and differences of disjoint pairs of standard vectors.
In \(y_{w,j}\) the two vectors belong to different quarters. By
\eqref{smallblock}, \(x_{0,i}=e_{0,4}+(-1)^i e_{1,4}\).
For \(z=1,2\) we obtain \(e_{0,i}+e_{1,i}\) and
\(e_{0,i}-e_{1,i}\), respectively, and for \(z=3,4\) the same
formulas with \(i\) replaced by \(2+i\). Finally
\(\Lambda^\top x_{z,i}=2(c_z+(-1)^i d_z)\) has exactly one
nonzero coordinate in common with \(y_{w,j}\) when \(w-z=1,2\)
and none otherwise. Thus \(\Delta=\{1,2\}\).

For \(k=8\), take
\[
 x_{z,i}=e_{0,z-1}+(-1)^i e_{1,z-6},\qquad
 y_{w,j}=e_{2,w-2}+(-1)^j e_{3,w-3}
\]
with coordinates in \(\Z_9\). In each half these vectors are sums
and differences of disjoint pairs of standard vectors, one from
each quarter. Thus both bases are orthogonal. Each of the four blocks of
\(\Lambda\) is diagonal with diagonal entries \(\pm2\).
The four possible coordinate equalities occur respectively at
\(w-z=1,2,-4,-3\), so \(\Delta=\{1,2,-4,-3\}\).

In all three cases the four rows of \(U\) selecting the last
\(a\) coordinates of the first part are precisely those with
\(z=0\). Thus the prescribed columns are already first.
Lemma~\ref{borderlemma} completes the proof of
Theorem~\ref{orbitversion}.\hfill\(\square\)

\begin{proof}[Proof of Theorem~\ref{large}(b)]
Take \(\nu=2ks+1\) in \eqref{seedfunctions}. The subgroup
\(\Gamma=2sL\) of \(L=\Z_r\) acts freely by translations and satisfies
\eqref{orbitaction}, since \(P_{x+u,y+u}=P_{xy}\) and
\(Q_{x+u,y}=Q_{x,y+u}\) by \eqref{seedfunctions}. Its orbit of \(0\) is \(2sL\). Apply
Theorem~\ref{orbitversion} and relabel \(x\) as \(x+s\) in quarter
\(3\) alone, keeping the coordinates in the same order. This gives
\eqref{selection}.

Sign the columns to make the first chosen row positive. The
two rows now have ones on the prescribed \(2m\) columns and
opposite signs elsewhere, so both \(1\) and \(-1\) occur outside the
rectangle. In Lemma~\ref{borderlemma} we have
\(p_u=uu^\top\), so by Lemma~\ref{rectlift} putting \(t\in\T\)
on this rectangle amounts to multiplying the single selected
row of \(G\) by \(t\) before taking sums and differences.
Lemma~\ref{phaseclasses} gives pairwise inequivalence for
\(0<\arg t<\pi/2\). The last assertion of (b) is proved in the next
subsection, where we also give the conference arrays and the
parameters for the orders \(5028\), \(5748\), \(11364\) and \(11892\).
\end{proof}

For example, take \(k=8,\ s=177\). On each copy of each quarter
the label ordering sends the four sets in \eqref{selection} to
the respective integer intervals \([1,r),[0,r),[0,d),[0,d)\),
numbering from zero within a quarter. With \(r=1416,\ d=4\), this
gives \(2(1415+1416+4+4)+4=5682\) agreements including the
border.

\paragraph{The smallest case.}
Take \(k=2\) and \(s=1\), so that \(r=2\), \(\ell=3\), \(m=7\) and the
order is \(28\). Over \(\F_5\), \eqref{seedfunctions} gives
\(P=\left(\begin{smallmatrix}0&1\\1&0\end{smallmatrix}\right)\) and
\(Q=\left(\begin{smallmatrix}1&-1\\-1&1\end{smallmatrix}\right)\).
The group \(\Gamma\) is trivial, so \(V_0=I_4+R\), and we use the Paley conference
matrix of order \(4\). With the points of \(\Omega\) in the order
\((0,0),(1,0),(0,1),(1,1)\), followed by the same for quarters \(2,3\),
the two complementary matrices are
\[
\setlength{\arraycolsep}{2.5pt}
A=\left(\begin{array}{cccccccc}
0&+&+&-&+&+&0&0\\
-&0&+&+&-&+&0&0\\
+&-&0&+&0&0&+&+\\
+&+&-&0&0&0&-&+\\
-&+&0&0&0&-&+&+\\
-&-&0&0&+&0&-&+\\
0&0&-&+&+&+&0&-\\
0&0&-&-&-&+&+&0
\end{array}\right),\qquad
B=\left(\begin{array}{cccccccc}
+&0&0&0&0&0&+&+\\
0&+&0&0&0&0&+&-\\
0&0&+&0&-&-&0&0\\
0&0&0&+&-&+&0&0\\
0&0&+&+&+&0&0&0\\
0&0&+&-&0&+&0&0\\
-&-&0&0&0&0&+&0\\
-&+&0&0&0&0&0&+
\end{array}\right),
\]
where \(+\) and \(-\) stand for \(1\) and \(-1\). The first row of
\(A\) has support of size \(5=2r-1+k\), and the zeros of \(W\) form two
squares of side two. The construction gives a family of order \(28\)
with a \(2\times14\) rectangle.

\subsection*{Sources of conference arrays}
A quaternary conference matrix of order \(n\) is a matrix \(\mathcal E\)
with zero diagonal and fourth roots of unity elsewhere, satisfying
\(\mathcal E\mathcal E^*=(n-1)I_n\). It gives a conference array of order \(n\)
by replacing each entry \(a+bi\) by
\(\left(\begin{smallmatrix}a&-b\\b&a\end{smallmatrix}\right)\),
since this real representation takes conjugation to transposition.
In particular, if \(2s+1\) is a prime power, we may take Paley's
real conference matrix of order \(2s+2\) \cite{Paley}.

For comparison, when \(k=2\) put \(\nu=4s+1\). The order of \(H\)
is then \(4(\nu+2)\) and \(2s+2=(\nu+3)/2\). For prime powers \(\nu\),
Yamada \cite{Yamada89} obtained this order from a skew Hadamard matrix
or a symmetric conference matrix of order \((\nu+3)/2\). For primes
\(\nu\equiv1\pmod4\) it follows from a quaternary conference matrix of
that order by the complex Kiyasu--Yamada construction and Cohn's
construction \cite[Section~4]{Survey}, \cite[Section~2.3]{JP}.

For \(\nu\) prime, Kline obtained the same order from any
\(W(\nu+3,\nu+1)\) (see \cite[Table~4]{Survey}).
Since \(\nu+3=4s+4\) and \(\nu+1=4s+2\), Lemma~\ref{twozeros}
shows that for \(k=2\) and \(\nu\) prime the existence of the
real Hadamard matrix in Theorem~\ref{large}(b) already follows
from Kline's result. We use the same weighing matrix for \(k=4,8\)
whenever the corresponding hypotheses hold.

We next construct a quaternary conference matrix by bordering a
matrix with zero diagonal. Kumar used a related bordered form of
Sz\"oll\H{o}si's array \cite[Theorem~4]{Sz94} for order \(4204\)
(see \cite[Section~4]{Survey}). On an abelian
group \(G\) of order \(s\) take functions \(p',q'\) with values
in \(\{1,-1,i,-i\}\) except for \(p'(0)=0\), satisfying
\[
 N_{p'}(z)+N_{q'}(z)=(2s+1)\delta_0(z)-2\qquad(z\in G).
\]
Put \(P'_{xy}=p'(y-x),\ Q'_{xy}=q'(y-x)\) for \(x,y\in G\), and set
\[
 B_1=\begin{pmatrix}P'&Q'\\-{Q'}^*&{P'}^*\end{pmatrix},
 \quad K=I_2\otimes\one_s,\quad
 Y_1=\begin{pmatrix}\alpha&\beta\\-\bar\beta&\bar\alpha\end{pmatrix},
 \qquad \alpha=\sum_G p',\quad\beta=\sum_G q'.
\]
The matrices \(P',Q'\) and their adjoints commute, since they
are linear combinations of the translation matrices of \(G\).
Thus \(B_1 B_1^*=B_1^* B_1=(2s+1)I_{2s}-2KK^\top\), and
\(B_1K=KY_1\) by the row sums. Summing the autocorrelation
identity gives \(|\alpha|^2+|\beta|^2=1\). As \(\alpha,\beta\)
are Gaussian integers, one is zero and the other a fourth root
of unity. Hence \(Y_1\) is unitary with one nonzero entry per row
and column. Put
\[
 D_1=\begin{pmatrix}0&1\\1&0\end{pmatrix},\qquad
 \mathcal E=\begin{pmatrix}D_1&-D_1F_2K^\top\\ KY_1F_2&B_1\end{pmatrix}.
\]
All off-diagonal entries of \(\mathcal E\) are fourth roots of unity.
The lower left block of \(\mathcal E\mathcal E^*\) is
\((KY_1-B_1K)F_2D_1^\top=0\). The diagonal blocks are
\((1+2s)I_2\) and \(2KK^\top+B_1B_1^*=(2s+1)I_{2s}\).
Thus \(\mathcal E\) is a quaternary conference matrix of order \(2s+2\).

For an odd prime power \(s\), let \(G\) be the additive group
of \(\F_s\) and \(\chi\) its quadratic character, extended by zero.
Take \(p'=\chi,\ q'=\delta_0+\epsilon\chi\), where
\(\epsilon=1\) for \(\chi(-1)=-1\) and \(\epsilon=i\) otherwise.
For \(z\ne0\) the substitution \(y=(x+z)/x\) for \(x\ne0\)
gives \(N_\chi(z)=\sum_{y\ne1}\chi(y)=-1\). The two mixed terms
in \(N_{q'}(z)\) sum to
\((\epsilon+\bar\epsilon\chi(-1))\chi(z)=0\). The required
identity follows, since \(N_\chi(0)=s-1\) and \(N_{q'}(0)=s\).

\paragraph{The four orders.}
In each case we take a real conference matrix \(N\) of order
\(2s+2\) and use the conference array \(\mathcal C=N\otimes I_2\).
The four values of \(2ks+1\) in the table are prime, as one
can verify by trial division by the primes up to \(53\).
\[
\begin{array}{rr|rrl|r|r}
 k&s&2ks+1&2s+2&\text{Source of }N&\text{Rectangle}&4m\\ \hline
 8&78 &1249&158&\text{Lemma~\ref{seedborder}}&2\times2514&5028\\
 4&179&1433&360&\text{Paley}&2\times2874&5748\\
 8&177&2833&356&\text{Russo--Vincent}&2\times5682&11364\\
 4&371&2969&744&\text{Paley}&2\times5946&11892
\end{array}
\]
For \(s=78\) we use the same conference matrix \(N\) as in the
constructions of orders \(21496\) and \(18968\). Indeed, the field of order \(157\)
gives the pair \eqref{seedfunctions} of order \(78\). In the proof
of Lemma~\ref{seedborder} we obtained
\(N=\left(\begin{smallmatrix}X&Y\\Y&-X\end{smallmatrix}\right)\)
of order \(158\). Its blocks \(X,Y\) give the reflection construction
with \(d=8\) and the blocks of order \(79\) for the design of length
\(15\) in Section~\ref{ordsection}, while \(N\otimes I_2\)
determines the entries outside the \(156\) zero squares of side
\(8\) in \(W\) for order \(5028\).
Paley's construction also applies for \(s=78,179,371\), since
\(2s+1=157,359,743\), respectively, are primes.

For \(s=177\) we have \(2s+1=355=5\cdot71\). In this case
we use the skew Hadamard matrix \(S\) of order \(356\)
constructed by Russo and Vincent (see \cite[Table~7]{Census}). Since \(S+S^\top=2I_{356}\),
the matrix \(N=S-I_{356}\) has zero diagonal and entries \(\pm1\) elsewhere, and
\[
 NN^\top=SS^\top-(S+S^\top)+I_{356}=355I_{356}.
\]
This supplies the conference array of order \(356\) in the third
row of the table.

\paragraph{One sequence input for both constructions.}
A binary Golay pair supplies the reflected rectangle in
Section~\ref{ordsection}. For the translation construction we
can use the same pair to fill the complement of the prescribed
squares.

\begin{corollary}\label{golayweight}
Let four sequences in \(\{0,\pm1\}^{s+1}\) have exactly two
zeros in total, and suppose their periodic autocorrelations sum
to \((4s+2)\delta_0\). For each \(k\in\{2,4,8\}\) for which
\(2ks+1\) is a prime power, there is a real Hadamard matrix of
order \(4(2ks+k+1)\) with the rectangle in \eqref{selection}
and the four prescribed border agreements. In particular one
may take \(s=g\) or \(s=g+2\) for any binary Golay length \(g\).
\end{corollary}
\begin{proof}
Let \(M_1,\dots,M_4\) be the circulants of order \(s+1\) with these
first rows. Put them in place of \(M_\alpha,M_\beta,M_\gamma,M_\delta\)
in \eqref{gs1}, with \(w=1\) and \(\ell=s+1\) in the notation of
Section~\ref{ordsection}. The result has entries \(0,\pm1\) and row
Gram matrix \((4s+2)I\), so it is a \(W(4s+4,4s+2)\). Apply
Lemma~\ref{twozeros} and Theorem~\ref{large}(b).

For the last assertion let \(c,c'\) be the Golay pair. In the
construction of Gysin and Seberry \cite[Theorem~7]{Gysin},
the four sequences are the concatenations
\[
 (c,u),\quad(c,-u),\quad(c',v),\quad(c',-v),\qquad
 (u,v)=\begin{cases}
 ((1),(0))&s=g,\\
 ((1,1,-1),(1,0,1))&s=g+2 .
 \end{cases}
\]
In aperiodic autocorrelation the terms crossing the join cancel
in pairs. The two tails have zero summed autocorrelation at
each positive shift. Adding the correlations at shifts \(j\)
and \(s+1-j\) gives the periodic assertion.
\end{proof}

More generally, any base sequences \(BS(s+1,s)\) suffice. These
are four binary sequences of lengths \(s+1,s+1,s,s\) whose
aperiodic autocorrelations sum to zero at every positive shift.
Appending one zero to each short sequence gives the hypothesis
of Corollary~\ref{golayweight}.

Here are examples. Entries in the same row use the same weighing
matrix. The last two columns list corresponding values in order.
\[
\begin{array}{r r l l l}
g&s& k&2ks+1&4(2ks+k+1)\\ \hline
10&10&2,4&41,81&172,340\\
16&16&8&257&1060\\
40&42&2,4,8&169,337,673&684,1364,2724\\
160&160&2&641&2572\\
260&262&2&1049&4204\\
320&322&2,8&1289,5153&5164,20644\\
520&520&2&2081&8332
\end{array}
\]
The field sizes are prime except \(81=3^4\) and \(169=13^2\).
The lengths \(16,40,160,320\) follow by doubling, starting from
length \(8\) or \(10\). Multiplication of Golay pairs gives lengths
\(260=10\cdot26\) and \(520=20\cdot26\) \cite{Survey,SY}.

Kumar obtained orders \(2572\) and \(4204\) by applying the complex
Kiyasu--Yamada construction. Kline obtained orders \(5164\) and
\(8332\) using weighing matrices (see \cite[Table~6]{Survey}).
The length-\(320\) pair gives a single \(W(1292,1290)\) for
both \(5164\) and \(20644\), by taking \(k=2,8\), respectively.

\paragraph{The same input for both constructions.}
The same matrices and the same Golay pair can serve in both
constructions. For example, the pair \(P,Q\) of order \(56\) over the
field of order \(113\) and the Golay pair of length \(26\) displayed in
Section~\ref{ordsection} give, by Theorem~\ref{orbitversion} and
Corollary~\ref{golayweight} with \(k=2\) and \(s=28\), a family of
order \(460\) with a \(2\times230\) rectangle. By
Theorem~\ref{large}(a) with \(d=26\) and \(p=113\), where \(q=6043\) is
prime, they give a family of order \(48344\) with a \(4\times12086\)
rectangle.

\paragraph{An example beyond prime powers.}
Theorem~\ref{orbitversion} does not require \(2r+1\) to be a prime
power. The matrices \(X,Y\) of order \(23\) in Section~\ref{ordsection}
satisfy Lemma~\ref{seedborder}(ii). Hence there is a
pair \(P,Q\) as in \eqref{seed} for \(r=22\), although \(2r+1=45\)
is not a prime power. Taking \(k=2,\ s=11\) and the Paley conference
matrix of order \(24\) gives a family of order \(188\) with a
\(2\times94\) rectangle.

\section{A three-entry test for block substitutions}\label{sec:input}

Three-entry families can also be used as test matrices. In this
section we show that the family \(T(t)\) in \eqref{probe} detects
exactly those block substitutions which preserve the Hadamard property
in every order. We then apply this criterion together with Kumar's theorem to prove
Corollary~\ref{neworders} on real symmetric Hadamard matrices.

For a positive integer \(h\) and \(P,Q\in M_h(\C)\) put, as in the
introduction,
\begin{equation}\label{input}
 K(P,Q)=\begin{pmatrix}P&Q\\ Q&P\end{pmatrix}.
\end{equation}
Recall that for a prime power \(q\equiv1\pmod4\), Kumar's theorem
\cite[Theorem~18]{Census} gives a real symmetric Hadamard matrix of
order \(4q\) whenever there exists a real Hadamard matrix of the form
\eqref{input} with \(2h=q-1\).

Suppose that the entries of \(P,Q\) have modulus one. Put
\(X=(P+Q)/2\) and \(Y=(P-Q)/2\). Adding and subtracting the two
block equations in \(K(P,Q)K(P,Q)^*=2hI_{2h}\) gives
\begin{equation}\label{split}
 K(P,Q)\text{ is Hadamard}\quad\Longleftrightarrow\quad
 XX^*=YY^*=\tfrac h2 I_h.
\end{equation}
For the substitutions below we require \(Q_{ij}=\pm P_{ij}\)
at every position. This holds for every real Hadamard matrix
of the form \eqref{input} and for the family \(T(t)\) in
\eqref{probe}. In this case exactly one of \(X_{ij},Y_{ij}\)
is nonzero and has modulus one. Each row of \(X\) and of \(Y\)
therefore has \(h/2\) nonzero entries whenever \eqref{split} holds.
In particular \(h\) is even.

In the real case \eqref{split} identifies Hadamard matrices of
the form \eqref{input} with pairs of weighing matrices of order
\(h\) and weight \(h/2\) with complementary supports (see \cite[p.~5]{Census}).
The inverse correspondence is \((X,Y)\mapsto K(X+Y,X-Y)\).

\paragraph{Block substitutions.}
Fix an integer \(k\ge1\) and four \(k\times k\) sign matrices
\(M_1,M_2,M_3,M_4\).
For \(K(P,Q)\) as above with \(Q_{ij}=\pm P_{ij}\), define
\(P',Q'\in M_{hk}(\C)\) by replacing each pair \((P_{ij},Q_{ij})\)
by a pair of \(k\times k\) blocks according to the rule
\begin{equation}\label{rule}
 (a,a)\longmapsto(aM_1,aM_3),\qquad
 (a,-a)\longmapsto(aM_2,-aM_4),\qquad a=P_{ij}.
\end{equation}
Write \(\Phi(K(P,Q))=K(P',Q')\) and call \(k\) the \emph{multiplier}
of \(\Phi\). Define \(A,B,C,D\in M_k(\R)\) by
\[
 A=\tfrac12(M_1+M_3),\quad B=\tfrac12(M_2-M_4),\quad
 C=\tfrac12(M_1-M_3),\quad D=\tfrac12(M_2+M_4).
\]
Then \eqref{rule} gives
\[
 X'=\tfrac12(P'+Q')=X\otimes A+Y\otimes B,\qquad
 Y'=\tfrac12(P'-Q')=X\otimes C+Y\otimes D.
\]
Each entry of \(P'\) and of \(Q'\) is \(\pm P_{ij}\) for the
corresponding block \((i,j)\). Thus \(Q'\) agrees with \(\pm P'\) at
every position, and \(\Phi\) can be applied again to \(K(P',Q')\).

For fixed \(M_1,\ldots,M_4\), we call \(\Phi\) \emph{universal}
if \(\Phi(K)\) is Hadamard for every real Hadamard matrix \(K\)
of the form \eqref{input}, in every order \(2h\).

For real inputs, the sufficiency of \eqref{identities} below follows
from Craigen's multiplication theorem \cite[Theorem~10]{Craigen},
applied to \((M_1,M_3,M_2,-M_4)\) with the tensor factors interchanged.
Consequently the existence assertion in Corollary~\ref{neworders} also
follows from Craigen's theorem together with Kumar's theorem.
We prove the converse and show that it suffices to test the substitution
on a single three-entry complex Hadamard matrix.

\begin{samepage}
\begin{theorem}\label{test}
Fix \(t\in\T\setminus\{1,-1\}\). A substitution \(\Phi\) of the
form \eqref{rule} is universal if and only if \(\Phi(T(t))\) is
a complex Hadamard matrix. This holds if and only if both
\(\Phi(T(1))\) and \(\Phi(T(-1))\) are real Hadamard matrices.
In terms of the blocks, \(\Phi\) is universal if and only if
\begin{equation}\label{identities}
 AA^\top+BB^\top=CC^\top+DD^\top=kI_k,\qquad
 AB^\top=CD^\top=0.
\end{equation}
If \(\Phi\) is universal and \(k\) is odd, then \(k\) is a square.
\end{theorem}
\end{samepage}
\begin{proof}
For a Hadamard matrix \(K(P,Q)\) with \(Q_{ij}=\pm P_{ij}\),
put \(R=XY^*\). For \((E,F)=(A,B)\) or \((C,D)\) set
\(Z=X\otimes E+Y\otimes F\) and \(L=EF^\top\). Then
\[
 ZZ^*=\tfrac h2 I_h\otimes(EE^\top+FF^\top)
          +R\otimes L+R^*\otimes L^\top .
\]
By \eqref{split} it suffices that \(ZZ^*=(hk/2)I_{hk}\) for
both choices of \((E,F)\). Thus \eqref{identities} implies
universality and also gives the Hadamard property for
\(\Phi(T(t))\) for every \(t\in\T\).

Conversely, for \(T(t)\) we have
\[
 X=\begin{pmatrix}t&0\\0&1\end{pmatrix},\qquad
 Y=\begin{pmatrix}0&1\\1&0\end{pmatrix},\qquad
 R=\begin{pmatrix}0&t\\1&0\end{pmatrix}.
\]
Comparing the diagonal and upper right blocks of \(ZZ^*\) with
those of \(kI_{2k}\) gives
\[
 EE^\top+FF^\top=kI_k,\qquad tL+L^\top=0 .
\]
For nonreal \(t\) the second equation forces \(L=0\), since \(L\)
is real. The two choices \(t=1,-1\) together also force \(L=0\).
Thus either test implies \eqref{identities}. Since \(T(1)\) and
\(T(-1)\) are real Hadamard matrices, every universal substitution
passes the second test.

Finally, \eqref{identities} implies
\((A+B)(A+B)^\top=kI_k\). The matrix \(A+B\) has integral
entries, so \(k^k=\det(A+B)^2\) is a square. For odd \(k\) we have
\(k^k=k\,(k^{(k-1)/2})^2\), hence \(k\) is a square.
\end{proof}

\paragraph{The ten cases for Kumar's construction.}
For \(q\equiv5\pmod8\), a necessary condition for a real Hadamard
matrix of order \(q-1\) to have the form \eqref{input} is that
\(s=(q-1)/4\) be a sum of two squares \cite[p.~5]{Census}.
Of the \(54\) open cases in \cite[Problem~3 and Table~6]{Census},
exactly ten satisfy this condition, as one sees by factoring \(s\).
They are listed below. Bold marks the cases with \(9\mid s\).
\[
\begin{array}{c|rrrrrrrrrr}
q&773&821&1109&1493&1621&1733&1973&2197&2309&2341\\ \hline
s&193&5\cdot41&277&373&\mathbf{3^4\cdot5}&433&
 17\cdot29&\mathbf{3^2\cdot61}&577&\mathbf{3^2\cdot5\cdot13}
\end{array}
\]
Suppose a universal substitution of multiplier \(k>1\) produces
such a matrix from a smaller real Hadamard matrix of the form
\eqref{input}. The smaller order is divisible by four, say \(4m\),
so \(mk=s\). Since \(s\) is odd, Theorem~\ref{test} implies that
\(k\) is a square. The only values of \(q\) for which \(s\) has a
square divisor greater than one are \(1621,2197,2341\), and in
each case \(9\mid s\). This restriction applies only to universal
substitutions of the form \eqref{rule}.

\paragraph{A universal substitution of multiplier nine.}
Let \(\ell_1,\ldots,\ell_4\) be the four one-dimensional subspaces of
\(\F_3^2\). Index rows and columns by \(x,y\in\F_3^2\) and define
\[
 (L_j)_{xy}=\begin{cases}
 1&\text{if }x-y\in\ell_j,\\
 0&\text{otherwise},
 \end{cases}
 \qquad M_j=J_9-2L_j\quad(1\le j\le4).
\]
Identifying the additive group of \(\F_9\) with \(\F_3^2\), we obtain,
up to signs and ordering, the four incidence matrices with entries
\(\pm1\) in \cite[Remark~3.1]{XZZS}. The half-sum and half-difference formulas
are those of Xia \cite[pp.~108--109]{Xia}. We verify
\eqref{identities} directly.

The matrices \(L_j\) are symmetric. Two cosets of the same line are
equal or disjoint, and cosets of distinct lines meet in one point.
Each nonzero vector belongs to exactly one line. Hence
\[
 L_j^2=3L_j,\qquad L_j L_i=J_9\quad(i\ne j),\qquad
 \sum_{j=1}^4 L_j=3I_9+J_9.
\]
Since \(L_jJ_9=3J_9\), we obtain
\[
 M_jM_i^\top=J_9\quad(i\ne j),\qquad
 M_jM_j^\top=12L_j-3J_9,\qquad
 \sum_{j=1}^4 M_jM_j^\top=36I_9.
\]
In \(4AB^\top\) and \(4CD^\top\) the four cross products occur with
two signs of each kind, so both expressions vanish. In each of
\(4(AA^\top+BB^\top)\) and \(4(CC^\top+DD^\top)\) the cross products
again cancel, leaving \(36I_9\). Thus \eqref{identities} holds.

\begin{proof}[Proof of Corollary~\ref{neworders}]
Let \(a,b\) be a periodic Golay pair of even length \(d\), and let
\(U=(a_{j-i})_{i,j\in\Z_d}\), \(W=(b_{j-i})_{i,j\in\Z_d}\).
The matrices \(U,W\) commute and satisfy
\(UU^\top+WW^\top=2dI_d\). Since their transposes are also
circulant, the matrix
\[
 H=\begin{pmatrix}U&W\\-W^\top&U^\top\end{pmatrix}
\]
is real Hadamard. Simultaneously translating the row and column
indices in both copies of \(\Z_d\) by \(d/2\) preserves \(H\).
This translation is a fixed-point-free involution. For the rows and for the columns,
list one representative of each orbit, followed by the translates
of the representatives in the same order. In this ordering \(H\)
has the form \eqref{input}, with \(h=d\) (see \cite[p.~5]{Census}).
Iterating the preceding substitution \(r\) times gives a real Hadamard
matrix of the same form and order \(2d\cdot9^r=q-1\).
Since \(d\) is even, \(q\equiv1\pmod4\). Kumar's theorem applies
whenever \(q\) is a prime power.

For \(d=10\) take the two halves of the first sequence in the
length-\(20\) example of Section~\ref{ordsection}. As shown there,
they form a binary Golay pair. Adding \eqref{gc} at shifts \(h\)
and \(10-h\) gives the periodic equation at shift \(h\) for
\(1\le h<10\). The following choices yield the three stated
orders. The intermediate orders are those of the matrices
\eqref{input}.
\[
\renewcommand{\arraystretch}{1.15}
\begin{array}{r@{\qquad}l@{\qquad}r@{\qquad}r@{\qquad}l}
 d &\text{Intermediate orders}& q&4q&\text{Source of the pair}\\ \hline
 10 &20\longrightarrow180\longrightarrow1620 &1621&6484&
   \text{Section~\ref{ordsection}}\\
 122&244\longrightarrow2196 &2197&8788&
   \text{Djokovi\'c and Kotsireas \cite[Section~3.3]{DK}}\\
 130&260\longrightarrow2340 &2341&9364&
   \text{Wu and Peng \cite[Theorem~5.1]{WP}}
\end{array}
\]
Here \(1621\) and \(2341\) are prime and \(2197=13^3\).
\end{proof}

\paragraph{Relation to earlier constructions.}
For \(q=1621\) and \(q=2197\), Xia and Liu \cite{XL} give the
corresponding parameters for supplementary difference sets in
groups of orders \(810\) and \(1098\), respectively.
For \(q=1621\) one can also use the disjoint weighing matrices of
order \(810\) and weight \(405=5\cdot9^2\) given by Zhang
\cite[pp.~76--77]{Zhang}, who credits Craigen \cite{Craigen}.
Without the symmetry requirement, all three orders follow from
Miyamoto's construction \cite{Miyamoto}. For the gap in the symmetry
assertion of \cite[Theorem~5]{Miyamoto}, see the discussion preceding
Theorem~18 in \cite{Census}.

\section*{Acknowledgments}
We thank Ronan Egan, Ilias Kotsireas and P\'adraig \'O Cath\'ain,
who maintain the Hadamard Matrix Explorer database, for helpful
correspondence. We are especially grateful to P\'adraig \'O Cath\'ain
for checking our constructions against their tables of open orders
below \(40\,000\) and for pointing out twelve further orders. We also
thank Ferenc Sz\"oll\H{o}si for useful
conversations over the years on topics related to this paper.

\section*{Use of AI tools}
This paper grew out of two insights of the authors:
\begin{enumerate}
\item[(1)] a real Hadamard matrix of order \(n\ge3\) exists if and only
if there exists a one-parameter family of complex Hadamard matrices of
order \(n\) with entries \(1,-1,t\); the real matrix is recovered by
setting \(t=1\);
\item[(2)] in such a family the positions occupied by \(t\) form
rectangles of area \(n\), so constructing the family amounts to
constructing a real Hadamard matrix that contains prescribed
rectangles.
\end{enumerate}
Through extensive
discussions with OpenAI's ChatGPT, the authors developed and refined
the method of prescribing these rectangles and used it to construct
new real Hadamard matrices in several orders. ChatGPT also assisted
in checking the numerical examples. Anthropic's Claude was used to improve the
exposition of this paper. The authors
assume full responsibility for the mathematical content of this paper.


\begin{thebibliography}{99}\small
\setlength{\itemsep}{3.5pt plus .5pt minus .5pt}\setlength{\parsep}{0pt}\setlength{\parskip}{0pt}
\bibitem{Banica} T. Banica, First order deformations of the Fourier
matrix, \emph{J. Math. Phys.} \textbf{55} (2014), no.~1, 012201.
\href{https://arxiv.org/abs/1302.4153}{arXiv:1302.4153}.
\bibitem{BB} N. Barros e S\'a and I. Bengtsson, Families of complex
Hadamard matrices, \emph{Linear Algebra Appl.} \textbf{438} (2013),
no.~7, 2929--2957.
\bibitem{BaumertHall} L. D. Baumert and M. Hall, Jr., A new construction
for Hadamard matrices, \emph{Bull. Amer. Math. Soc.} \textbf{71} (1965),
169--170.

\bibitem{BGH} L. Baumert, S.~W. Golomb and M. Hall, Jr., Discovery of an
Hadamard matrix of order \(92\), \emph{Bull. Amer. Math. Soc.}
\textbf{68} (1962), 237--238.
\bibitem{BN} K. Beauchamp and R. Nicoar\u{a}, Orthogonal maximal abelian
\(\ast\)-subalgebras of the \(6\times6\) matrices,
\emph{Linear Algebra Appl.} \textbf{428} (2008), 1833--1853.
\bibitem{BiN} D. Bisch and R. Nicoar\u{a}, Subfactor symmetries of real
Hadamard matrices.
\href{https://arxiv.org/abs/2611.25616}{arXiv:2611.25616} (2026).
\bibitem{CWT} M. C\'ardenes Wuttig and J. Tindall, A complete
classification of complex Hadamard matrices of order six.
\href{https://arxiv.org/abs/2608.18053}{arXiv:2608.18053} (2026).
\bibitem{CP} M. Cati and D. V. Pasechnik, A database of constructions
of Hadamard matrices. \href{https://arxiv.org/abs/2411.18897v2}{arXiv:2411.18897v2} (2025).
\bibitem{Chan} A. Chan, Complex Hadamard matrices and strongly regular
graphs, \emph{Discrete Math.} \textbf{349} (2026), no.~11, 115297.
\href{https://arxiv.org/abs/1102.5601}{arXiv:1102.5601}.
\bibitem{CG} A. Chan and C. Godsil, Type-II matrices and combinatorial
structures, \emph{Combinatorica} \textbf{30} (2010), 1--24.
\bibitem{CW1972} J.~Cooper and J.~Wallis, A construction for Hadamard arrays,
\emph{Bull. Austral. Math. Soc.} \textbf{7} (1972), 269--277.
\bibitem{Craigen} R. Craigen, Constructing Hadamard matrices with
orthogonal pairs, \emph{Ars Combin.} \textbf{33} (1992), 57--64.
\bibitem{CraigenRG} R. Craigen, The \(2\times2\) block conjecture for
Hadamard matrices, ResearchGate discussion, 11 November 2012.\newline
\url{https://www.researchgate.net/post/The-2x2-block-conjecture-for-Hadamard-matrices}

\bibitem{Craigen95} R. Craigen, Signed groups, sequences, and the
asymptotic existence of Hadamard matrices,
\emph{J. Combin. Theory Ser. A} \textbf{71} (1995), 241--254.
\bibitem{CraigenWeight} R.~Craigen, The structure of weighing matrices
having large weights, \emph{Des. Codes Cryptogr.} \textbf{5}
(1995), 199--216.
\bibitem{CES} D. Crnkovi\'c, R. Egan and A. \v{S}vob, A universal theory
of switching for combinatorial objects, and applications to complex
Hadamard matrices, \emph{J. Algebraic Combin.} \textbf{63} (2026), article 64.
\bibitem{DGS} P. Delsarte, J.~M. Goethals and J.~J. Seidel,
Orthogonal matrices with zero diagonal. II,
\emph{Canad. J. Math.} \textbf{23} (1971), 816--832.
\bibitem{Dita} P. Di\c{t}\u{a}, Some results on the parametrization of
complex Hadamard matrices, \emph{J. Phys. A} \textbf{37} (2004),
no.~20, 5355--5374.
\bibitem{Dj} D. \v{Z}. Djokovi\'c, Some new symmetric Hadamard
matrices, \emph{Inform. Control Syst.} (2022), no.~2, 2--10.
\bibitem{DK} D. \v{Z}. Djokovi\'c and I.~S. Kotsireas,
Some new periodic Golay pairs, \emph{Numer. Algorithms} \textbf{69}
(2015), 523--530. Numbering follows
\href{https://arxiv.org/abs/1310.5773v2}{arXiv:1310.5773v2}.
\bibitem{Census} D. \v{Z}. Djokovi\'c, I.~S. Kotsireas, K. Kumar,
P. \'O Cath\'ain and J. Seberry, Skew and symmetric Hadamard matrices.
\href{https://arxiv.org/abs/2612.12658v1}{arXiv:2612.12658v1}
(9 December 2026).
\bibitem{Survey} R. Egan, I.~S. Kotsireas, S. London and P. \'O Cath\'ain,
Recent progress in the construction of Hadamard matrices.
\href{https://arxiv.org/abs/2610.27175v3}{arXiv:2610.27175v3} (2026).
\bibitem{GSzero} J.~M. Goethals and J.~J. Seidel, Orthogonal matrices
with zero diagonal, \emph{Canad. J. Math.} \textbf{19} (1967), 1001--1010.
\bibitem{GoethalsSeidel} J.~M. Goethals and J.~J. Seidel,
A skew Hadamard matrix of order \(36\), \emph{J. Austral. Math. Soc.}
\textbf{11} (1970), 343--344.
\bibitem{Golay} M.~J.~E. Golay, Complementary series,
\emph{IRE Transactions on Information Theory} \textbf{7} (1961), 82--87.
\bibitem{Goy} D. Goyeneche, A new method to construct families of
complex Hadamard matrices in even dimensions, \emph{J. Math. Phys.}
\textbf{54} (2013), 032201.
\bibitem{GT} D. Goyeneche and O. Turek, Equiangular tight frames and
unistochastic matrices, \emph{J. Phys. A: Math. Theor.} \textbf{50}
(2017), no.~24, 245304.
\bibitem{Gysin} M. Gysin and J. Seberry, On the weighing matrices of order
\(4n\) and weight \(4n-2\) and \(2n-1\), \emph{Australas. J. Combin.}
\textbf{12} (1995), 157--174.
\bibitem{Haagerup} U. Haagerup, Orthogonal maximal abelian
\(\ast\)-subalgebras of the \(n\times n\) matrices and cyclic
\(n\)-roots, in \emph{Operator Algebras and Quantum Field Theory}
(Rome, 1996), International Press, Cambridge, MA, 1997, 296--322.
\bibitem{Hadamard} J. Hadamard, R\'esolution d'une question relative aux
d\'eterminants, \emph{Bull. Sci. Math.} (2) \textbf{17} (1893), 240--246.
\bibitem{HaN} S. Hall and R. Nicoar\u{a}, An isolated complex Hadamard
matrix with nonzero defect.
\href{https://arxiv.org/abs/2611.20136}{arXiv:2611.20136} (2026).
\bibitem{HN} S. Hopkins and R. Nicoar\u{a}, On the structure of the moduli
space of commuting squares around the Fourier spin model,
\emph{J. Operator Theory} \textbf{95} (2026), no.~2, 537--566.
\bibitem{HN2} S. Hopkins and R. Nicoar\u{a}, Obstructions to Hadamard
deformations of Fourier matrices.
\href{https://arxiv.org/abs/2611.21871}{arXiv:2611.21871} (2026).
\bibitem{HLC} Y. Huang, M. Liang and L. Chen, Order-six CHMs containing
exactly three distinct elements, \emph{Quantum Inf. Comput.} \textbf{26}
(2026), no.~1, 1--19.
\bibitem{JP} J. Jedwab and T. Pender, Two constructions of quaternary
Legendre pairs of even length, \emph{Combin. Theory} \textbf{5} (2025),
no.~2, Paper~15.
\bibitem{Jones} V.~F.~R. Jones, Index for subfactors,
\emph{Invent. Math.} \textbf{72} (1983), 1--25.
\bibitem{JS} V.~F.~R. Jones and V.~S. Sunder, \emph{Introduction to
subfactors}, London Math. Soc. Lecture Note Ser. 234, Cambridge
University Press, 1997.
\bibitem{Karlsson6} B.~R. Karlsson, \(H_2\)-reducible complex
Hadamard matrices of order 6, \emph{Linear Algebra Appl.}
\textbf{434} (2011), 239--246.
\bibitem{KT428} H. Kharaghani and B. Tayfeh-Rezaie, A Hadamard matrix
of order \(428\), \emph{J. Combin. Des.} \textbf{13} (2005), 435--440.
\bibitem{Kline1} J. Kline, A Hadamard matrix of order \(4792\), Zenodo
(2026). \url{https://doi.org/10.5281/zenodo.24597897}

\bibitem{Kline2} J. Kline, Hadamard matrices of orders \(20344\),
\(21496\) and \(23512\) from paired Cooper--Wallis designs, Zenodo
(2026). \url{https://doi.org/10.5281/zenodo.25030329}

\bibitem{Kline3} J. Kline, An infinite family of paired Hadamard
matrices from Williamson-type matrices, Zenodo (2026).
\url{https://doi.org/10.5281/zenodo.24615122}

\bibitem{Kolpakov} A. Kolpakov, Butson towers and high-rank Hadamard
matrices, Hexagon 2611.01070 (2026).
\url{https://hexagonmath.org/2611.01070}

\bibitem{Kumar} K. Kumar, New Hadamard matrices, GitHub repository
(2026), files \texttt{FRONTIER.md} and \texttt{NOTES.md}, commit
\texttt{d885022}. \url{https://github.com/vatskishan03/Hadamard}

\bibitem{Lavi} Y. Lavi, A Hadamard matrix of order \(6876\), Zenodo
(2026). \url{https://doi.org/10.5281/zenodo.24990858}

\bibitem{LCLQ} M. Liang, L. Chen, F. Long and X. Qiu,
Some special complex Hadamard matrices of order six.
\href{https://arxiv.org/abs/2110.12206}{arXiv:2110.12206} (2021).
\bibitem{Maks} M. Maksimovi\'c, On some regular two-graphs up to 50 vertices,
\emph{Symmetry} \textbf{15} (2023), no.~2, 408.
\bibitem{Miyamoto} M. Miyamoto, A construction of Hadamard matrices,
\emph{J. Combin. Theory Ser. A} \textbf{57} (1991), 86--108.
\bibitem{Ni06} R. Nicoar\u{a}, A finiteness result for commuting squares
of matrix algebras, \emph{J. Operator Theory} \textbf{55} (2006), no.~2,
295--310.
\bibitem{Ni10} R. Nicoar\u{a}, Subfactors and Hadamard matrices,
\emph{J. Operator Theory} \textbf{64} (2010), no.~2, 453--468.
\bibitem{NW} R. Nicoar\u{a} and J. White, Analytic deformations of group
commuting squares and complex Hadamard matrices,
\emph{J. Funct. Anal.} \textbf{272} (2017), no.~8, 3486--3505.
\bibitem{NW2} R. Nicoar\u{a} and J. White, Second order deformations of
group commuting squares and Hadamard matrices,
\emph{Proc. Amer. Math. Soc.} \textbf{148} (2020), no.~9, 3967--3974.

\bibitem{NWo} R. Nicoar\u{a} and C. Worley, A finiteness result for
circulant core complex Hadamard matrices,
\emph{Linear Algebra Appl.} \textbf{571} (2019), 143--153.

\bibitem{OW} P. \'O Cath\'ain and I.~M. Wanless, Trades in complex
Hadamard matrices, in \emph{Algebraic Design Theory and Hadamard
Matrices}, Springer, 2015, 213--221.
Numbering follows
\href{https://arxiv.org/abs/1502.02353}{arXiv:1502.02353}.
\bibitem{Orrick} W. P. Orrick, Switching operations for Hadamard
matrices, \emph{SIAM J. Discrete Math.} \textbf{22} (2008), 31--50.
\href{https://arxiv.org/abs/math/0507515}{arXiv:math/0507515}.
\bibitem{Paley} R. E. A. C. Paley, On orthogonal matrices,
\emph{Journal of Mathematics and Physics} \textbf{12} (1933), 311--320.
\bibitem{Popa} S. Popa, Orthogonal pairs of \(\ast\)-subalgebras in finite
von Neumann algebras, \emph{J. Operator Theory} \textbf{9} (1983),
253--268.
\bibitem{Sawade} K. Sawade, A Hadamard matrix of order \(268\),
\emph{Graphs Combin.} \textbf{1} (1985), 185--187.

\bibitem{SB} J. Seberry and N.~A. Balonin, The propus construction
for symmetric Hadamard matrices.
\href{https://arxiv.org/abs/1512.01732}{arXiv:1512.01732} (2015).
\bibitem{SB2} J. Seberry and N.~A. Balonin, Two infinite families of
symmetric Hadamard matrices, \emph{Australas. J. Combin.} \textbf{69}
(2017), no.~3, 349--357.
\bibitem{SY} J. Seberry and M. Yamada, Hadamard matrices, sequences,
and block designs, in \emph{Contemporary Design Theory},
J. H. Dinitz and D. R. Stinson (eds.), Wiley, 1992, 431--560.
\bibitem{Sylvester} J. J. Sylvester, Thoughts on inverse orthogonal matrices,
simultaneous sign-successions, and tessellated pavements in two or more
colours, with applications to Newton's rule, ornamental tile-work, and the
theory of numbers, \emph{Philos. Mag.} (4) \textbf{34} (1867), 461--475.
\bibitem{SzParam} F. Sz\"oll\H{o}si, Parametrizing complex Hadamard
matrices, \emph{European J. Combin.} \textbf{29} (2008), no.~5,
1219--1234.
\href{https://arxiv.org/abs/math/0610297}{arXiv:math/0610297}.
\bibitem{Sz} F. Sz\"oll\H{o}si, Construction, classification and
parametrization of complex Hadamard matrices, Ph.D. thesis,
Central European University, Budapest, 2011.
\href{https://arxiv.org/abs/1110.5590}{arXiv:1110.5590}.

\bibitem{Sz6} F. Sz\"oll\H{o}si, Complex Hadamard matrices of order 6:
a four-parameter family, \emph{J. Lond. Math. Soc.} (2) \textbf{85}
(2012), 616--632.
\href{https://arxiv.org/abs/1008.0632}{arXiv:1008.0632}.
\bibitem{Sz94} F. Sz\"oll\H{o}si, A complex Hadamard matrix of order \(94\).
\href{https://arxiv.org/abs/2603.09572}{arXiv:2603.09572} (2026).
\bibitem{TZ} W. Tadej and K. \.Zyczkowski, A concise guide to complex
Hadamard matrices, \emph{Open Syst. Inf. Dyn.} \textbf{13} (2006),
133--177.
\bibitem{TZdefect} W. Tadej and K. \.Zyczkowski, Defect of a unitary
matrix, \emph{Linear Algebra Appl.} \textbf{429} (2008), 447--481.
\href{https://arxiv.org/abs/math/0702510}{arXiv:math/0702510}.
\bibitem{Turyn1972} R.~J.~Turyn, An infinite class of Williamson matrices,
\emph{J. Combin. Theory Ser. A} \textbf{12} (1972), 319--321.
\bibitem{Turyn74} R.~J. Turyn, Hadamard matrices, Baumert--Hall units,
four-symbol sequences, pulse compression, and surface wave encodings,
\emph{J. Combin. Theory Ser. A} \textbf{16} (1974), 313--333.
\bibitem{Wallis} J. Seberry Wallis, On the existence of Hadamard matrices,
\emph{J. Combin. Theory Ser. A} \textbf{21} (1976), 188--195.
\bibitem{Werner} R.~F. Werner, All teleportation and dense coding
schemes, \emph{J. Phys. A} \textbf{34} (2001), 7081--7094.
\bibitem{Whiteman} A. L. Whiteman, An infinite family of Hadamard
matrices of Williamson type, \emph{J. Combin. Theory Ser. A}
\textbf{14} (1973), 334--340.
\bibitem{Williamson} J. Williamson, Hadamard's determinant theorem and
the sum of four squares, \emph{Duke Math. J.} \textbf{11} (1944), 65--81.
\bibitem{WP} P. Wu and Q. Peng, Half-compressions of periodic Golay
pairs and joint realization at two frequencies.
\href{https://arxiv.org/abs/2612.04384v1}{arXiv:2612.04384v1} (2026).
\bibitem{Xia} M.-Y. Xia, Some infinite classes of Williamson matrices
and weighing matrices, \emph{Australas. J. Combin.} \textbf{6}
(1992), 107--110.
\bibitem{XL} M. Xia and G. Liu, On the class \(\mathcal H_1\),
\emph{Acta Math. Sci.} \textbf{15} (1995), 361--369.
\bibitem{XZZS} T. Xia, G. Zuo, M. Xia and J. Seberry, Constructions
of new families for supplementary difference sets,
\emph{Australas. J. Combin.} \textbf{85} (2023), 220--227.
\bibitem{Yamada89} M.~Yamada, Some new series of Hadamard matrices,
\emph{J. Austral. Math. Soc. Ser. A} \textbf{46} (1989), 371--383.
\bibitem{Zhang} X.-M. Zhang, Semi-regular sets of matrices and
applications, \emph{Australas. J. Combin.} \textbf{7} (1993), 65--80.
\end{thebibliography}
\end{document}